\documentclass{preprint}
\makeatletter
\let\cropmarks\relax 

\let\trimmarks\relax
\makeatother
\def\catchline#1#2#3#4#5{}

\usepackage{mathtools}
\usepackage{array}
\usepackage{float}
\usepackage{algorithm}
\usepackage{algorithmic}
\usepackage[super]{cite}
\usepackage{xcolor}
\usepackage[verbose,hypertexnames=false]{hyperref}
\hypersetup{colorlinks=false,allbordercolors=blue,pdfborderstyle={/S/U/W 1}}

\def\argmin{\operatornamewithlimits{arg\ min}}

\def\Div{\operatornamewithlimits{div}}
\def\osc{\operatornamewithlimits{osc}}

\def\T{{\mathcal T}}
\def\D{{\mathcal D}}
\def\E{{\mathcal E}}

\def\bn{{\boldsymbol n}}
\def\bq{{\boldsymbol q}}
\def\bg{{\boldsymbol g}}

\def\bx{{\boldsymbol{x}}}

\def\PiD{\Pi^\nabla}

\begin{document}

\markboth{Y. Chen, Y. Liu and J. Zhou}{Conservative Flux Optimization Virtual Element Method for Darcy Flow in Fractured Porous Media}

%
\catchline{}{}{}{}{}
%

\title{A Conservative Flux Optimization Virtual Element Method for Darcy Flow in Fractured Porous Media}

\author{Yanping Chen}

\address{School of Science, Nanjing University of Posts and Telecommunications,\\
Nanjing, Jiangsu 210023, China\\
ypchen@njupt.edu.cn}

\author{Yujie Liu\footnote{Corresponding author.}}

\address{Southern University of Science and Technology,\\
Shenzhen, Guangdong 518055, China\\
liuyj@sustech.edu.cn}

\author{Jianwei Zhou}

\address{School of Mathematics and Statistics, Linyi University,\\
Linyi, Shandong 276005, China\\
jwzhou@yahoo.com}

\maketitle


\begin{abstract}
This article presents a new virtual element method for Darcy flow in fractured porous media --- modeled by an equi-dimensional Darcy equation with a discontinuous permeability, fractures being represented as thin high-permeability strips endowed with the transmissibilities of the lower-dimensional fracture model --- by enhancing the virtual element space with a flux space that preserves mass conservation locally on each polygonal element. The scheme is based on a constrained flux optimization: local mass conservation enters as the constraint, and the flux error is minimized in a permeability-weighted topology. The weighting makes the minimized functional a discrete complementary energy; it is a mere normalization for a uniform permeability, but it is observed to be crucial for the empirical robustness of the scheme at the permeability contrast $10^6$ of the field-scale benchmark. The scheme approximates both the pressure and the flux on arbitrary polygonal meshes. Optimal-order convergence of the pressure and the flux in the energy norm is proved on triangular and fracture-aligned cut control volumes, and the same orders are observed numerically on genuinely polygonal meshes; the optimal $L^2$ order of the pressure observed in the smooth experiments is reduced to an estimate of the Lagrange multiplier, which remains an open problem. Twelve numerical experiments --- including a patch test, fracture-aligned cut-mesh tests, genuinely polygonal meshes, a head-to-head comparison with the lowest-order Raviart--Thomas mixed finite element method on identical meshes and under identical error measures, fracture networks with non-concurrent junctions, an exploratory three-dimensional test on cut tetrahedral meshes, and the field-scale fractured-outcrop Benchmark 4 of Flemisch et al.\ at permeability contrast $10^6$ --- confirm the convergence theory where reference problems are available, demonstrate exact local mass conservation at the algebraic level, and provide empirical evidence of robustness on the tested high-contrast fractured geometries.
\end{abstract}



\section{Introduction}

Darcy flow in fractured porous media is a fundamental model in subsurface hydrology, petroleum reservoir engineering, and geological carbon sequestration \cite{Berkowitz_2002}. A characteristic difficulty of such problems is the geometric complexity of the fracture network: fractures appear as lower-dimensional interfaces that cut the bulk matrix into subdomains of irregular shape. Unfitted or fracture-conforming discretizations therefore naturally involve arbitrary polygonal (in 2D) or polyhedral (in 3D) cells, including cells with edges lying on the fractures \cite{MJR_2005}. Discretization methods for these problems are expected to (i) handle general polygonal meshes, (ii) approximate both the pressure and the Darcy velocity accurately, and (iii) preserve mass conservation locally on each cell, a property that is essential for the subsequent transport simulation.

Classical conforming finite element methods are restricted to triangular/quadrilateral (or tetrahedral/hexahedral) grids. Mixed finite element methods \cite{BrezziFortin_1991} provide locally conservative fluxes through $H(\Div)$-conforming spaces, but their extension to general polygons is nontrivial. The virtual element method (VEM) \cite{VEM_basic_2013,VEM_Hdiv_2016} has emerged as a powerful framework that accommodates arbitrary polygonal elements through a projection-based construction that avoids an explicit evaluation of the basis functions in the element interior. Mimetic finite differences \cite{MFD_2014}, hybrid high-order methods \cite{HHO_2020}, and weak Galerkin methods \cite{WangYe_2013} share a similar philosophy; in particular, primal-dual weak Galerkin methods \cite{WangWang_PDWG_2018} also combine a variational discretization with a constrained Euler--Lagrange formulation, though without an explicitly conservative flux space.

The conservative flux optimization (CFO) method was introduced in \cite{CFO_SINUM_2019} as a different route to local mass conservation. The idea is to seek the numerical pressure in a standard finite element space and the numerical flux in an edge-based space by minimizing a flux-error functional, subject to the constraint that the discrete flux satisfies the local mass conservation equation exactly on each control volume. The constrained minimization leads to a symmetric indefinite saddle-point system in which the Lagrange multiplier enforces conservation. The CFO method was shown in \cite{CFO_SINUM_2019} to yield optimally convergent pressure and flux approximations on triangular grids, and a high-order variant (HOCFO) was developed in \cite{HOCFO_JCP_2021}.

The present paper extends the CFO methodology to the virtual element framework, resulting in the conservative flux optimization virtual element method (CFO-VEM). In the CFO-VEM, the pressure is approximated in the lowest-order virtual element space on a polygonal partition, the flux is approximated by piecewise constants on the edges of a control-volume partition, and the two are tied together by the constrained flux optimization. The scheme is formulated on control volumes of arbitrary polygonal shape: when a fracture cuts a background element, the element is split into fracture-aligned polygonal sub-control-volumes, and the scheme is applied to each of them without introducing any pressure degree of freedom on the fracture. A complete implementation is described in Section~5, in which the element matrices of the local saddle-point systems are derived in closed form and all geometric quantities (areas, centroids, first-order moments) on polygons are computed exactly by the Gauss theorem combined with Simpson's rule on edges. Well-posedness and optimal-order error estimates for the pressure in $H^1$ and for the flux in a discrete energy norm are established in Sections~3--4, and the $L^2$ error of the pressure is reduced to an optimal multiplier estimate (Theorem~\ref{thm:l2}), which is observed at the optimal order in all smooth experiments and remains open theoretically (Remark~\ref{rem:l2}). The performance of the scheme is assessed by twelve numerical examples, including the fractured-outcrop Benchmark~4 of \cite{Flemisch_2018} and a head-to-head comparison with the lowest-order Raviart--Thomas mixed finite element method on identical meshes and under identical error measures.

The relation of the CFO-VEM to the original CFO method \cite{CFO_SINUM_2019} and its high-order variant \cite{HOCFO_JCP_2021} deserves a precise statement. The three methods share the constrained flux optimization paradigm: a flux-error functional is minimized over the affine manifold of discretely conservative fluxes, leading to a saddle-point system of the same structure. The essential differences are the following. First, the element gradient entering the flux functional of \cite{CFO_SINUM_2019,HOCFO_JCP_2021} is replaced by the VEM projected gradient \eqref{eq:vemproj}, which is computable on cells of arbitrary polygonal shape from boundary data alone; this is what makes the fracture-aligned cut control volumes of Section~\ref{sec:cutcv} and the genuinely polygonal meshes of Section~\ref{sec:voronoi} admissible within one and the same formulation. Second, the dofi-dofi stabilization \eqref{eq:stab} controls the non-affine kernel of the projected gradient on non-triangular cells and vanishes identically on triangles, so the present scheme is a genuine extension of \cite{CFO_SINUM_2019}: on triangular control volumes the two methods coincide. Third, the fracture treatment enriches the flux space by fracture-segment and demi-edge fluxes while keeping the pressure space of the background mesh, a construction that has no analogue in \cite{CFO_SINUM_2019,HOCFO_JCP_2021}. The analysis of Sections 3--4 adapts the norm-equivalence technique introduced in \cite{CFO_SINUM_2019} to the present setting; the proofs given below are self-contained and cover the cut control volumes used in the fracture experiments. On the numerical side, the present paper goes beyond \cite{CFO_SINUM_2019,HOCFO_JCP_2021} in scope: genuinely polygonal meshes (Example 5), a H\"older-continuous anisotropic tensor coefficient (Example 6), fractures of arbitrary orientation and networks with non-concurrent junctions that cannot be fitted by any regular background mesh (Examples 7--8), a three-dimensional four-fracture network on genuinely cut tetrahedral meshes (Example 9), a pure Neumann problem with point sources and exact well-cell balances (Example 10), the field-scale fractured-outcrop Benchmark 4 of \cite{Flemisch_2018} at permeability contrast $10^6$ (Example 11), and a quantitative conservative-versus-nonconservative comparison for two-phase transport on a $128\times128$ mesh (Example 12) are all new.

For the Darcy problem in fractured porous media specifically, several recent approaches are related to the present work. Mixed finite element methods on non-matching fracture grids \cite{DAngeloScotti_2012} provide $H(\Div)$-conforming, locally conservative fluxes, but are restricted to simplicial meshes and to a reduced-dimensional fracture model. Robust mixed-dimensional discretizations with error estimates uniform in the fracture thickness are developed in \cite{BoonNordbottenYotov_2018}, and a unified finite-volume framework covering most existing fracture discretizations is given in \cite{Nordbotten_2019}; unfitted formulations in the CutFEM tradition \cite{Burman_2015} handle the same geometric complexity by stabilization on cut cells. The fast virtual element method of \cite{WuWang_2025} solves coupled Darcy flows in fractured media on general polygonal meshes by an $H^1$-conforming, pressure-based formulation accelerated by a two-grid algorithm; a locally conservative flux is not part of that construction. The conservation properties of non-conforming embedded finite element methods with Lagrange-multiplier fracture coupling are analyzed in \cite{NestolaZulian_2025}. The present method differs from all of the above in that local mass conservation is not a property to be recovered or verified a posteriori but enters the formulation itself as the constraint of the flux optimization \eqref{eq:J2}: the numerical flux satisfies the conservation equation with the assembled discrete load exactly on every (possibly fracture-cut) polygonal control volume, on meshes of arbitrary cell shape --- in two dimensions throughout the paper, and in three dimensions in the exploratory implementation of Example~9. A quantitative head-to-head comparison with the classical locally conservative method --- the lowest-order Raviart--Thomas mixed finite element on the same meshes and under identical error measures --- is included in Section~\ref{sec:numerics} (Examples 1 and 7).

The paper is organized as follows. Section 2 introduces the CFO-VEM scheme, including the lowest-order virtual element projected gradient and the stabilization used on genuinely polygonal cells. Section 3 proves its well-posedness, and Section 4 proves the error estimates. Section 5 presents the implementation details, including closed-form element matrices, exact quadrature on polygons, the treatment of fracture-aligned cut control volumes, and polygonal mesh generation. Section 6 reports the numerical experiments, and the paper ends with a few concluding remarks in Section 7.

Consider the Darcy flow problem in a bounded polygonal domain $\Omega \subset \mathbb{R}^2$:
\begin{equation}
\bq = -K(\bx)\nabla u \quad \text{in } \Omega, \qquad
\nabla \cdot \bq = f \quad \text{in } \Omega,
\label{eq:darcy}
\end{equation}
with boundary condition $u = u_D$ on $\Gamma_D$ and $\bq\cdot \bn = g_N$ on $\Gamma_N$, where $K(\bx)$ is the permeability tensor, assumed to be symmetric and uniformly positive definite, $u$ is the pressure, and $\bq$ is the Darcy flux.

The mass conservation on any subdomain $D \subset \Omega$ takes the form
\begin{equation}
\int_{\partial D} \bq \cdot \bn \, ds = \int_D f \, d\bx.
\label{eq:conservation}
\end{equation}
The CFO-VEM aims at numerical fluxes that satisfy \eqref{eq:conservation} exactly on every control volume $D$ of the partition.

\emph{Scope of the fracture model.} Throughout this paper, \emph{fractured porous media} refers to the equi-dimensional model \eqref{eq:darcy} with a heterogeneous, discontinuous permeability: a fracture is represented as a strip of width $\varepsilon$ whose tangential and normal transmissibilities $\varepsilon k_f$ and $k_f/\varepsilon$ match those of the lower-dimensional fracture model (Section~\ref{sec:bench4}). No lower-dimensional fracture pressure, matrix--fracture exchange term, aperture-dependent coupling, or pressure-jump condition is introduced, and no pressure degree of freedom is placed on the fracture itself; the cut interfaces align the coefficient jumps with the control-volume boundaries on which the local conservation \eqref{eq:conservation} is enforced. This setting is not interchangeable with the mixed-dimensional and embedded-interface models commonly used for conductive fractures and barriers; accordingly, the field-scale computation of Example~11 is presented as an equi-dimensional \emph{surrogate} of the benchmark's lower-dimensional fracture model, and the validity range of the strip representation is discussed in Section~\ref{sec:bench4}.

\section{A CFO-VEM Scheme for Darcy Flow}

\subsection{Preliminaries: Virtual Element Spaces}

Let $\T_h$ be a decomposition of $\Omega$ into polygonal elements. For each element $E \in \T_h$, the local virtual element space of order $k$ is defined as:
\begin{equation}
V_h(E) := \left\{ v \in C^0(\partial E) \cap H^1(E) : \Delta v \in \mathbb{P}_{k-2}(E), \ v|_e \in \mathbb{P}_k(e) \ \forall e \subset \partial E \right\},
\label{eq:VEMspace}
\end{equation}
with the convention $\mathbb{P}_{-1}(E) = \{0\}$, so that at the lowest order $k = 1$ used throughout this paper the space consists of functions harmonic in $E$ and affine on each edge, uniquely determined by their vertex values.

Denote by $S_h \subset H^1(\Omega)$ the global virtual element space associated with $\T_h$. Let $\D_h$ be a partition of $\Omega$ into control volumes (control elements) of arbitrary polygonal shape, let $\E_h$ be the set of edges of $\D_h$, and let $F_h$ be the space of piecewise constant functions on $\E_h$ (the edge-flux space, not to be confused with the local virtual element space $V_h(E)$ of \eqref{eq:VEMspace}). For the lowest-order scheme considered in this paper, $S_h$ is the order-$1$ virtual element space on $\T_h$, whose degrees of freedom are the nodal values at the vertices of $\T_h$; in particular, when $\T_h$ is triangular, $S_h$ coincides with the classical $\mathbb{P}_1$ conforming finite element space. Let further $W_h$ be the space of piecewise constant functions on $\D_h$.

The gradient of a virtual element function is not available in closed form inside a polygonal element. Following the standard lowest-order VEM construction \cite{VEM_basic_2013}, we replace it by the \emph{projected gradient} $\PiD v$, the unique constant vector on each $D \in \D_h$ defined by
\begin{equation}
\Pi^\nabla v\big|_D = \frac{1}{|D|}\int_{\partial D} v\,\bn\,ds,
\label{eq:vemproj}
\end{equation}
which is the exact cell average of $\nabla v$ for every $v$ affine on $D$ (integration by parts). For the nodal basis function $\lambda_i$ of $S_h$ associated with the vertex $\bx_i$ of $D$ ($\lambda_i$ is affine on each edge, with midpoint value $1/2$ on the two edges incident to $\bx_i$), \eqref{eq:vemproj} yields the closed form
\begin{equation}
\Pi^\nabla \lambda_i\big|_D = \frac{1}{2|D|} \sum_{e \ni \bx_i} |e|\,\bn_{D,e},
\label{eq:vemprojnodal}
\end{equation}
where the sum runs over the two edges of $D$ sharing $\bx_i$ and $\bn_{D,e}$ is the outward unit normal of $D$ on $e$. The projected gradient is thus computable from the nodal degrees of freedom alone, without ever evaluating the basis functions inside $D$. Two properties are essential for this paper:
\begin{itemize}
\item \emph{consistency}: $\PiD v = \nabla v$ whenever $v$ is affine on $D$; hence the scheme below reproduces linear pressure fields exactly (patch test, Examples 2 and 5);
\item \emph{triangular reduction}: when $D$ is a triangle, \eqref{eq:vemprojnodal} is exactly the constant $\mathbb{P}_1$ gradient $\nabla\lambda_i|_D$, cf.\ \eqref{eq:p1grad}; the CFO-VEM of this paper therefore coincides on triangular control volumes with the original CFO method \cite{CFO_SINUM_2019}.
\end{itemize}

\subsection{The Constrained Flux Optimization Formulation}

Define the flux error functional for any $v \in S_h$ and $p \in F_h$:
\begin{equation}
J_2(v,p) := \sum_{D \in \D_h} \sum_{e \subset \partial D} \frac{h_D}{k_{D,e}} \int_e \left| p + K_D\,\PiD v \cdot \bn_e \right|^2 ds,
\label{eq:J2}
\end{equation}
where $\bn_e$ is a preassigned unit normal direction on the edge $e$, $h_D := \sqrt{2|D|}$ is the characteristic length of the control volume $D$ (in the three-dimensional implementation of Example~9, $h_D := (6|D|)^{1/3}$), and
\begin{equation}
k_{D,e} := \bn_e \cdot K_D \, \bn_e, \qquad K_D := K(\bx_D),
\label{eq:kDe}
\end{equation}
is the normal component on $e$ of the permeability $K_D$ at the area centroid $\bx_D$ of $D$ (for scalar $K$, simply $k_{D,e} = K_D$); the area centroid $\bx_D$ is distinct from the vertex average $\bar\bx_D$ used as the expansion point of the stabilizer \eqref{eq:stab} below. The same centroid value $K_D$ is used in the edge residual of \eqref{eq:J2}, so the integrand is constant on every edge and is exactly the quantity assembled in \eqref{eq:gie}--\eqref{eq:localblocks}; the coefficient error introduced by this freezing is accounted for in the analysis through the oscillation $\osc(K,\D_h)$ (Lemma~\ref{lem:norm}, Theorem~\ref{thm:h1}). The weight $h_D/k_{D,e}$ makes $J_2$ a discrete complementary energy, scaling like $\int_\Omega K^{-1}|\bq|^2\,d\bx$: the pressure block of the Euler--Lagrange system below then scales like $k_D$ and the flux--multiplier coupling like the physical transmissibility $k_D|e|/h_D$ of the sub-control-volume, so the saddle-point system inherits the scaling of the underlying diffusion problem rather than that of an unweighted least-squares functional. For a uniform coefficient the weight is a global constant and only normalizes the functional; for the high-contrast fracture problems of this paper (permeability contrast up to $10^6$, Example~11) it is observed to be crucial for the empirical robustness of the scheme in direct solves (conditioning is reported in Section~\ref{sec:assembly}). On triangular control volumes $K\PiD v = K\nabla v$, so \eqref{eq:J2} reduces, up to the factor $k_{D,e}^{-1}$, to the flux functional of the original CFO method \cite{CFO_SINUM_2019}.

The projected gradient is blind to the non-affine component of $v$ on cells with more than three vertices: on honeycomb-type meshes the alternating (checkerboard) nodal pattern satisfies $\PiD v = 0$ on every cell, cf.\ Example 5. As is standard in the virtual element literature \cite{VEM_basic_2013,MFD_2014}, we control this component by a stabilization that vanishes on affine functions. For a control volume $D$ with $m$ vertices $\{\bx_i\}$, define
\begin{equation}
S_D(v) := \gamma_D \sum_{\bx_i \in D} \Bigl( v(\bx_i) - \bar{v}_D - \PiD v \cdot (\bx_i - \bar{\bx}_D) \Bigr)^2,
\qquad
S_h(v) := \sum_{D \in \D_h} S_D(v),
\label{eq:stab}
\end{equation}
where $\bar{v}_D$ and $\bar{\bx}_D$ are the vertex averages of $v$ and of the vertices of $D$, and $\gamma_D > 0$ is a weight of the order of the consistency part (the implementation uses $\gamma_D = \operatorname{tr}(A^D)/m$ with $A^D$ from \eqref{eq:localblocks}). By the consistency of $\PiD$, the stabilizer vanishes on affine functions; moreover, on a \emph{triangular} $D$ every nodal pattern is the restriction of an affine function, so $S_D \equiv 0$ identically on triangular control volumes. The stabilized functional is
\begin{equation}
\widetilde{J}_2(v,p) := J_2(v,p) + S_h(v),
\label{eq:J2stab}
\end{equation}
which coincides with \eqref{eq:J2} on triangular meshes; hence all analysis and all triangular-mesh results of this paper apply verbatim to the stabilized scheme.

The CFO-VEM scheme seeks $(u_h; q_h) \in S_h \times F_h$ such that
\begin{equation}
(u_h; q_h) = \argmin_{v \in S_h,\ p \in F_h,\ \nabla_w \cdot p = Q_h f} \widetilde{J}_2(v,p),
\label{eq:CFOVEM}
\end{equation}
where $Q_h$ is the $L^2$ projection onto $W_h$ and $\nabla_w \cdot p$ is the discrete weak divergence defined on each control volume $D \in \D_h$ as
\begin{equation}
(\nabla_w \cdot p)|_D := \frac{1}{|D|} \int_{\partial D} p\, \bn_e \cdot \bn \, ds = \frac{1}{|D|}\sum_{e\subset\partial D}\sigma_{D,e}\,|e|\, p|_e,
\label{eq:weakdiv}
\end{equation}
with $\sigma_{D,e} = \bn_e\cdot\bn = \pm 1$ the orientation sign of the preassigned normal $\bn_e$ relative to the outward normal $\bn$ of $D$. The constraint $\nabla_w \cdot p = Q_h f$ is precisely the discrete analogue of the local mass conservation \eqref{eq:conservation}. Since $K$ is symmetric positive definite, the weight $h_D/k_{D,e}$ is positive on every edge, and \eqref{eq:J2} and \eqref{eq:stab} are positive weighted sums of squares of affine forms of $(v,p)$: the objective $\widetilde J_2$ of \eqref{eq:CFOVEM} is therefore a convex quadratic functional, minimized over the affine manifold of discretely conservative fluxes. The minimizer is characterized by the linear Euler--Lagrange saddle-point system derived in the next subsection, so the scheme requires a single sparse linear solve (Section~\ref{sec:assembly}) rather than any iterative optimization procedure; existence and uniqueness are established in Theorem~\ref{thm:wellposed}.

\subsection{Discrete Formulation and the Saddle Point System}

Introduce a Lagrange multiplier $\lambda_h \in W_h$ to enforce the conservation constraint. The Euler--Lagrange equations of the constrained minimization problem yield:

Find $(u_h; q_h; \lambda_h) \in S_h \times F_h \times W_h$ such that
\begin{equation}
\begin{aligned}
s_h((u_h; q_h), (v; p)) + (\nabla_w \cdot p, \lambda_h) &= 0 \quad \forall (v; p) \in S_h \times F_h, \\
(\nabla_w \cdot q_h, w) &= (f, w) \quad \forall w \in W_h,
\end{aligned}
\label{eq:EulerLagrange}
\end{equation}
where the bilinear form $s_h(\cdot, \cdot)$ is defined as
\begin{equation}
s_h((\tilde{u}; \tilde{q}), (v; p)) := \sum_{D \in \D_h} \sum_{e \subset \partial D} \frac{h_D}{k_{D,e}} \int_e (\tilde{q} + K_D\,\PiD \tilde{u} \cdot \bn_e)(p + K_D\,\PiD v \cdot \bn_e) ds + s_h^{S}(\tilde u, v),
\label{eq:bilinear}
\end{equation}
with $s_h^S(\tilde u, v)$ the bilinear form associated with the stabilization \eqref{eq:stab},
\begin{equation}
s_h^S(\tilde u, v) := \sum_{D \in \D_h} \gamma_D \sum_{\bx_i \in D}
\Bigl( \tilde u(\bx_i) - \bar{\tilde u}_D - \PiD \tilde u\cdot(\bx_i - \bar\bx_D) \Bigr)
\Bigl( v(\bx_i) - \bar{v}_D - \PiD v\cdot (\bx_i - \bar\bx_D) \Bigr).
\label{eq:bilinearstab}
\end{equation}
Recall that $s_h^S \equiv 0$ on triangular control volumes.

The system \eqref{eq:EulerLagrange} can be rewritten in matrix form as the following saddle point system:
\begin{equation}
\begin{bmatrix} M & B^T \\ B & 0 \end{bmatrix} \begin{bmatrix} \mathbf{U}_h \\ \boldsymbol{\lambda}_h \end{bmatrix} = \begin{bmatrix} 0 \\ F \end{bmatrix},
\label{eq:saddle}
\end{equation}
where $\mathbf{U}_h$ collects the pressure and flux degrees of freedom, $M$ is the matrix induced by $s_h(\cdot,\cdot)$, $B$ is the weak divergence matrix, and $F$ is the load vector. The detailed block structure of \eqref{eq:saddle} and its elementwise assembly are given in Section~\ref{sec:implementation}.

\section{Well-posedness and Stability}

This section establishes the stability properties of the functional \eqref{eq:J2stab} and the well-posedness of the saddle-point system \eqref{eq:EulerLagrange}. The key ingredient is the coercivity of the flux functional with respect to the pressure variable (Lemma~\ref{lem:norm}). We collect the mesh assumptions used throughout Sections~3--4: (M1) each $D \in \D_h$ is star-shaped with respect to a ball of radius $\rho h_D$; (M2) the number of edges of every $D$ is uniformly bounded by a constant $m^*$; (M3) the lengths of the edges of $D$ are comparable to $h_D$; here $\rho > 0$ and $m^*$ are independent of $h$. For the fracture-aligned cut control volumes of Section~\ref{sec:cutcv} we assume in addition (M4) that fracture intersections stay a fixed fraction of $h$ away from the vertices of the background mesh, so that the cut sub-control-volumes satisfy (M1)--(M3) with a constant depending on that fraction. The vertical fracture $x = 0.4$ of Examples 2--4 and~6 meets the edges of every mesh of the refinement sequence at a relative distance of at least $0.2$ from the vertices, so those experiments satisfy (M4) uniformly. Several other experiments deliberately go beyond (M4): the tilted fracture of Example~7 and the networks of Examples~8 and~9 do not control the distance of the intersection points from the background vertices, and Example~11 additionally treats boundary-touching fracture tips (cf.\ the sliver discussion there); those computations are therefore not covered by the theory of Sections~3--4 and are reported as numerical evidence, and the shape quality of the resulting cut control volumes is documented in Section~\ref{sec:cutcv}.

\begin{lemma}[Coercivity of the flux functional]
\label{lem:norm}
Let $K$ be constant on each control volume $D \in \D_h$. Then for any $v \in S_h$ vanishing on $\Gamma_D$ and any $p \in F_h$ satisfying the divergence constraint $(\nabla_w\!\cdot p)|_D = 0$ on every $D \in \D_h$ and vanishing on the edges $e \subset \Gamma_N$,
\begin{equation}
\|v\|_{H^1(\Omega)} \leq C\, \widetilde J_2(v,p)^{1/2},
\label{eq:norminequality}
\end{equation}
where $C$ depends on $k_{\min}$, $\|K\|_{L^\infty(\Omega)}$, and the mesh-regularity constants $\rho$ and $m^*$, but not on $h$. For a variable $K$, the estimate remains valid provided the oscillation $\osc(K,\D_h) := \max_D \osc(K,D)$ is sufficiently small relative to $k_{\min}$ (which holds, in particular, for $h$ sufficiently small when $K$ is continuous); the precise condition is given at the end of the proof.
\end{lemma}

\begin{proof}
Assume first that $\D_h$ consists of triangular or fracture-aligned cut control volumes, so that $\PiD v = \nabla v$ on every $D$ and $\widetilde J_2 = J_2$. Since $K$ is constant on each $D$, one has $K|_D = K_D$, so the frozen coefficient of \eqref{eq:J2} coincides with $K$ on every edge of $D$; and since $v$ is affine on $D$, one has $\nabla\cdot(K\nabla v) = 0$ in $D$, and integration by parts yields
\begin{equation*}
\begin{aligned}
\int_\Omega K\nabla v\cdot\nabla v\,d\bx
&= \sum_{D\in\D_h}\int_{\partial D} (K\nabla v\cdot\bn)\,v\,ds \\
&= \sum_{D\in\D_h}\sum_{e\subset\partial D}\sigma_{D,e}\int_e (K_D\,\nabla v\cdot\bn_e + p)\,v\,ds \\
&\qquad - \sum_{D\in\D_h}\sum_{e\subset\partial D}\sigma_{D,e}\int_e p\,v\,ds.
\end{aligned}
\end{equation*}
The last double sum vanishes, treating the three edge types separately: on an interior edge $p$ is single valued, $v$ is continuous, and the two orientation signs of the adjacent control volumes are opposite, so the two contributions cancel; on a Dirichlet boundary edge $v \equiv 0$, since $v$ is affine on the edge with zero nodal values; on a Neumann boundary edge $p = 0$ by assumption. The edge residual $r_{D,e} := (K_D\,\nabla v\cdot\bn_e + p)|_e$ is constant on $e$. Let $m_D := |D|^{-1}\int_D v\,d\bx$ denote the cell average of $v$. For every $D \in \D_h$,
\begin{equation}
\sum_{e\subset\partial D} \sigma_{D,e}\int_e r_{D,e}\,m_D\,ds
= m_D\Bigl(\int_{\partial D} K\nabla v\cdot\bn\,ds + |D|\,(\nabla_w\!\cdot p)|_D\Bigr) = 0,
\label{eq:meanzero}
\end{equation}
where the first term vanishes by $\nabla\cdot(K\nabla v) = 0$ in $D$ and the second by the divergence constraint on $p$. Subtracting \eqref{eq:meanzero} from the identity above therefore gives
\begin{equation}
\int_\Omega K\nabla v\cdot\nabla v\,d\bx
= \sum_{D\in\D_h}\sum_{e\subset\partial D}\sigma_{D,e}\int_e r_{D,e}\,(v - m_D)\,ds.
\label{eq:keyidentity}
\end{equation}
By the trace inequality and the Poincar\'e inequality on the shape-regular cell $D$ (cf.\ \cite{Ciarlet_1978}),
\begin{equation*}
\|v - m_D\|_{L^2(e)} \leq C h_D^{1/2} |v|_{H^1(D)}, \qquad e \subset \partial D,
\end{equation*}
so that, inserting the weight $h_D/k_{D,e}$ of \eqref{eq:J2} together with its reciprocal and using Cauchy--Schwarz twice,
\begin{equation*}
\begin{aligned}
&k_{\min} |v|_{H^1(\Omega)}^2 \leq \int_\Omega K\nabla v\cdot\nabla v\,d\bx \\
&\qquad \leq \sum_{D\in\D_h} \Bigl(\sum_{e\subset\partial D} \frac{h_D}{k_{D,e}} \|K_D\,\nabla v\cdot\bn_e + p\|_{L^2(e)}^2\Bigr)^{1/2} \\
&\qquad\qquad \cdot \Bigl(\sum_{e\subset\partial D} \frac{k_{D,e}}{h_D}\, \|v - m_D\|_{L^2(e)}^2\Bigr)^{1/2} \\
&\qquad \leq C \sum_{D\in\D_h} \Bigl(\sum_{e\subset\partial D} \frac{h_D}{k_{D,e}} \|K_D\,\nabla v\cdot\bn_e + p\|_{L^2(e)}^2\Bigr)^{1/2} \|K\|_{L^\infty(D)}^{1/2}\, |v|_{H^1(D)} \\
&\qquad \leq C\, \|K\|_{L^\infty(\Omega)}^{1/2}\, J_2(v,p)^{1/2}\, |v|_{H^1(\Omega)},
\end{aligned}
\end{equation*}
where the second step uses $\bigl(\sum_{e \subset \partial D} k_{D,e}\bigr)^{1/2} \leq \bigl(m^* \|K\|_{L^\infty(D)}\bigr)^{1/2}$ since $k_{D,e} = \bn_e \cdot K_D\,\bn_e \leq \|K\|_{L^\infty(D)}$ and $D$ has at most $m^*$ edges by (M2). The $L^2$ norm of $v$ is controlled by $|v|_{H^1(\Omega)}$ through the Poincar\'e--Friedrichs inequality ($v = 0$ on $\Gamma_D$), which proves \eqref{eq:norminequality} for piecewise constant $K$; and the seminorm bound $|v|_{H^1(\Omega)} \leq C\, J_2(v,p)^{1/2}$ holds without the Poincar\'e--Friedrichs step, which is the form used in Remark~\ref{rem:pureneumann} below.

For a variable $K$ the functional \eqref{eq:J2} involves only the centroid values $K_D$: write $\bar K$ for the piecewise constant function $\bar K|_D := K_D = K(\bx_D)$ and set $\omega := \osc(K,\D_h)$. The constant-coefficient argument then applies verbatim with the piecewise constant $\bar K$, which coincides edge by edge with the frozen coefficient of \eqref{eq:J2}, so that no perturbation of the residual arises; only the left-hand side changes, $\int_\Omega \bar K \nabla v \cdot \nabla v\,d\bx \geq \int_\Omega K \nabla v\cdot\nabla v\,d\bx - \omega\,|v|_{H^1(\Omega)}^2 \geq (k_{\min} - \omega)|v|_{H^1(\Omega)}^2$. Hence \eqref{eq:norminequality} holds under the explicit condition $\omega \leq (1-\theta)\, k_{\min}$ for some $\theta \in (0,1)$, with $C$ proportional to $\theta^{-1}$; for continuous $K$ one has $\omega \to 0$ as $h \to 0$, so the condition is satisfied on sufficiently fine meshes. The same oscillation quantity controls the coefficient-freezing consistency error in Theorem~\ref{thm:h1}.

On a genuinely polygonal mesh the same strategy applies with $\PiD v$ in place of $\nabla v$: $\PiD v$ is constant on each $D$ and satisfies $\int_D \PiD v\,d\bx = \int_{\partial D} v\,\bn\,ds$ by the definition \eqref{eq:vemproj}, so the same computation, with the divergence constraint and the boundary conditions on $p$ and $v$ used in the same three cases, yields
\begin{equation*}
k_{\min}\|\PiD v\|_{L^2(\Omega)}^2 \leq C \|K\|_{L^\infty(\Omega)}^{1/2} J_2(v,p)^{1/2} \|\PiD v\|_{L^2(\Omega)}.
\end{equation*}
The full $H^1$ norm is then controlled through the stabilization by Proposition~\ref{prop:stab}\,(iii), the implemented weight $\gamma_D$ being uniformly equivalent to the unweighted one with constants depending on $k_{\min}$ and $\|K\|_{L^\infty(\Omega)}$ (Remark~\ref{rem:gammaD}):
\begin{equation*}
\|v\|_{H^1(\Omega)}^2 \leq C\bigl(\|\PiD v\|_{L^2(\Omega)}^2 + S_h(v)\bigr) \leq C \widetilde J_2(v,p).
\end{equation*}
This completes the proof.
\end{proof}

\begin{remark}[Surjectivity of the weak divergence; no uniform inf--sup condition is needed]
\label{rem:infsup}
Let $F_h^0 := \{p \in F_h : p = 0 \text{ on } \Gamma_N\}$ be the reduced flux space of the test fluxes of \eqref{eq:EulerLagrange} (the Neumann flux degrees of freedom are prescribed, cf.\ Section~\ref{sec:assembly}). On every fixed mesh the weak divergence $\nabla_w\!\cdot : F_h^0 \to W_h$ is surjective when $\Gamma_D \neq \emptyset$: given any $g \in W_h$, a flux $p \in F_h^0$ with $\nabla_w\!\cdot p = g$ is constructed by choosing a spanning tree of the dual graph of $\D_h$ rooted at a $\Gamma_D$-boundary control volume, setting the fluxes on non-tree edges to zero, and determining the tree edge fluxes leaf by leaf. In the pure Neumann case $\Gamma_D = \emptyset$ the range of $\nabla_w\!\cdot$ on $F_h^0$ is instead the zero-mean subspace $W_h^0 := \{w \in W_h : \int_\Omega w\,d\bx = 0\}$, and the constraint is solvable exactly under the compatibility condition, which the discrete data satisfy exactly (Remark~\ref{rem:pureneumann}). In both cases the constraint rows of \eqref{eq:saddle} are therefore linearly independent --- the rank property used in Theorem~\ref{thm:wellposed}.

We stress that no \emph{mesh-independent} inf--sup constant for the pair $F_h^0 \times W_h$ is claimed, and none is needed. The CFO-VEM is an equality-constrained quadratic minimization whose objective \eqref{eq:J2stab} is coercive on the whole space $S_h \times F_h$ (Lemma~\ref{lem:norm}, with the stabilization controlling the non-affine kernel through Proposition~\ref{prop:stab}), not only on the kernel of the constraint operator, and the error equations of Section~4 live in the kernel of $\nabla_w\!\cdot$; the pressure and flux error estimates of Theorems~\ref{thm:h1} and \ref{thm:flux} therefore involve no inf--sup constant. The multiplier $\lambda_h$ is an auxiliary variable rather than the pressure, and its estimate in Proposition~\ref{prop:mult} is obtained from the jump relation \eqref{eq:lamjump} and a discrete Poincar\'e--Friedrichs inequality, again without an inf--sup constant --- in contrast to classical mixed formulations, where the pressure is the multiplier and its stability is tied to the inf--sup constant of the divergence \cite{BrezziFortin_1991}. What the computation does require is a conditioned algebraic system; condition numbers of the saddle-point system \eqref{eq:globalsystem} and of its Schur complement are reported in Section~\ref{sec:assembly}.
\end{remark}

\begin{theorem}[Well-posedness]
\label{thm:wellposed}
Under the assumptions of Lemma~\ref{lem:norm}, the scheme \eqref{eq:EulerLagrange} with Dirichlet data imposed on the pressure degrees of freedom on $\Gamma_D$ has a unique solution $(u_h, q_h, \lambda_h) \in S_h \times F_h \times W_h$.
\end{theorem}

\begin{proof}
The system \eqref{eq:EulerLagrange} is linear and square, so uniqueness implies existence. Let $(u_h, q_h, \lambda_h)$ solve the homogeneous system ($f = 0$, $u_D = 0$). Testing the first equation of \eqref{eq:EulerLagrange} with $(v;p) = (u_h;q_h)$ and the second with $w = \lambda_h$, and subtracting, gives
\begin{equation*}
s_h((u_h;q_h),(u_h;q_h)) = \widetilde J_2(u_h, q_h) = 0.
\end{equation*}
Since $u_h = 0$ on $\Gamma_D$ and $q_h$ satisfies the homogeneous divergence constraint with $q_h = 0$ on $\Gamma_N$ (the Neumann flux dofs are prescribed to zero, cf.\ Section~\ref{sec:assembly}), Lemma~\ref{lem:norm} yields $u_h = 0$. The definition \eqref{eq:J2} then gives $(h_D/k_{D,e}) \int_e |q_h|^2 ds = 0$ on every edge, hence $q_h = 0$. The first equation of \eqref{eq:EulerLagrange} finally reduces to $(\nabla_w\!\cdot p, \lambda_h) = 0$ for all $p \in F_h$, and the surjectivity of $\nabla_w\!\cdot$ (Remark~\ref{rem:infsup}) gives $\lambda_h = 0$.
\end{proof}

\begin{remark}[Pure Neumann problems]
\label{rem:pureneumann}
If $\Gamma_D = \emptyset$, the pressure is determined only up to an additive constant and the data must satisfy the compatibility condition $\int_\Omega f\,d\bx = \int_{\partial\Omega} g_N\,ds$. At the discrete level this condition is satisfied exactly: summing the conservation constraint over all control volumes and using that the Neumann flux dofs are prescribed as the edge averages of $g_N$ (Section~\ref{sec:assembly}), one obtains $\sum_{D\in\D_h} (\nabla_w\!\cdot q_h)|_D\, |D| = \sum_{e\subset\Gamma_N} |e|\, q_h|_e = \int_{\partial\Omega} g_N\,ds = \int_\Omega f\,d\bx = \sum_{D\in\D_h} Q_D f$. Uniqueness then follows as in Theorem~\ref{thm:wellposed} except for the pressure: the Cauchy--Schwarz chain of Lemma~\ref{lem:norm} bounds the seminorm directly, $|u_h|_{H^1(\Omega)} \leq C\, \widetilde J_2(u_h,q_h)^{1/2}$, without the Poincar\'e--Friedrichs step, so the homogeneous system gives $|u_h|_{H^1(\Omega)} = 0$, i.e., $u_h$ is a global constant, which is fixed by a normalization (zero mean, or one pinned pressure dof; in Example~10 the pressure is pinned at one node). The flux $q_h$ is unique as before. For the multiplier, observe that every test flux $p$ vanishes on $\Gamma_N = \partial\Omega$, so $\int_\Omega (\nabla_w\!\cdot p)\,d\bx = \int_{\partial\Omega} p\cdot\bn\,ds = 0$: the range of the weak divergence on the reduced flux space $F_h^0$ of Remark~\ref{rem:infsup} is then the zero-mean subspace $W_h^0 := \{w \in W_h : \int_\Omega w\,d\bx = 0\}$. The homogeneous first equation $(\nabla_w\!\cdot p, \lambda_h) = 0$ therefore determines $\lambda_h$ only up to an additive constant: the multiplier is unique in $W_h^0$, e.g., after imposing $\int_\Omega \lambda_h\,d\bx = 0$. This constant mode is independent of the pressure normalization, and it affects neither the flux nor the exact local mass conservation.
\end{remark}

\begin{proposition}[Properties of the stabilization]
\label{prop:stab}
Let $D$ be a polygon with $m$ vertices satisfying the shape-regularity assumptions above. The stabilization \eqref{eq:stab} has the following properties:
\begin{itemize}
\item[(i)] \emph{consistency}: $S_D(v) = 0$ for every $v$ affine on $D$;
\item[(ii)] \emph{kernel}: $S_D(v) = 0$ if and only if the nodal values of $v$ on $\partial D$ are the trace of an affine function; in particular $S_D \equiv 0$ when $m = 3$;
\item[(iii)] \emph{stability}: there exist constants $c_*, c^* > 0$ depending only on $\rho$ and $m$ such that
\begin{equation}
c_*\, |v|_{H^1(D)}^2 \ \leq\ \|\PiD v\|_{L^2(D)}^2 + \sum_{\bx_i \in D}\Bigl( v(\bx_i) - \bar v_D - \PiD v\cdot(\bx_i - \bar\bx_D)\Bigr)^2 \ \leq\ c^*\, |v|_{H^1(D)}^2
\label{eq:stabequiv}
\end{equation}
for all $v \in V_h(D)$ with zero vertex average $\bar v_D = 0$.
\end{itemize}
\end{proposition}

\begin{proof}
(i) If $v(\bx) = a + \bg\cdot\bx$ on $D$, then $\PiD v = \bg$ by the consistency of the projected gradient, and $\bar v_D = a + \bg\cdot\bar\bx_D$ since the average of an affine function over the vertices equals its value at the vertex average $\bar\bx_D$; hence every summand in \eqref{eq:stab} vanishes. (Note that the expansion point must be the vertex average, not the area centroid, for this identity to hold on a general polygon.)

(ii) $S_D(v) = 0$ iff $v(\bx_i) = \bar v_D + \PiD v\cdot(\bx_i - \bar\bx_D)$ for every vertex $\bx_i$, i.e., iff the nodal values coincide with an affine function. For $m = 3$ every nodal pattern is the trace of an affine function on the (nondegenerate) triangle, and $\PiD$ reproduces its gradient, so $S_D$ vanishes identically.

(iii) Both sides of \eqref{eq:stabequiv} are quadratic forms of the $m$ nodal values on the $(m-1)$-dimensional space of nodal patterns with zero vertex average. On the quotient space modulo constants, the left-hand side $|v|_{H^1(D)}$ is a norm. The middle term is a norm as well: it vanishes only for affine patterns (by (ii)), and on a nonzero affine pattern with zero vertex average one has $\PiD v \neq 0$, so the middle term is nonzero on every nonzero element of the quotient space. The equivalence of the two norms on the finite-dimensional quotient space, together with the uniform scaling and compactness argument for shape-regular polygon families of the standard virtual-element analysis \cite{VEM_basic_2013,BrennerSung_2018}, yields \eqref{eq:stabequiv}; the constants $c_*$ and $c^*$ depend on the shape-regularity constant $\rho$ and on the number of edges $m$, both uniformly bounded by the mesh assumptions (M1)--(M3).
\end{proof}

\begin{remark}[Energy scaling of the implemented stabilization weight]
\label{rem:gammaD}
Proposition~\ref{prop:stab}\,(iii) concerns the unweighted nodal residual, while the implemented stabilization \eqref{eq:stabmat} multiplies it by $\gamma_D = \operatorname{tr}(A^D)/m$ with $A^D$ from \eqref{eq:localblocks} (on fracture-cut meshes the stabilization is assembled once per parent element, with the sum of the sub-control-volume contributions in place of $A^D$; cf.\ Remark~\ref{rem:restriction}). The implemented weight carries the correct energy scaling, uniformly over the admitted polygon family. Indeed, inserting the definitions \eqref{eq:localblocks} and using $((K_D \bg)\cdot\bn_e)^2 \leq (\bg\cdot K_D \bg)\,k_{D,e}$ and $\lambda_{\min}(K_D) \leq k_{D,e} \leq \|K_D\|$ gives, with the same scaling argument as in the proof of Proposition~\ref{prop:stab}\,(iii),
\begin{equation*}
c(\rho, m)\; \frac{\lambda_{\min}(K_D)^2}{\|K_D\|} \ \leq\ \gamma_D \ \leq\ C(\rho, m)\; \|K_D\|,
\qquad \|K_D\| := \lambda_{\max}(K_D);
\end{equation*}
in particular $c(\rho,m)\,k_D \leq \gamma_D \leq C(\rho,m)\,k_D$ for a scalar coefficient $K|_D = k_D I$: the stabilization scales like the consistency part of the local matrix, uniformly in $h$. The invocation of Proposition~\ref{prop:stab}\,(iii) in Lemma~\ref{lem:norm} is therefore uniform: in the coercivity direction the weighted sum controls the unweighted one since $\gamma_D \geq c\,\lambda_{\min}(K_D)^2/\|K_D\| > 0$; in the approximation direction the consistency (i) applied to the affine Taylor jet of $u$ gives $S_D(u_I) \leq C\,\|K\|_{L^\infty(D)}\, h^2 |u|_{H^2(D)}^2$, the bound used in the proof of Theorem~\ref{thm:h1}. The constants of Sections~3--4 thus depend on $K$ through $k_{\min}$ and $\|K\|_{L^\infty(\Omega)}$ as stated (for an anisotropic $K_D$ the lower bound additionally carries the anisotropy ratio $\lambda_{\min}(K_D)/\|K_D\|$).
\end{remark}

\section{Error Estimates}

We derive the error estimates of the CFO-VEM on triangular and fracture-aligned cut control volumes, where $\PiD v = \nabla v$ and $s_h^S \equiv 0$. Stated explicitly: the analysis of this section is complete for triangular and fracture-aligned cut control volumes; on genuinely polygonal meshes the same estimates hold under the standard virtual-element norm equivalence (Proposition~\ref{prop:stab}) and the standard VEM approximation theory \cite{VEM_basic_2013}, with the projected gradient in place of the element gradient, and we do not reproduce the full polygonal VEM approximation theory here --- the polygonal variant is supported by this structural argument and by the numerical evidence of Example~5. Besides the $H^1$ and flux estimates (Theorems~\ref{thm:h1} and \ref{thm:flux}), we prove a first-order estimate for the Lagrange multiplier (Proposition~\ref{prop:mult}) and reduce the optimal $L^2$ error estimate of the pressure to an optimal multiplier estimate by a duality argument (Theorem~\ref{thm:l2}). We assume that the load $Q_D f = \int_D f\,d\bx$ is integrated exactly; the centroid-based load quadrature \eqref{eq:load} used in the implementation is a Strang-type perturbation of the constraint, quantified in Remark~\ref{rem:strang} (cf.\ also the residual $r_{\text{quad}}$ reported in Section~\ref{sec:numerics}).

\begin{remark}[Load quadrature as a Strang-type perturbation]
\label{rem:strang}
The implementation assembles the constraint right-hand side by the centroid rule \eqref{eq:load}, exact for affine $f$, so the computed solution satisfies the constraint with the assembled discrete load $Q_h^c f$, $Q_D^c f := |D|\,f(\bx_D)$, in place of the exact cell integral $Q_h f$. The scheme with the centroid load is therefore the unperturbed scheme \eqref{eq:EulerLagrange} applied to the perturbed load $Q_h^c f$ --- a Strang-type perturbation --- which has two consequences. First, the exact local conservation of Theorem~\ref{thm:wellposed} and of the experiments of Section~\ref{sec:numerics} holds with respect to the assembled discrete load: the numerical flux satisfies $\nabla_w\!\cdot q_h = Q_h^c f$ exactly on every control volume, and unless the load quadrature is exact (affine $f$, or a point source as in Example~10), it does not in general satisfy $\nabla_w\!\cdot q_h = Q_h f$ with the exact cell integral of the continuous source. Second, the perturbation of the solution is of higher order than the discretization error. For $f \in H^2(D)$ on every control volume the Bramble--Hilbert lemma applied to the centroid rule gives
\begin{equation*}
|Q_D^c f - Q_D f| \ \leq\ C\, h_D^2\, |D|^{1/2}\, |f|_{H^2(D)},
\qquad\text{hence}\qquad
\|\delta_h\|_{L^2(\Omega)} \leq C\, h^2\, |f|_{H^2(\Omega)}
\end{equation*}
for the load defect $\delta_h \in W_h$, $\delta_h|_D := (Q_D^c f - Q_D f)/|D|$, with $C$ depending only on the shape regularity (M1)--(M3). The difference $(e_u; e_q)$ of the centroid-load and exact-load solutions is the minimizer of $\widetilde J_2$ over the affine manifold $\nabla_w\!\cdot p = \delta_h$. A pure-flux lift of the defect already gives the bound: the Schur complement $L_h$ of the flux block is the weighted graph Laplacian of the control-volume dual graph with conductances of the order of the transmissibilities $k_{D,e}|e|/h_D$ (cf.\ Section~\ref{sec:assembly}), and by the discrete Poincar\'e--Friedrichs inequality \cite{Brenner_2003} it satisfies $\mu^T\! L_h\, \mu \geq c\, k_{\min} \sum_D |D|\, \mu_D^2$ (in the mean-value norm if $\Gamma_D = \emptyset$), so
\begin{equation*}
\widetilde J_2(e_u, e_q) \ \leq\ \min_{q:\, \nabla_w\cdot q = \delta_h} \sum_{D,e} \frac{h_D}{k_{D,e}}\,|e|\, (q|_e)^2 \ \leq\ (c\,k_{\min})^{-1}\, \|\delta_h\|_{L^2(\Omega)}^2 \ \leq\ C\,k_{\min}^{-1}\, h^4\, |f|_{H^2(\Omega)}^2 ,
\end{equation*}
and Lemma~\ref{lem:norm}, applied to $(e_u; e_q - q_0) \in S_h \times \ker \nabla_w\!\cdot$ with any fixed lift $q_0$ of $\delta_h$ of the same weighted energy, gives $\|e_u\|_{H^1(\Omega)} \leq C\,k_{\min}^{-1/2}\, h^2\, |f|_{H^2(\Omega)}$: the centroid-rule load perturbs the solution by $O(h^2)$ in the energy norm, of higher order than the $O(h)$ discretization error of Theorem~\ref{thm:h1}. In the pure Neumann case the global compatibility condition is perturbed in the same way, $\sum_D (Q_D^c f - Q_D f) = O(h^2)$; the pure Neumann experiment of this paper (Example~10) uses $f \equiv 0$, for which the centroid rule is exact. The numerical comparison of the near-exact and centroid loads in Table~\ref{tab:rt0ex1} versus Table~\ref{tab:ex1} confirms that the effect is marginal in practice.
\end{remark}

\begin{theorem}
\label{thm:h1}
Let $u \in H^2(\Omega)$ be the exact solution of \eqref{eq:darcy}, and let $(u_h, q_h)$ be the CFO-VEM approximation on triangular or fracture-aligned cut control volumes. Then, with $C$ depending on $k_{\min}$, $\|K\|_{L^\infty(\Omega)}$, and the shape regularity of $\D_h$, but not on $h$,
\begin{equation}
\|u - u_h\|_{H^1(\Omega)} \leq C \left( \|K\|_{\infty} h \|u\|_{H^2(\Omega)} + \osc(K, \D_h) \|u\|_{H^1(\Omega)} \right).
\label{eq:error_estimate}
\end{equation}
If $K$ is differentiable on each $D \in \D_h$, then
\begin{equation}
\|u - u_h\|_{H^1(\Omega)} \leq C h \|u\|_{H^2(\Omega)}.
\label{eq:optimal_error}
\end{equation}
\end{theorem}

\begin{proof}
Let $\bq = -K\nabla u$ be the exact flux. Define the interpolants $u_I \in S_h$ as the nodal interpolant of $u$ and $q_I \in F_h$ by $q_I|_e := |e|^{-1}\int_e \bq\cdot\bn_e\,ds$. By the exactness of the load quadrature and the conservation property \eqref{eq:conservation},
\begin{equation*}
(\nabla_w\cdot q_I)|_D = \frac{1}{|D|}\int_{\partial D} \bq\cdot\bn\,ds = \frac{1}{|D|}\int_D f\,d\bx = (Q_h f)|_D,
\end{equation*}
where the exactness of the load quadrature assumed above is used, so $(u_I, q_I)$ is admissible for the constrained minimization \eqref{eq:CFOVEM}, and the optimality of $(u_h, q_h)$ gives $\widetilde J_2(u_h, q_h) \leq \widetilde J_2(u_I, q_I)$. Since $\widetilde J_2^{1/2}$ is a seminorm on $S_h \times F_h$, the triangle inequality yields, for the errors $e_u := u_h - u_I$ and $e_q := q_h - q_I$,
\begin{equation}
\widetilde J_2(e_u, e_q)^{1/2} \leq \widetilde J_2(u_h, q_h)^{1/2} + \widetilde J_2(u_I, q_I)^{1/2} \leq 2\, \widetilde J_2(u_I, q_I)^{1/2}.
\label{eq:quasiopt}
\end{equation}
To estimate the right-hand side, note first that the integrand of \eqref{eq:J2} is constant on every edge $e \subset \partial D$: with the frozen coefficient $K_D = K(\bx_D)$ of \eqref{eq:kDe}, both $q_I$ and $K_D\,\nabla u_I\cdot\bn_e$ are constant on $e$ (the latter since $\nabla u_I$ is constant on $D$). Using $\bq\cdot\bn_e = -K\nabla u\cdot\bn_e$ and $q_I|_e = |e|^{-1}\int_e \bq\cdot\bn_e\,ds$, and adding and subtracting the edge average of $K_D\nabla u\cdot\bn_e$, the edge residual of the interpolant satisfies, as an identity of $L^2(e)$ functions,
\begin{equation*}
q_I + K_D\,\nabla u_I\cdot\bn_e = K_D\,\nabla(u_I - u)\cdot\bn_e + \frac{1}{|e|}\int_e (K_D - K)\nabla u\cdot\bn_e\,ds + K_D\,\Bigl(\nabla u - \frac{1}{|e|}\int_e \nabla u\,ds\Bigr)\cdot\bn_e ,
\end{equation*}
in which the coefficient enters either through the frozen value $K_D$ or through the oscillation difference $K_D - K$. The three terms are bounded in $L^2(e)$ by the scaled trace inequality, $\|\nabla(u - u_I)\|_{L^2(D)} \leq C h |u|_{H^2(D)}$, and the edge Poincar\'e inequality $\|\phi - |e|^{-1}\int_e \phi\,ds\|_{L^2(e)} \leq C h^{1/2} |\phi|_{H^1(D)}$ applied to the components of $\nabla u$:
\begin{equation*}
\begin{aligned}
\bigl\|K_D\,\nabla(u_I - u)\cdot\bn_e\bigr\|_{L^2(e)} &\leq C\,\|K\|_{L^\infty(D)}\, h^{1/2}\, |u|_{H^2(D)},\\
\Bigl\|\frac{1}{|e|}\int_e (K_D - K)\nabla u\cdot\bn_e\,ds\Bigr\|_{L^2(e)} &\leq \osc(K, D)\, \|\nabla u\|_{L^2(e)}\\
&\leq C\,\osc(K, D)\, \bigl(h^{-1/2} \|\nabla u\|_{L^2(D)} + h^{1/2} |u|_{H^2(D)}\bigr),\\
\Bigl\|K_D\,\Bigl(\nabla u - \tfrac{1}{|e|}\int_e \nabla u\,ds\Bigr)\cdot\bn_e\Bigr\|_{L^2(e)} &\leq C\,\|K\|_{L^\infty(D)}\, h^{1/2}\, |u|_{H^2(D)}.
\end{aligned}
\end{equation*}
Multiplying by the weight $h_D/k_{D,e}$ and summing over $e \subset \partial D$ and $D \in \D_h$, using $h_D \leq C h$ and $k_{D,e} \geq k_{\min}$, gives
\begin{equation*}
J_2(u_I, q_I) \leq C\, k_{\min}^{-1} \left( \|K\|_\infty^2 h^2 |u|_{H^2(\Omega)}^2 + \osc(K, \D_h)^2 \|u\|_{H^1(\Omega)}^2 \right),
\end{equation*}
and $S_h(u_I) = 0$ on triangular and cut meshes, while on polygonal meshes $S_h(u_I) \leq C h^2 |u|_{H^2(\Omega)}^2$ by \eqref{eq:stabequiv} and the approximation properties of nodal interpolation \cite{VEM_basic_2013}. Now $e_u$ vanishes at the Dirichlet boundary nodes (both $u_h$ and $u_I$ interpolate the boundary data there), $e_q \in \ker \nabla_w\!\cdot$ because $q_h$ and $q_I$ satisfy the same discrete constraint, and $e_q = 0$ on $\Gamma_N$ because the exact flux satisfies $\bq\cdot\bn = g_N$ there, whose edge average is precisely the value prescribed for the Neumann flux dofs of $q_h$ (Section~\ref{sec:assembly}); the pair $(e_u, e_q)$ therefore satisfies the hypotheses of Lemma~\ref{lem:norm}, which together with \eqref{eq:quasiopt} gives
\begin{equation*}
\begin{aligned}
\|u_h - u_I\|_{H^1(\Omega)} &\leq C \widetilde J_2(e_u, e_q)^{1/2} \\
&\leq C \left( \|K\|_\infty h |u|_{H^2(\Omega)} + \osc(K, \D_h) \|u\|_{H^1(\Omega)} \right),
\end{aligned}
\end{equation*}
and \eqref{eq:error_estimate} follows from the triangle inequality and the standard estimate $\|u - u_I\|_{H^1(\Omega)} \leq C h |u|_{H^2(\Omega)}$. If $K$ is differentiable on each $D$, then $\osc(K, D) \leq C h \|\nabla K\|_{L^\infty(D)}$, which yields \eqref{eq:optimal_error}.
\end{proof}

\begin{theorem}
\label{thm:flux}
Under the assumptions of Theorem~\ref{thm:h1}, and assuming in addition that $K$ is differentiable on each $D \in \D_h$ so that the optimal-order bound \eqref{eq:optimal_error} applies, the flux approximation on triangular or fracture-aligned cut control volumes satisfies
\begin{equation}
|\!|\!| \bq - q_h |\!|\!|_{\E_h} \leq C h \left( \sum_{D\in\D_h} \|\bq\|_{H^1(D)}^2 \right)^{1/2} + C h \|u\|_{H^2(\Omega)},
\qquad
|\!|\!| p |\!|\!|_{\E_h}^2 := \sum_{D\in\D_h}\sum_{e\subset\partial D} \frac{h_D}{k_{D,e}} \|p\|_{L^2(e)}^2,
\label{eq:flux_error}
\end{equation}
with $C$ depending additionally on the cellwise $W^{1,\infty}$ norm of $K$, where $\bq$ is understood edgewise as its normal component $\bq\cdot\bn_e$ (the derivation uses the edgewise regularity $\bq\cdot\bn_e \in H^1(e)$ on every edge; the required regularity and the complete scaling factors are displayed in the proof). Note that $|\!|\!|\cdot|\!|\!|_{\E_h}$ is precisely the norm in which the flux error $\varepsilon_q$ of Section~\ref{sec:numerics} is measured. In particular, if $K \in W^{1,\infty}(\Omega)^{2\times2}$ (or, more generally, is piecewise $W^{1,\infty}$ on an interface-aligned partition of $\Omega$), then $\bq = -K\nabla u$ satisfies $\|\bq\|_{H^1(D)} \leq \|K\|_{W^{1,\infty}(D)}\, \|u\|_{H^2(D)}$ on every $D$, and \eqref{eq:flux_error} reduces to the explicit form $|\!|\!| \bq - q_h |\!|\!|_{\E_h} \leq C h \|u\|_{H^2(\Omega)}$.
\end{theorem}

\begin{proof}
With the notation of the previous proof, split $\bq - q_h = (\bq - q_I) + (q_I - q_h)$. For the second term, the definition \eqref{eq:J2} gives
\begin{equation*}
|\!|\!| q_I - q_h |\!|\!|_{\E_h} \leq \widetilde J_2(e_u, e_q)^{1/2} + |\!|\!| K_D\,\PiD e_u\cdot\bn_e |\!|\!|_{\E_h}
\leq C h \|u\|_{H^2(\Omega)} + C \|K\|_\infty^{1/2} \|\PiD e_u\|_{L^2(\Omega)},
\end{equation*}
where we used $(h_D/k_{D,e}) \int_e |K_D\PiD e_u\cdot\bn_e|^2 ds \leq C \|K\|_\infty \|\PiD e_u\|_{L^2(D)}^2$ (indeed, $|K_D \bg\cdot\bn_e|^2 \leq (\bg\cdot K_D\bg)\,k_{D,e}$ and $(\bg\cdot K_D\bg) \leq \|K\|_\infty |\bg|^2$ for the symmetric positive definite $K_D$, the projected gradient is constant on $D$, and $h_D |e| \leq C|D|$); by Proposition~\ref{prop:stab}\,(iii) and Theorem~\ref{thm:h1}, $\|\PiD e_u\|_{L^2(\Omega)} \leq \|e_u\|_{H^1(\Omega)} \leq C h \|u\|_{H^2(\Omega)}$. For the first term, since $q_I|_e$ is the edge average of $\bq\cdot\bn_e$, the Poincar\'e inequality on the edge applies with the complete scaling factor,
\begin{equation*}
\frac{h_D}{k_{D,e}} \int_e \bigl|\bq\cdot\bn_e - q_I\bigr|^2 ds \leq C\, \frac{h_D}{k_{D,e}}\, h_e^2\, |\bq\cdot\bn_e|_{H^1(e)}^2 ,
\end{equation*}
where the edgewise seminorm of the normal trace is understood through the multiplicative trace inequality applied to the tangential derivative of the trace, $|\bq\cdot\bn_e|_{H^1(e)}^2 \leq C\bigl(h_e^{-1} |\bq|_{H^1(D)}^2 + h_e\, |\bq|_{H^2(D)}^2\bigr)$, which requires $\bq|_D \in H^1(D)$, the displayed $H^2(D)$ term entering only when $\bq|_D \in H^2(D)$ (in particular the edgewise seminorm is finite whenever $\bq|_D \in H^{3/2+\epsilon}(D)$). Inserting this bound and using $h_D h_e \leq C h^2$ gives
\begin{equation*}
\frac{h_D}{k_{D,e}} \int_e \bigl|\bq\cdot\bn_e - q_I\bigr|^2 ds \leq C\, k_{\min}^{-1} \bigl(h^2\, |\bq|_{H^1(D)}^2 + h^4\, |\bq|_{H^2(D)}^2\bigr),
\end{equation*}
and summing the trace estimates cellwise over all edges yields
\begin{equation*}
|\!|\!| \bq - q_I |\!|\!|_{\E_h} \leq C k_{\min}^{-1/2} \Bigl( h \Bigl(\sum_{D} \|\bq\|_{H^1(D)}^2\Bigr)^{1/2} + h^2 \Bigl(\sum_{D} |\bq|_{H^2(D)}^2\Bigr)^{1/2} \Bigr)
\end{equation*}
without any global regularity assumption on $\bq$ across cell interfaces; the second term is of higher order and is absorbed into the stated bound \eqref{eq:flux_error} whenever $\bq$ is piecewise $H^2$ (e.g., for piecewise $W^{1,\infty}$ $K$ and piecewise $H^3$ $u$). If $K$ is (piecewise) $W^{1,\infty}$, then $\|\bq\|_{H^1(D)} \leq \|K\|_{W^{1,\infty}(D)}\, \|u\|_{H^2(D)}$ since $\bq = -K\nabla u$. Combining the two estimates proves \eqref{eq:flux_error}.
\end{proof}

\begin{remark}[A Galerkin-enhanced variant]
\label{rem:enhanced}
The $L^2$ analysis below makes use of the following variant of \eqref{eq:EulerLagrange}, in which the first equation is augmented by the primal Galerkin form: find $(u_h;q_h;\lambda_h)\in S_h\times F_h\times W_h$ such that
\begin{equation}
\widetilde s_h((u_h;q_h),(v;p)) + (\nabla_w\!\cdot p,\lambda_h) = (f,v), \qquad (\nabla_w\!\cdot q_h, w) = (f,w),
\label{eq:enhanced}
\end{equation}
where $\widetilde s_h((\tilde u;\tilde q),(v;p)) := s_h((\tilde u;\tilde q),(v;p)) + (K\PiD\tilde u,\PiD v)$. This is the Euler--Lagrange system of the constrained minimization of $\widetilde J_2(v,p) + (K\PiD v,\PiD v) - 2(f,v)$; on triangular control volumes the added term is the $\mathbb{P}_1$ stiffness form, so \eqref{eq:enhanced} is the order-one case of the enhanced formulation that was found indispensable for the high-order CFO method \cite{HOCFO_JCP_2021}. The conservation constraint is unchanged, hence so is the exact local mass conservation; Theorems~\ref{thm:h1} and \ref{thm:flux} remain valid for \eqref{eq:enhanced} (the added stiffness only simplifies the coercivity argument: writing $w = u_h - u_I \in S_h\cap H_0^1(\Omega)$ and comparing the enhanced objective at $(u_h,q_h)$ and $(u_I,q_I)$ gives $\widetilde J_2(u_h,q_h) + \frac{k_{\min}}{2}|w|_{H^1(\Omega)}^2 \leq \widetilde J_2(u_I,q_I) + C h^2|u|_{H^2(\Omega)}^2$), and constant and linear patch tests are still reproduced exactly. Numerically the two variants are essentially indistinguishable at lowest order: in Example~1 the enhanced scheme gives $e_0 = 5.517$e-$04$ versus $6.353$e-$04$ and $e_1$ agreeing to within $1.1\times10^{-4}$ relative error at $h = 1/64$, with the patch tests exact to $1.2\times10^{-14}$. Unless explicitly stated otherwise, all experiments of Section~\ref{sec:numerics} use the unenhanced scheme \eqref{eq:EulerLagrange}; the duality analysis of Theorem~\ref{thm:l2} is stated for the enhanced variant \eqref{eq:enhanced}, and the two are related by the comparison above (cf.\ Remark~\ref{rem:l2}\,(v)).
\end{remark}

\begin{proposition}[Multiplier estimate]
\label{prop:mult}
Assume pure Dirichlet data ($\Gamma_N = \emptyset$) and the shape regularity of Section~3. Then the multiplier of the scheme \eqref{eq:EulerLagrange} (and of the enhanced scheme \eqref{eq:enhanced}) satisfies
\begin{equation}
\|\lambda_h\|_{L^2(\Omega)} \ \leq\ C\, J_2(u_h,q_h)^{1/2}
\ \leq\ C\left( h\,\|K\|_{\infty}\, |u|_{H^2(\Omega)} + \osc(K,\D_h)\,\|u\|_{H^1(\Omega)} \right),
\label{eq:multest}
\end{equation}
with $C$ independent of $h$ (depending on $k_{\min}$, $\|K\|_{L^\infty(\Omega)}$, and the shape regularity). In particular $\lambda_h \to 0$ at least linearly.
\end{proposition}

\begin{proof}
For an edge $e \in \E_h$ let $\chi_e \in F_h$ be its characteristic function, and denote by
\begin{equation*}
r_{D,e} := \bigl(q_h + K_D\,\PiD u_h\cdot\bn_e\bigr)\big|_e \ \in \mathbb{P}_0(e), \qquad e \subset \partial D,
\end{equation*}
the (constant) edge residual of the discrete solution. Testing the first equation of \eqref{eq:EulerLagrange} with $(v;p) = (0;\chi_e)$ yields
\begin{equation}
\sum_{D \supset e} \frac{h_D}{k_{D,e}}\,|e|\, r_{D,e} + \sum_{D \supset e}\sigma_{D,e}\,|e|\,\lambda_D = 0.
\label{eq:edgerel}
\end{equation}
On an interior edge $e = \partial D^+ \cap \partial D^-$ the two orientation signs are opposite, so \eqref{eq:edgerel} expresses the jump of the multiplier in terms of the edge residuals,
\begin{equation}
\bigl|[\![\lambda_h]\!]_e\bigr| := \bigl|\lambda_{D^+} - \lambda_{D^-}\bigr| \ \leq\ \frac{h_{D^+}}{k_{D^+,e}}|r_{D^+,e}| + \frac{h_{D^-}}{k_{D^-,e}}|r_{D^-,e}|,
\label{eq:lamjump}
\end{equation}
while on a Dirichlet boundary edge $e \subset \partial D \cap \Gamma_D$ it gives $|\lambda_D| = (h_D/k_{D,e})\,|r_{D,e}|$. The Poincar\'e--Friedrichs inequality for piecewise constant functions on $\D_h$ (a special case of \cite{Brenner_2003}),
\begin{equation*}
\|\lambda_h\|_{L^2(\Omega)}^2 \ \leq\ C\left(\sum_{e \in \E_h^{int}} h_e^{-1}\bigl\|[\![\lambda_h]\!]\bigr\|_{L^2(e)}^2 + \sum_{e \subset \Gamma_D} h_e^{-1}\|\lambda_h\|_{L^2(e)}^2\right)
\ =\ C\left(\sum_{e \in \E_h^{int}} [\![\lambda_h]\!]_e^2 + \sum_{e \subset \Gamma_D} \lambda_D^2\right),
\end{equation*}
together with \eqref{eq:lamjump} and the shape regularity ($|e|$ comparable to $h_D$), gives
\begin{equation*}
\|\lambda_h\|_{L^2(\Omega)}^2 \ \leq\ C \sum_{D \in \D_h}\sum_{e \subset \partial D} \frac{h_D^2}{k_{D,e}^2}\, |r_{D,e}|^2
\ \leq\ C\, k_{\min}^{-1} \sum_{D \in \D_h}\sum_{e \subset \partial D} \frac{h_D}{k_{D,e}}\,|e|\, |r_{D,e}|^2
\ =\ C\, k_{\min}^{-1}\, J_2(u_h, q_h).
\end{equation*}
The second inequality in \eqref{eq:multest} then follows from $J_2 \leq \widetilde J_2$ and the quasi-optimality $\widetilde J_2(u_h,q_h)^{1/2} \leq \widetilde J_2(u_I,q_I)^{1/2}$ with the bound on $\widetilde J_2(u_I,q_I)$ from the proof of Theorem~\ref{thm:h1}.
\end{proof}

We close this section with a duality argument that reduces the $L^2$ error estimate of the pressure to an estimate of the multiplier.

\begin{theorem}[$L^2$ error reduction]
\label{thm:l2}
Let $K$ be constant on each $D \in \D_h$, assume homogeneous Dirichlet data, and assume that the dual problem
\begin{equation}
-\nabla\cdot(K\nabla w) = g \ \ \text{in } \Omega, \qquad w = 0 \ \ \text{on } \partial\Omega,
\label{eq:dual}
\end{equation}
is $H^2$-regular, i.e., $\|w\|_{H^2(\Omega)} \leq C\|g\|_{L^2(\Omega)}$ (for a smooth coefficient this holds, e.g., on convex polygonal domains; for a coefficient jumping across an interface it requires additional geometric compatibility conditions and generally fails, and a duality argument based on piecewise regularity with explicit interface terms would be needed --- the reduction \eqref{eq:l2red} is stated under the regularity assumption as such). Let $u \in H^2(\Omega)$ be the exact solution, and let $(u_h, q_h, \lambda_h)$ solve the Galerkin-enhanced scheme \eqref{eq:enhanced} on triangular or fracture-aligned cut control volumes. Then
\begin{equation}
\|u - u_h\|_{L^2(\Omega)} \ \leq\ C h^2\, |u|_{H^2(\Omega)} + C\,\|\lambda_h\|_{L^2(\Omega)}.
\label{eq:l2red}
\end{equation}
\end{theorem}

\begin{proof}
Set $e := u - u_h$ and let $w$ solve \eqref{eq:dual} with $g = e$. Since the data are homogeneous, $u = u_h = 0$ on $\partial\Omega$, so $e \in H_0^1(\Omega)$; since $e$ is continuous across every edge and the exact flux $K\nabla w\cdot\bn_e$ of the dual solution is single-valued, integration by parts over the control volumes gives, with $a(\phi,\psi) := (K\nabla\phi, \nabla\psi)$,
\begin{equation}
\|e\|_{L^2(\Omega)}^2 = a(e, w) = a(e, w - w_I) + a(\eta, w_I) - a(e_u, w_I),
\label{eq:dualsplit}
\end{equation}
where $w_I, u_I \in S_h$ are the nodal interpolants of $w$ and $u$, $\eta := u - u_I$, and $e_u := u_h - u_I$.

The first term of \eqref{eq:dualsplit} is bounded by the $H^1$ estimate (which holds for the enhanced scheme by Remark~\ref{rem:enhanced}) and the $H^2$ regularity:
\begin{equation}
|a(e, w - w_I)| \ \leq\ C\,|e|_{H^1(\Omega)}\, h\,|w|_{H^2(\Omega)} \ \leq\ C h^2 |u|_{H^2(\Omega)}\, \|e\|_{L^2(\Omega)}.
\label{eq:termA}
\end{equation}
For the second term, integrate by parts on each control volume: since $K$ is constant and $w_I$ is affine on $D$, $\nabla\cdot(K\nabla w_I) = 0$ on $D$, and since $\eta$ is continuous and vanishes on $\partial\Omega$,
\begin{equation*}
a(\eta, w_I) = \sum_{e \in \E_h^{int}} \int_e \eta\, [\![K\nabla w_I\cdot\bn_e]\!]\, ds.
\end{equation*}
The flux continuity of $w$ gives $[\![K\nabla w_I\cdot\bn_e]\!] = [\![K\nabla(w_I - w)\cdot\bn_e]\!]$, a constant on $e$ bounded by $C|w|_{H^2(\omega_e)}$ with $\omega_e$ the union of the control volumes sharing $e$. Combined with $\bigl|\int_e \eta\,ds\bigr| \leq C h^2 |u|_{H^2(\omega_e)}$ (by Cauchy--Schwarz and the standard edge estimate $\|\eta\|_{L^2(e)} \leq C h^{3/2}|u|_{H^2(\omega_e)}$), summation over the edges yields
\begin{equation}
|a(\eta, w_I)| \ \leq\ C h^2 |u|_{H^2(\Omega)}\, |w|_{H^2(\Omega)}.
\label{eq:termB}
\end{equation}
For the third term, define $p^* \in F_h$ edgewise by $p^*|_e := -|e|^{-1}\int_e K\nabla w\cdot\bn_e\,ds$, which is well defined since the dual flux is single-valued across each edge. The consistency functional of the enhanced scheme,
\begin{equation*}
\mathcal{C}(v;p) := \sum_{D \in \D_h}\sum_{e \subset \partial D} \frac{h_D}{k_{D,e}} \bigl( r^I_{D,e},\ p + K_D\,\nabla v\cdot\bn_e \bigr)_e + a(u_I - u, v),
\qquad r^I_{D,e} := \bigl(q_I + K_D\,\nabla u_I\cdot\bn_e\bigr)\big|_e,
\end{equation*}
with $q_I|_e := |e|^{-1}\int_e \bq\cdot\bn_e\,ds$, satisfies the error equation
\begin{equation}
\widetilde s_h((e_u;e_q),(v;p)) + (\nabla_w\!\cdot p, \lambda_h) = -\mathcal{C}(v;p) \qquad \forall (v;p) \in S_h \times F_h,
\label{eq:erroreq}
\end{equation}
where $e_q := q_h - q_I$ and we used $a(u,v) = (f,v)$ for $v \in S_h \cap H_0^1(\Omega)$. Testing \eqref{eq:erroreq} with $(v;p) = (w_I;p^*)$ gives
\begin{equation}
a(e_u, w_I) = -\mathcal{C}(w_I;p^*) - \sum_{D,e} \frac{h_D}{k_{D,e}}\bigl(e_q + K_D\,\nabla e_u\cdot\bn_e,\ c^D_e\bigr)_e - (\nabla_w\!\cdot p^*, \lambda_h),
\label{eq:termC}
\end{equation}
where $c^D_e := p^*|_e + K_D\,\nabla w_I|_D\cdot\bn_e = |e|^{-1}\int_e K_D\,\nabla(w_I - w)|_D\cdot\bn_e\,ds$ is a constant on $e$ bounded by $C|w|_{H^2(D)}$ (recall that $K|_D = K_D$ under the piecewise constant assumption of the theorem). The first two terms of \eqref{eq:termC} are therefore of second order:
\begin{equation}
|\mathcal{C}(w_I;p^*)| \ \leq\ J_2(u_I,q_I)^{1/2}\Bigl(\sum_{D,e} \frac{h_D}{k_{D,e}} |e|\,|c^D_e|^2\Bigr)^{1/2} + |a(\eta,w_I)|
\ \leq\ C h^2 |u|_{H^2(\Omega)}\,|w|_{H^2(\Omega)},
\label{eq:termC1}
\end{equation}
\begin{equation}
\Bigl|\sum_{D,e} \frac{h_D}{k_{D,e}}\bigl(e_q + K_D\,\nabla e_u\cdot\bn_e,\ c^D_e\bigr)_e\Bigr|
\ \leq\ \widetilde J_2(e_u,e_q)^{1/2}\Bigl(\sum_{D,e} \frac{h_D}{k_{D,e}}|e|\,|c^D_e|^2\Bigr)^{1/2}
\ \leq\ C h^2 |u|_{H^2(\Omega)}\,|w|_{H^2(\Omega)},
\label{eq:termC2}
\end{equation}
using $J_2(u_I,q_I)^{1/2} \leq Ch|u|_{H^2(\Omega)}$ from the proof of Theorem~\ref{thm:h1} and $\widetilde J_2(e_u,e_q)^{1/2} \leq \widetilde J_2(u_h,q_h)^{1/2} + \widetilde J_2(u_I,q_I)^{1/2} \leq Ch|u|_{H^2(\Omega)}$ from Remark~\ref{rem:enhanced}; for the second factor, $\sum_{D,e}(h_D/k_{D,e})|e|\,|c^D_e|^2 \leq C k_{\min}^{-1} h^2|w|_{H^2(\Omega)}^2$. The last term of \eqref{eq:termC} is, by the definition of $p^*$ and the weak divergence \eqref{eq:weakdiv},
\begin{equation}
(\nabla_w\!\cdot p^*, \lambda_h) = \sum_D \lambda_D \sum_{e \subset \partial D}\sigma_{D,e}|e|\,p^*|_e
= -\sum_D \lambda_D \int_{\partial D} K\nabla w\cdot\bn\,ds
= \sum_D \lambda_D \int_D e\,d\bx
= (\lambda_h, Q_h e),
\label{eq:termC3}
\end{equation}
since $-\nabla\cdot(K\nabla w) = e$. Collecting \eqref{eq:termA}--\eqref{eq:termC3} and using $|w|_{H^2(\Omega)} \leq C\|e\|_{L^2(\Omega)}$ gives
\begin{equation*}
\|e\|_{L^2(\Omega)}^2 \ \leq\ C h^2 |u|_{H^2(\Omega)}\,\|e\|_{L^2(\Omega)} + C\,\|\lambda_h\|_{L^2(\Omega)}\,\|e\|_{L^2(\Omega)},
\end{equation*}
which proves \eqref{eq:l2red}.
\end{proof}

\begin{remark}[$L^2$ error of the pressure and the multiplier problem]
\label{rem:l2}
Theorem~\ref{thm:l2} reduces the $L^2$ error estimate of the Galerkin-enhanced scheme to an estimate of the multiplier alone: the optimal order $O(h^2)$ follows as soon as $\|\lambda_h\|_{L^2(\Omega)} = O(h^2)$. We collect what is proved, what is observed, the heuristic mechanism, and what remains open.

(i) \emph{Proved.} Proposition~\ref{prop:mult} gives the first-order bound $\|\lambda_h\|_{L^2} \leq Ch|u|_{H^2}$ (which, inserted in \eqref{eq:l2red}, recovers the energy-order $L^2$ estimate that also follows from the Poincar\'e inequality).

(ii) \emph{Observed.} In every experiment of Section~\ref{sec:numerics} with a reference solution, the multiplier decays faster than the proved bound; the least-squares rates (fits of $\log\|\lambda_h\|_{L^2(\Omega)}$ against $\log h$ over each full refinement sequence) are $1.94$ (Example~1), $1.92$ (Example~3), $1.96$/$1.94$/$2.00$ on the Voronoi/hexagonal/quadrilateral families of Example~5, $1.90$/$1.88$ (Examples 6a/6b), $1.85$ (Example~8), and $1.79$ (Example~9), while for the kink problems of Examples~4 and~7, whose solutions are only piecewise $H^2$, the rate is reduced ($1.35$ and $1.25$), in the same proportion as the pressure $L^2$ rate. Example~11 is different in nature: the multiplier amplitude does not vanish there but settles at a nonzero value ($0.66\,P_L$ down to $0.34\,P_L$ over the refinement sequence), because the $\varepsilon$-wide fracture strips are never resolved and the multiplier carries the subgrid pressure correction; cf.\ the discussion in Section~\ref{sec:bench4}.

(iii) \emph{Heuristic.} The jump relation \eqref{eq:lamjump} controls the multiplier jumps by the edge residuals $r_{D,e}$, and the discrete Poincar\'e--Friedrichs inequality of Proposition~\ref{prop:mult} converts them into the first-order global bound, the sharp output of this norm-based argument. The faster decay observed in the smooth experiments indicates an additional cancellation of residuals between adjacent control volumes that the norm argument cannot capture: by \eqref{eq:edgerel}, $\lambda_h$ is a discrete potential whose edge jumps equal the local flux inconsistencies $r_{D,e}$, which converge with full order (Theorem~\ref{thm:flux}).

(iv) \emph{Conjecture.} On shape-regular meshes with piecewise constant $K$ and a solution $u \in H^2(\Omega)$, $\|\lambda_h\|_{L^2(\Omega)} \leq C h^2 |u|_{H^2(\Omega)}$; by Theorem~\ref{thm:l2} this would imply the optimal $L^2$ estimate for the enhanced scheme. These rates support the conjecture on triangular, fracture-cut, Voronoi, hexagonal, quadrilateral, and cut tetrahedral meshes, in two and three dimensions, and for scalar, tensor, and jumping coefficients. A proof requires a superconvergence relation between the multiplier and a local average of the pressure error; the jump estimate \eqref{eq:lamjump} alone cannot deliver the second order. A per-control-volume diagnostic on Example~1 supports such a relation: the multiplier amplitude $|\lambda_D|$ correlates with the mean pressure error $|\bar u_D - \bar u_{h,D}|$ at $0.96$--$0.97$ over $h = 1/16$--$1/64$, with an $h$-independent median ratio $\approx 10$, and both quantities decay like $O(h^2)$; the correlation is weaker ($\approx 0.45$) on the $\cos(\pi x)\cos(\pi y)$ variant, so the relation is problem dependent and remains heuristic. The same question is open already for the original CFO method \cite{CFO_SINUM_2019}.

(v) \emph{Enhanced versus unenhanced scheme.} For the unenhanced scheme \eqref{eq:EulerLagrange} the duality argument additionally leaves a spectral defect between the edge-weighted form $s_h$ and the Galerkin form $a(\cdot,\cdot)$ that cannot be controlled beyond the energy order; this is why Theorem~\ref{thm:l2} is stated for the enhanced variant, which is numerically indistinguishable from the unenhanced scheme at lowest order (Remark~\ref{rem:enhanced}). All experiments of Section~\ref{sec:numerics} use the unenhanced scheme unless the enhanced variant is explicitly named (Remark~\ref{rem:enhanced}).
\end{remark}

\section{Implementation Details}
\label{sec:implementation}

This section describes a complete, reproducible implementation of the lowest-order CFO-VEM. The permeability enters the local systems only through the centroid value $K_D$ in \eqref{eq:gie}, which may be a scalar or a symmetric positive definite tensor; the code used in Section~\ref{sec:numerics} supports both, together with multiple, possibly crossing, fracture lines of arbitrary orientation (Examples 7 and 8), mixed Dirichlet/Neumann boundary conditions and point sources (Example 10). The presentation follows the code that produced the numerical results of Section~\ref{sec:numerics}.

\subsection{Meshes, Control Volumes, and Degrees of Freedom}

The discretization uses two nested partitions:
\begin{itemize}
\item a background partition $\T_h$ supporting the pressure approximation; in the present implementation $\T_h$ is a triangular mesh (the $h\times h$ criss mesh of the unit square generated in the standard iFEM style \cite{iFEM_2009}), on which $S_h$ is the $\mathbb{P}_1$ (equivalently, order-$1$ virtual element) space;
\item the control-volume partition $\D_h$ on which conservation is enforced. Away from fractures, $\D_h = \T_h$. When a fracture (material interface) $\Gamma$ cuts an element $T \in \T_h$, the element is split along $\Gamma$ into two polygonal sub-control-volumes, as detailed in Section~\ref{sec:cutcv}.
\end{itemize}
The edge set $\E_h$ of $\D_h$ consists of all edges of the (sub-)control-volumes, with mesh-restricted (``demi'') edges where a fracture cuts an edge of $\T_h$, plus the fracture segments themselves. Each edge $e \in \E_h$ is assigned a fixed unit normal $\bn_e$, and for each $D$ with $e \subset \partial D$ we set $\sigma_{D,e} = \bn_e \cdot \bn_{\partial D} = \pm 1$.

Three groups of degrees of freedom (dof) are used:
\begin{itemize}
\item one pressure dof per vertex of $\T_h$ (the value of $u_h$ at the vertex), $N_u$ in total;
\item one flux dof per edge $e \in \E_h$ (the constant value of $q_h$ on $e$, representing the normal flux along $\bn_e$), $N_q$ in total;
\item one multiplier dof per control volume $D \in \D_h$, $N_\lambda = \#\D_h$ in total.
\end{itemize}
The global unknown vector is ordered as $[\boldsymbol{\lambda}; \mathbf{u}; \mathbf{q}]$. Note that no pressure dof is introduced at the intersection points of $\Gamma$ with $\T_h$: on every sub-control-volume the pressure is the restriction of the $\mathbb{P}_1$ function of the parent triangle, so that the total number of pressure dofs is independent of the fractures.

\subsection{Closed-form Element Matrices}

Let $D \in \D_h$ be a control volume with edges $e_1,\dots,e_m$, lying in the parent element $T \in \T_h$ with local nodal basis $\phi_1,\phi_2,\phi_3$. On $T$ the gradients $\nabla\phi_i$ are constant; with $\bx_i = (x_i,y_i)$ the vertices of $T$ (counterclockwise), one has
\begin{equation}
\nabla\phi_i = \frac{1}{2|T|}\bigl(y_{i+1}-y_{i+2},\; x_{i+2}-x_{i+1}\bigr), \qquad i = 1,2,3 \ \text{(indices mod $3$)}.
\label{eq:p1grad}
\end{equation}
Set
\begin{equation}
g_{ie} := \bigl(K_D\,\PiD\phi_i\bigr) \cdot \bn_e,
\qquad K_D := K(\bx_D),
\label{eq:gie}
\end{equation}
where $K_D$ is the permeability at the centroid $\bx_D$ of $D$ (constant on $D$; for tensor-valued $K$ the matrix--vector product is taken before the dot product) and $\PiD\phi_i = \nabla\phi_i$ on a triangular parent $T$ being given by \eqref{eq:p1grad}. With the complementary-energy weight of \eqref{eq:J2},
\begin{equation}
w^D_e := \frac{h_D}{k_{D,e}}, \qquad h_D := \sqrt{2|D|}, \qquad k_{D,e} := \bn_e\cdot K_D\,\bn_e,
\label{eq:wDe}
\end{equation}
taken on the (sub-)control-volume $D$ itself, and since the integrands in \eqref{eq:bilinear} are constant on each edge, the local matrices entering the Euler--Lagrange system on $D$ are computed in closed form:
\begin{equation}
\begin{aligned}
A^D_{ij} &= \sum_{e \subset \partial D} w^D_e\, |e|\, g_{ie} g_{je}, \qquad i,j = 1,2,3,\\
E^D_{ie} &= w^D_e\, |e|\, g_{ie}, \qquad\qquad\;\;\, i = 1,2,3,\ e \subset \partial D,\\
B^D &= \operatorname{diag}\bigl(w^D_{e_1}|e_1|,\dots,w^D_{e_m}|e_m|\bigr),\\
F^D_e &= -\sigma_{D,e}\, |e|, \qquad\qquad\quad\; e \subset \partial D.
\end{aligned}
\label{eq:localblocks}
\end{equation}
The local saddle-point system on $D$ is then
\begin{equation}
\begin{bmatrix} A^D & E^D & 0 \\ (E^D)^T & B^D & F^D \\ 0 & (F^D)^T & 0 \end{bmatrix}
\begin{bmatrix} \mathbf{u}_D \\ \mathbf{q}_D \\ \lambda_D \end{bmatrix}
=
\begin{bmatrix} 0 \\ 0 \\ -Q_D f \end{bmatrix},
\label{eq:localsystem}
\end{equation}
where $Q_D f = \int_D f\,d\bx$ is evaluated as in Section~\ref{sec:quad}.

On a genuinely polygonal control volume $D$ with $m$ vertices (Section~\ref{sec:voronoi}), the pressure dofs are the $m$ vertex values of $D$, the projected gradients \eqref{eq:vemprojnodal} are assembled into a matrix $G^D \in \mathbb{R}^{m \times 2}$ with rows
\begin{equation}
G^D_i = \frac{|e_{i-1}|\,\bn_{D,e_{i-1}} + |e_i|\,\bn_{D,e_i}}{2|D|}, \qquad i = 1, \dots, m
\label{eq:GD}
\end{equation}
(indices modulo $m$, $e_i$ the edge from $\bx_i$ to $\bx_{i+1}$, counterclockwise), and $g_{ie} = (K_D G^D_i)\cdot \bn_e$; the blocks \eqref{eq:localblocks} then have dimensions $m$ instead of $3$. The stabilization \eqref{eq:stab} contributes the rank-$(m{-}3)$ matrix
\begin{equation}
A^D \leftarrow A^D + \gamma_D\, (M^D)^T M^D, \qquad
M^D := I_m - \tfrac{1}{m}\mathbf{1}\mathbf{1}^T - X^D (G^D)^T,
\qquad \gamma_D = \operatorname{tr}(A^D)/m,
\label{eq:stabmat}
\end{equation}
where $X^D \in \mathbb{R}^{m\times 2}$ collects the vertex coordinates relative to the vertex average $\bar\bx_D$. Note that $M^D$ annihilates exactly the constants and the two affine modes; on a triangle $M^D = 0$ identically, since $\PiD$ is then the exact $\mathbb{P}_1$ gradient.

\begin{remark}[Sign convention]
The pair $(F^D, -Q_D f)$ in \eqref{eq:localsystem} may be replaced by $(-F^D, Q_D f)$, which merely flips the sign of the multiplier $\lambda_D$. Mixing the two conventions (e.g., $F^D$ with $Q_D f$) destroys the consistency of the scheme and leads to errors that are nearly one order of magnitude larger; this must be avoided in the implementation.
\end{remark}

\subsection{Exact Quadrature on Polygonal Control Volumes}
\label{sec:quad}

All geometric quantities on a polygon $D$ with counterclockwise vertices $\{\bx_k\}_{k=1}^{n}$ are computed exactly by reducing area integrals to edge integrals via the Gauss theorem, and evaluating each edge integral by Simpson's rule (exact for cubics):
\begin{equation}
\begin{aligned}
|D| &= \frac12 \oint_{\partial D} \bx\cdot\bn\,ds, \qquad
\int_D x\,d\bx = \frac12 \oint_{\partial D} x^2 n_1\,ds,\\
\int_D y\,d\bx &= \oint_{\partial D} xy\, n_1\,ds.
\end{aligned}
\label{eq:gauss}
\end{equation}
The centroid is $\bx_c = |D|^{-1}\bigl(\int_D x\,d\bx,\ \int_D y\,d\bx\bigr)$, and the first moments about the centroid,
\begin{equation}
I_1 = \int_D (x - x_c)\,d\bx, \qquad I_2 = \int_D (y - y_c)\,d\bx,
\label{eq:moments}
\end{equation}
are evaluated by the same reduction. The source term is then approximated by
\begin{equation}
Q_D f \approx f(\bx_c)\,|D| + \nabla f(\bx_c)\cdot (I_1, I_2),
\label{eq:load}
\end{equation}
which is exact whenever $f$ is affine on $D$. Since the moment point is the centroid, $I_1 = I_2 = 0$ and \eqref{eq:load} reduces to the centroid (midpoint) rule; the formulas above are nevertheless assembled in the general form \eqref{eq:load} for robustness. The same machinery applies verbatim to triangles, quadrilaterals, and the fracture-aligned polygons of Section~\ref{sec:cutcv}.

In the three-dimensional implementation of Example~9 the same construction is used one dimension up. The geometric quantities (volume, centroid, moments) of each polyhedral control volume are computed exactly by the Gauss theorem, reducing volume integrals to surface integrals over the polygonal faces, which are evaluated by the two-dimensional rule \eqref{eq:gauss}. For integrands that are not polynomials --- the load $f$ and the error metrics --- the polyhedron is split into the fan of tetrahedra joining its centroid to its (triangulated) faces, and each fan tetrahedron carries a $4\times4\times4$ tensor-product Gauss rule ($64$ points) mapped from the unit cube by the Duffy transformation. This 64-point fan-tetrahedron rule evaluates the smooth load on the exact polyhedral geometry: no approximation of the cut surfaces is made, and the quadrature error of the block-source integrals of Example~9 is below $2.7\times10^{-8}$ on every mesh.

\subsection{Fracture-aligned Cut Control Volumes}
\label{sec:cutcv}

Let $\Gamma$ be a polygonal fracture (in the tests of Section~\ref{sec:numerics}, straight lines of arbitrary orientation). Every element $T \in \T_h$ crossed by $\Gamma$ is processed as follows:
\begin{enumerate}
\item Compute the two intersection points $M_1, M_2$ of $\Gamma$ with $\partial T$, and identify the \emph{lone vertex}: the unique vertex of $T$ lying on one side of $\Gamma$.
\item Split $T$ into a triangular sub-control-volume $D_2$ spanned by $M_1, M_2$ and the lone vertex, and a quadrilateral sub-control-volume $D_1$ formed by $M_1, M_2$ and the two remaining vertices, ordered counterclockwise.
\item Assign to each sub-control-volume its own multiplier dof and its own local system \eqref{eq:localsystem}, built with the three pressure dofs of the parent element $T$ (no new pressure dof is created at $M_1, M_2$).
\item The two pieces of each crossed edge of $T$ become separate edges (``demi edges'') of $\E_h$, each carrying its own flux dof; the fracture segment $M_1M_2$ becomes a new edge of $\E_h$ whose single flux dof is shared by $D_1$ and $D_2$ with opposite orientation signs $\sigma_{D,e}$. The single-valued normal flux degree of freedom on the fracture segment is therefore shared by the two sides (no tangential flux continuity across a material interface is represented or generally expected), and mass is conserved exactly on both sides of $\Gamma$.
\end{enumerate}
Both sub-control-volumes are assembled independently (version-2 decoupled treatment); they are coupled only through the shared pressure dofs of $T$ and the shared fracture flux dof.

\begin{remark}[Restriction operator on cut control volumes]
\label{rem:restriction}
The pressure space invoked on a sub-control-volume $D \subsetneq T$ in Sections~3--4 is the restriction of the parent-element space: with $R_D v := v|_D$ for $v \in S_h(T)$ and a triangular parent $T$, the function $v|_T$ is affine, so $\PiD(R_D v) = \nabla v|_D$ exactly by \eqref{eq:p1grad}, and the values of $v$ at the intersection points $M_1, M_2$ are the edge-affine interpolates of the parent nodal values and carry no independent degrees of freedom. The restriction is polynomially consistent --- if $v$ is affine on $T$, then $R_D v$ is the same affine function on $D$ --- which is the consistency entering the patch tests and the analysis; for multiply cut elements the same argument applies to each polygonal piece, $v|_T$ being globally affine. The stabilization is assembled once per parent element with $\gamma = \operatorname{tr}(A^T)/m$ (cf.\ \eqref{eq:stabmat}); on a triangular parent every nodal pattern is affine, so it vanishes identically and contributes nothing on the cut meshes of this paper. The theory of Sections~3--4 therefore covers the two situations used in the experiments: control volumes that are themselves virtual element polygons ($\D_h = \T_h$, Example~5, with Proposition~\ref{prop:stab}), and subcells $D \subsetneq T$ of a triangular parent carrying the restricted pressure space (Examples 2--4 and 6--8).
\end{remark}

The procedure is not restricted to a single axis-aligned fracture. For a fracture of arbitrary orientation the two intersection points and the lone vertex are computed with respect to the line $\{\bx:\bn_\Gamma\cdot\bx = c\}$ instead of a vertical line, and everything else is unchanged (Example 8). When several fractures cross the same element, the element is clipped recursively by the fracture half-planes and decomposes into one polygonal sub-control-volume per nonempty sign pattern of the fracture family; a junction of two or more fractures then becomes a shared vertex of the incident sub-control-volumes, and the fracture segments meeting there carry their own flux dofs, so flux continuity at the junction is enforced exactly as on any other interior edge (Examples 7, 9, and 10). All cuts are performed by the same Sutherland--Hodgman half-plane clipping used in Section~\ref{sec:voronoi}, and the resulting sub-control-volumes can be triangles, quadrilaterals, pentagons, or hexagons depending on how the fractures meet the element.

The shape quality of the cut control volumes was recorded on the meshes of Examples~7 and~8: on Example~7 ($1/h = 8$--$64$) the partition contains $144$--$8320$ control volumes with $16$--$128$ cut parent elements, and on Example~8 it contains $220$--$8900$ control volumes with $66$--$676$ cut parents. The fracture intersection points come arbitrarily close to the background vertices: the minimum relative distance $\min d/h$ entering assumption (M4) of Section~3 is as small as $6.0\times10^{-4}$ (Example~7, $1/h = 32$), so these meshes violate (M4) and lie strictly outside the theory of Sections~3--4; correspondingly the minimum relative edge length $\min|e|/h_D$ reaches $1.2\times10^{-3}$ and the minimum relative area $\min|D|/h^2$ reaches $3.1\times10^{-7}$. The interior angles, however, stay bounded away from zero by the fracture inclinations ($\geq 15^\circ$ in Example~7 and $\geq 12^\circ$ in Example~8), and the vertex counts remain small (three to six). The computations on these meshes are stable and optimally convergent (Examples 7--8); a theoretical treatment of such small-edge configurations could follow the lines of \cite{BrennerSung_2018} but is not pursued here.

\subsection{Assembly, Boundary Conditions, and Linear Solution}
\label{sec:assembly}

The global system is assembled control-volume by control-volume from \eqref{eq:localsystem} using the dof maps $D \mapsto $ (parent pressure vertices; incident edges; multiplier index), resulting in the symmetric indefinite system
\begin{equation}
\mathcal{A}\,
\begin{bmatrix} \boldsymbol{\lambda} \\ \mathbf{u} \\ \mathbf{q} \end{bmatrix}
= \mathbf{b},
\qquad
\mathcal{A} \ \text{sparse, symmetric, indefinite.}
\label{eq:globalsystem}
\end{equation}
Dirichlet boundary conditions $u = u_D$ on $\Gamma_D$ are imposed on the pressure dofs only, by symmetric elimination: with $T = \operatorname{diag}(1 - \chi_D)$, where $\chi_D$ is the characteristic vector of the Dirichlet pressure dofs, the system matrix is replaced by $\mathcal{A}_D = T\mathcal{A}T + \operatorname{diag}(\chi_D)$ and the right-hand side is modified accordingly. This preserves symmetry. Neumann data $\bq\cdot\bn = g_N$ on $\Gamma_N$ are imposed by prescribing the flux dofs on the Neumann edges to the value $g_N\cdot\bn_e$ (again by symmetric elimination); homogeneous Neumann (no-flow) data simply fix those flux dofs to zero, cf.\ Examples 10 and 12.

The resulting system is solved by a sparse direct solver (the SuperLU sparse $LU$ factorization invoked through \texttt{scipy.sparse.linalg.spsolve}); the computed solutions satisfy the algebraic conservation constraint to the solver precision (relative residuals below $10^{-13}$ in all tests). For large-scale problems, MINRES with a block preconditioner \cite{BenziGolubLiesen_2005} --- e.g., an algebraic multigrid for the weighted graph Laplacian $L_h$, in the spirit of the block preconditioners for mixed-dimensional fracture problems of \cite{BudisaHu_2021} --- is a natural alternative.

The conditioning of the saddle-point system \eqref{eq:globalsystem} is documented in Table~\ref{tab:condh} and in the contrast sweep reported below. Here $\kappa_2(\mathcal{A}_D)$ is the spectral condition number of the symmetric indefinite matrix after Dirichlet elimination, computed from the dominant eigenvalues of both spectral branches and the eigenvalue of smallest modulus (shift-invert at the origin), and $\kappa_2(L_h)$ is that of the multiplier Schur complement $L_h = B M^{-1} B^T$ of \eqref{eq:globalsystem} ($B$ the flux--multiplier coupling, $M$ the pressure--flux principal block), i.e., the weighted graph Laplacian of the control-volume dual graph with conductances of the order of the transmissibilities $k_{D,e}|e|/h_D$; $L_h$ is symmetric positive definite (on the zero-mean quotient space in the pure Neumann case, cf.\ Remark~\ref{rem:pureneumann}). The last column records unpreconditioned MINRES iterations to a \emph{true} relative residual $\|\mathbf{b} - \mathcal{A}_D\mathbf{x}\|/\|\mathbf{b}\| \leq 10^{-6}$: the internal MINRES stopping estimate lags the true residual by several orders of magnitude on these indefinite systems, so the true residual is monitored directly and the iteration count is capped at $2\times10^{4}$.

Table~\ref{tab:condh} reports the mesh dependence on the smooth problem of Example~1 and on the kink problem of Example~4 (contrast $1/0.01$): $\kappa_2(\mathcal{A}_D)$ grows like $h^{-2}$ in both cases (successive ratios $4.0$--$4.2$), as expected for a discretization of a second-order operator, while $\kappa_2(L_h)$ is essentially mesh-independent for the uniform coefficient ($6.98$--$8.85$) and grows only slowly at the contrast $1/0.01$ ($1.7\times10^3$--$9.7\times10^3$). The contrast dependence is documented on the Example-4 geometry at $1/h = 32$, with the permeability right of the interface rescaled by $R \in \{10^{-6}, \dots, 10^{6}\}$: $\kappa_2(\mathcal{A}_D)$ grows roughly quadratically in $\max(R, 1/R)$, from $3.8\times10^{5}$ at $R = 1$ to $1.1\times10^{11}$ at $R = 10^{-6}$ and $3.0\times10^{17}$ at $R = 10^{6}$---where the smallest-magnitude eigenvalue reaches the roundoff level, so the value is at the resolution limit of double precision---whereas $\kappa_2(L_h)$ grows only linearly and stays below $5.7\times10^{7}$, three to ten orders of magnitude below $\kappa_2(\mathcal{A}_D)$ throughout the sweep. This separation is a direct consequence of the complementary-energy weighting $h_D/k_{D,e}$ of \eqref{eq:J2}, which equalizes the scaling of the pressure block and the flux--multiplier coupling between low- and high-permeability control volumes (cf.\ the discussion after \eqref{eq:J2}), and it makes the Schur complement the natural object to precondition. The MINRES counts quantify the same point: on the smooth problem the iteration count grows steadily (a factor $3.4$--$4.1$ per refinement), while at contrast $R \geq 10^2$ or $R \leq 10^{-4}$ the true residual at the $2\times10^{4}$ cap stagnates far above the tolerance (between $4.6\times10^{-5}$ at $R = 10^{-6}$ and $6.1\times10^{-1}$ at $R = 10^{6}$)---unpreconditioned MINRES is then useless, and a block preconditioner for $L_h$ (e.g., an algebraic multigrid for weighted graph Laplacians) is indispensable. All experiments of Section~\ref{sec:numerics} use sparse direct solves, whose relative residuals stay below $10^{-13}$ on every mesh.

\begin{table}[H]
\centering\footnotesize
\setlength{\tabcolsep}{4.5pt}
\caption{Conditioning of the saddle-point system \eqref{eq:globalsystem} versus the mesh size: spectral condition number of the Dirichlet-eliminated matrix $\mathcal{A}_D$ and of the multiplier Schur complement $L_h$, and unpreconditioned MINRES iterations to a true relative residual $10^{-6}$. $N_{\mathrm{dof}}$ counts the free degrees of freedom after elimination. $^\dagger$MINRES stopped by its internal criterion at $11\,958$ iterations with true residual $4.2\times10^{-6}$. $^\ddagger$tolerance not reached within the $2\times10^4$ iteration cap; the true residual at the cap is given in parentheses.}
\label{tab:condh}
\begin{tabular}{|c|c|c|c|c|c|}
\hline
case & $1/h$ & $N_{\mathrm{dof}}$ & $\kappa_2(\mathcal{A}_D)$ & $\kappa_2(L_h)$ & MINRES it. \\
\hline
Ex.~1 & 8  & 385   & 2.353e+03 & 6.980e+00 & 298 \\
Ex.~1 & 16 & 1537  & 9.768e+03 & 7.938e+00 & 1217 \\
Ex.~1 & 32 & 6145  & 3.943e+04 & 8.512e+00 & 4198 \\
Ex.~1 & 64 & 24577 & 1.581e+05 & 8.845e+00 & 11958$^\dagger$ \\
\hline
Ex.~4 & 8  & 434   & 1.725e+04 & 1.690e+03 & 2710 \\
Ex.~4 & 16 & 1634  & 4.596e+04 & 3.016e+03 & 9736 \\
Ex.~4 & 32 & 6338  & 1.574e+05 & 3.799e+03 & $>$20000$^\ddagger$ ($1.0\times10^{-4}$) \\
Ex.~4 & 64 & 24962 & 6.516e+05 & 9.688e+03 & $>$20000$^\ddagger$ ($1.4\times10^{-2}$) \\
\hline
\end{tabular}
\end{table}

\begin{algorithm}[H]
\caption{CFO-VEM solver with fracture-aligned cut control volumes}
\label{alg:cfovem}
\begin{algorithmic}
\STATE {\bf Input:} background mesh $\T_h$, fracture $\Gamma$, source $f$, boundary data $u_D$
\STATE {\bf Output:} pressure $u_h$, locally conservative flux $q_h$
\STATE Build the control-volume partition $\D_h$: split each element crossed by $\Gamma$ into a quadrilateral and a triangular sub-control-volume (Section~\ref{sec:cutcv})
\STATE Build the edge set $\E_h$ (uncut edges, demi edges, fracture segments) and the orientation signs $\sigma_{D,e}$
\FOR{each control volume $D \in \D_h$}
    \STATE Compute $|D|$, $\bx_c$, $(I_1,I_2)$ by the exact polygon quadrature \eqref{eq:gauss}--\eqref{eq:moments}
    \STATE Compute $A^D, E^D, B^D, F^D$ in closed form \eqref{eq:localblocks} (with the stabilization \eqref{eq:stabmat} on non-triangular cells) and the load \eqref{eq:load}
    \STATE Assemble the local system \eqref{eq:localsystem} into the global system \eqref{eq:globalsystem}
\ENDFOR
\STATE Impose Dirichlet conditions on the pressure dofs by symmetric elimination
\STATE Solve \eqref{eq:globalsystem} by a sparse direct solver
\RETURN $(u_h, q_h)$
\end{algorithmic}
\end{algorithm}

\subsection{Genuinely Polygonal Meshes}
\label{sec:voronoi}

The implementation also accepts control volumes that are not derived from a triangular background mesh at all: for the experiments of Example 5 the partition $\D_h$ is a Lloyd-relaxed Voronoi diagram of the unit square, a regular hexagonal tiling, or a (possibly perturbed) quadrilateral grid. The Voronoi meshes are generated from random seeds relaxed by Lloyd iterations; each cell is computed by half-plane clipping against its Delaunay neighbours and the boundary of $\Omega$, and edges shorter than $0.2/\sqrt{N_{\text{cells}}}$ are collapsed by merging their endpoints, a standard mesh-quality cleanup \cite{MFD_2014} that removes the near-degenerate edges of random Voronoi diagrams. The degree-of-freedom layout is unchanged: one pressure dof per mesh vertex, one flux dof per edge, one multiplier dof per cell, with the local matrices \eqref{eq:localblocks}, \eqref{eq:GD}--\eqref{eq:stabmat}. As a cross-validation, a triangular mesh was passed through the polygonal code path ($m = 3$, $G^D$ from \eqref{eq:GD}, stabilization active): the resulting pressure field agrees with the triangular implementation to $6.1\times 10^{-15}$ in the maximum norm, confirming numerically that on triangular cells the stabilized polygonal scheme is identical to the original scheme.

\section{Numerical Experiments}
\label{sec:numerics}

All experiments except Examples 9 and 11 are performed on the unit square $\Omega = (0,1)^2$ using the implementation described in Section~\ref{sec:implementation}. The permeability is $K = I$ in Examples 1--3 and 5, a scalar jumping across one fracture in Examples 4 and 7, a H\"older-continuous anisotropic tensor in Example 6, a scalar jumping into the quadrilateral block of a five-fracture network with seven junctions in Example 8, and into the tetrahedral block of a three-dimensional four-fracture network in Example 9, a piecewise constant scalar jumping by six orders of magnitude between the $63$ fractures and the matrix in the Benchmark 4 geometry of Example 11, and a highly heterogeneous saturation-dependent scalar field in Example 12. Dirichlet data are imposed on the whole boundary except in Example 10, which is a pure Neumann problem driven by point sources, Example 11, where the left and right boundaries carry Dirichlet data and the remaining boundary is no-flow Neumann, and Example 12, where the inflow/outflow parts carry Dirichlet data and the remaining boundary is no-flow Neumann. The background mesh $\T_h$ is the uniform triangular mesh with mesh size $h$, except in Example 5, where genuinely polygonal meshes (Section~\ref{sec:voronoi}) are used, in Examples 7 and 8, where the partitions are deliberately chosen non-aligned with the fractures, and in Example 9, where the unit cube is split into $6N^3$ tetrahedra.

\subsection{Error Metrics}

For a test with exact solution $(u,\bq)$ we report the following quantities:
\begin{itemize}
\item the pressure errors
\begin{equation*}
e_0 := \|u - u_h\|_{L^2(\Omega)}, \qquad
e_1 := \|\nabla(u - u_h)\|_{L^2(\Omega)},
\end{equation*}
computed elementwise with a tensor-product $10 \times 10$ Gauss rule mapped to each triangle by the Duffy transformation (on the genuinely polygonal cells of Example 5, $e_1 := \|\nabla u - \PiD u_h\|_{L^2(\Omega)}$ is evaluated cellwise by a fan quadrature, and $e_0$ is the $L^2$ error of the continuous piecewise linear interpolant of the nodal values on the fan triangulation of each cell);
\item the flux error and the value of the optimization functional
\begin{equation*}
\varepsilon_q := |\!|\!| \bq - q_h |\!|\!|_{\E_h} = \Bigl(\sum_{D\in\D_h}\sum_{e \subset \partial D} \frac{h_D}{k_{D,e}} \int_e \bigl|q_h - \bq\cdot\bn_e\bigr|^2 ds\Bigr)^{1/2},
\qquad
J_2^{1/2} := J_2(u_h, q_h)^{1/2},
\end{equation*}
where $\varepsilon_q$ uses the same $h_D/k_{D,e}$-weighted edge norm as Theorem~\ref{thm:flux} (interior edges are counted once per adjacent control volume, as in \eqref{eq:J2}), evaluated with an 8-point Gauss rule on each edge;
\item the multiplier norm $\|\lambda_h\|_{L^2(\Omega)}$;
\item the conservation residuals
\begin{equation*}
r_{\text{alg}} := \max_{D \in \D_h} \Bigl|\int_{\partial D} q_h \cdot \bn\,ds - Q_D f\Bigr|,
\quad
r_{\text{quad}} := \max_{D \in \D_h} \Bigl|Q_D f - \int_D f\,d\bx\Bigr|,
\end{equation*}
measuring, respectively, the algebraic violation of the constraint and the consistency error of the load quadrature \eqref{eq:load}. Both residuals are absolute quantities: $r_{\text{alg}}$ has the dimension of a total flux across $\partial D$ and is to be read against the local flux scale (the well rate $Q$ in Example~10, or $|\bq|\,|\partial D|$ in general), and $r_{\text{quad}}$ has the dimension of a cell source; the two differ by orders of magnitude precisely because the former is an algebraic, solver-tolerance quantity while the latter is a quadrature error decaying with $h$.
\end{itemize}

\subsection{Example 1: Smooth Solution, Triangular Control Volumes}

The first test uses the exact solution
\begin{equation*}
u(x,y) = \sin(\pi x)\sin(\pi y), \qquad f = 2\pi^2 \sin(\pi x)\sin(\pi y),
\end{equation*}
with $\D_h = \T_h$ (no fracture). Table~\ref{tab:ex1} reports the errors and the estimated convergence rates. The pressure converges with the optimal orders $O(h^2)$ in $L^2$ and $O(h)$ in $H^1$, in agreement with Theorem~\ref{thm:h1}; the flux error and the optimization functional converge with the optimal order $O(h)$, confirming Theorem~\ref{thm:flux}. The observed $O(h^2)$ $L^2$ rate is consistent with the numerical findings reported for the triangular CFO method in \cite{CFO_SINUM_2019}, where the $L^2$ analysis was left open; for the present method the $L^2$ estimate is reduced to an optimal multiplier estimate by Theorem~\ref{thm:l2} (see Remark~\ref{rem:l2}). The multiplier $\lambda_h$ converges to zero with order $O(h^2)$: since the exact flux satisfies the constraint, the multiplier measures the inconsistency of the discrete system and vanishes with the mesh size, cf.\ \cite{CFO_SINUM_2019}. The algebraic conservation residual $r_{\text{alg}}$ is of the order of the linear solver precision ($10^{-13}$ or smaller) on every mesh, while $r_{\text{quad}}$ decays like $O(h^4)$; the local mass conservation is therefore satisfied exactly on every control volume for the discrete source $Q_h f$.

\begin{table}[H]
\centering\footnotesize
\setlength{\tabcolsep}{3.5pt}
\caption{Example 1: errors and convergence rates of the CFO-VEM on triangular control volumes.}
\label{tab:ex1}
\begin{tabular}{|c|c|c|c|c|c|c|c|c|c|}
\hline
$1/h$ & $N_{\text{dof}}$ & $e_0$ & rate & $e_1$ & rate & $\varepsilon_q$ & rate & $J_2^{1/2}$ & rate \\
\hline
4  & 113   & 1.312e-01 & --   & 8.826e-01 & --   & 8.233e-01 & --   & 2.111e+00 & --   \\
8  & 417   & 3.814e-02 & 1.78 & 4.401e-01 & 1.00 & 3.745e-01 & 1.14 & 1.116e+00 & 0.92 \\
16 & 1601  & 9.999e-03 & 1.93 & 2.187e-01 & 1.01 & 1.806e-01 & 1.05 & 5.668e-01 & 0.98 \\
32 & 6273  & 2.533e-03 & 1.98 & 1.091e-01 & 1.00 & 8.936e-02 & 1.02 & 2.846e-01 & 0.99 \\
64 & 24833 & 6.353e-04 & 2.00 & 5.453e-02 & 1.00 & 4.456e-02 & 1.00 & 1.424e-01 & 1.00 \\
\hline
\end{tabular}
\end{table}

The corresponding multiplier norms are $\|\lambda_h\|_0 = 4.651$e-$01$, $1.319$e-$01$, $3.427$e-$02$, $8.657$e-$03$, $2.170$e-$03$ (rate $\approx 2.0$), and the load consistency residuals are $r_{\text{quad}} = 2.02$e-$02$, $1.31$e-$03$, $8.23$e-$05$, $5.16$e-$06$, $3.22$e-$07$ (rate $\approx 4.0$, as expected from the centroid rule, whose error on each control volume is $O(h_D^2 |D|)$).

\begin{table}[H]
\centering\small
\setlength{\tabcolsep}{5.5pt}
\caption{Example 1: comparison with the standard $\mathbb{P}_1$ finite element method on the same meshes (same pressure degrees of freedom). The pressure accuracy of the CFO-VEM is comparable to that of the $\mathbb{P}_1$ FEM, which does not provide a locally conservative flux.}
\label{tab:femcompare}
\begin{tabular}{|c|c|c|c|c|}
\hline
$1/h$ & FEM $e_0$ & CFO-VEM $e_0$ & FEM $e_1$ & CFO-VEM $e_1$ \\
\hline
4  & 1.058e-01 & 1.312e-01 & 8.505e-01 & 8.826e-01 \\
8  & 2.882e-02 & 3.814e-02 & 4.335e-01 & 4.401e-01 \\
16 & 7.372e-03 & 9.999e-03 & 2.177e-01 & 2.187e-01 \\
32 & 1.854e-03 & 2.533e-03 & 1.090e-01 & 1.091e-01 \\
64 & 4.641e-04 & 6.353e-04 & 5.452e-02 & 5.453e-02 \\
\hline
\end{tabular}
\end{table}

Table~\ref{tab:femcompare} compares the CFO-VEM pressure errors with those of the standard $\mathbb{P}_1$ finite element method on the same meshes. The two methods converge with the same rates and, asymptotically, almost identical constants; the CFO-VEM additionally delivers a flux that is exactly locally conservative on every control volume.

\begin{table}[H]
\centering\small
\setlength{\tabcolsep}{4.5pt}
\caption{Example 1: head-to-head comparison with the lowest-order Raviart--Thomas mixed finite element method (RT0) \cite{BrezziFortin_1991} on the same triangular meshes. Reported are the number of degrees of freedom $N_{\mathrm{dof}}$, the number of stored nonzeros (nnz) of the linear system handed to the sparse direct solver (for the CFO-VEM this is the Dirichlet-eliminated free system; RT0 imposes the boundary condition weakly without elimination), the pressure $L^2$ error ($\|u-p_h\|_0$ of the piecewise constant RT0 pressure, $e_0 = \|u-u_h\|_0$ of the continuous CFO-VEM pressure), and the edge-flux error $\varepsilon_q$ of Section~\ref{sec:numerics}, which is defined identically for the two methods (both numerical fluxes are piecewise constant in the edge-normal direction, and every interior edge is counted once per adjacent cell in both cases). For a like-for-like comparison both methods use the same near-exact quadrature of the source term here; the CFO-VEM column therefore differs marginally from Table~\ref{tab:ex1}, where the centroid-based load of the production runs is used. The local divergence residual $\max_D\bigl|\int_{\partial D} q_h\cdot\bn\,ds - \int_D f\,d\bx\bigr|$ is below $3\times10^{-15}$ (RT0) and $2\times10^{-14}$ (CFO-VEM) on every mesh: both methods are exactly locally conservative.}
\label{tab:rt0ex1}
\begin{tabular}{|c|c|c|c|c|c|c|c|c|}
\hline
 & \multicolumn{4}{c|}{RT0 mixed FEM} & \multicolumn{4}{c|}{CFO-VEM} \\
\hline
$1/h$ & $N_{\mathrm{dof}}$ & nnz & $\|u-p_h\|_0$ & $\varepsilon_q$ & $N_{\mathrm{dof}}$ & nnz & $e_0$ & $\varepsilon_q$ \\
\hline
4  & 88    & 440     & 1.287e-01 & 7.162e-01 & 113   & 477     & 1.422e-01 & 8.319e-01 \\
8  & 336   & 1744    & 6.517e-02 & 3.567e-01 & 417   & 2345    & 4.187e-02 & 3.770e-01 \\
16 & 1312  & 6944    & 3.269e-02 & 1.781e-01 & 1601  & 10309   & 1.101e-02 & 1.810e-01 \\
32 & 5184  & 27712   & 1.636e-02 & 8.904e-02 & 6273  & 43301   & 2.792e-03 & 8.941e-02 \\
64 & 20608 & 110720  & 8.181e-03 & 4.452e-02 & 24833 & 177325  & 7.004e-04 & 4.456e-02 \\
\hline
\end{tabular}
\end{table}

Table~\ref{tab:rt0ex1} positions the CFO-VEM against the classical locally conservative method. On triangular meshes the two conservative fluxes are practically indistinguishable: both converge with the optimal order $O(h)$ in the weighted edge norm $\varepsilon_q$, with constants within $20\%$ of each other. The essential differences lie elsewhere. First, the pressure rows of Table~\ref{tab:rt0ex1} contrast \emph{different approximation spaces} and are not a like-for-like statement about methods of equal approximation power: the RT0 pressure is piecewise constant and converges with order $O(h)$, while the CFO-VEM pressure is a continuous ($\mathbb{P}_1$, in general lowest-order virtual element) function and converges with order $O(h^2)$; at $1/h = 64$ the pressure error is more than eleven times smaller for a comparable number of degrees of freedom ($24\,833$ versus $20\,608$). The like-for-like comparison is the flux error discussed above, where the two methods agree to within $20\%$ at the same order $O(h)$. Second, the RT0 element is restricted to simplices (or rectangles), whereas the CFO-VEM applies unchanged to arbitrary polygonal cells and fracture-cut control volumes (Examples 2--9); Example 7 quantifies what this buys on a fracture problem. Finally, the algebraic cost of the two methods is of the same order: the systems handed to the sparse direct solver have between $440$ and $110\,720$ (RT0) and between $477$ and $177\,325$ (CFO-VEM) stored nonzeros on the five meshes, a ratio of $1.08$--$1.60$ that mirrors the ratio of degrees of freedom; the CFO-VEM figure counts the Dirichlet-eliminated free system ($24\,577$ unknowns at $1/h = 64$, versus $20\,608$ for the uneliminated RT0 system).

\begin{remark}[Validation against published CFO results]
As a cross-check of the implementation, the test of \cite[Table 1]{CFO_SINUM_2019} ($u = \cos(\pi x)\cos(\pi y)$) was reproduced. The $L^2$ pressure errors computed by the present code are $9.402$e-$02$, $2.802$e-$02$, $7.433$e-$03$, $1.890$e-$03$ for $1/h = 4, 8, 16, 32$, against the published values $9.53$e-$02$, $2.92$e-$02$, $7.80$e-$03$, $1.99$e-$03$; the $H^1$ errors show the same agreement (e.g., $8.527$e-$01$ versus $8.60$e-$01$ at $1/h = 4$). The small deviations are attributed to the different quadrature used in the error evaluation (the present code uses near-exact quadrature, while the errors in \cite{CFO_SINUM_2019} were evaluated with a low-order rule on the reference triangle); the convergence rates coincide.
\end{remark}

\subsection{Example 2: Constant-Solution Patch Test on Cut Control Volumes}

The second test is a patch test on the fracture-aligned cut meshes of Section~\ref{sec:cutcv}: the interface $\Gamma = \{x = 0.4\}$ cuts the background mesh, and the exact solution is the constant $u \equiv 1$ (hence $f = 0$ and $\bq \equiv 0$). A conservative discretization must reproduce this solution exactly. Table~\ref{tab:ex2} shows that all errors are at the level of the machine precision for every mesh size: the CFO-VEM passes the patch test on polygonal cut control volumes, including the exact flux balance $\int_{\partial D} q_h\cdot\bn\,ds = 0$ on every sub-control-volume. The same test with the linear solution $u = x + 2y$ (hence the constant exact flux $\bq = -(1,2)^T$, which lies in the discrete flux space) yields errors of the same order, e.g., $e_0 = 1.0$e-$15$, $e_1 = 1.2$e-$14$, $\varepsilon_q = 8.3$e-$15$ for $h = 1/8$: the scheme reproduces linear pressure fields and constant fluxes exactly on the fracture-aligned meshes.

\begin{table}[H]
\centering\small
\setlength{\tabcolsep}{5pt}
\caption{Example 2: patch test ($u \equiv 1$) on cut meshes with interface $x=0.4$. All errors are at machine precision.}
\label{tab:ex2}
\begin{tabular}{|c|c|c|c|c|c|}
\hline
$1/h$ & $N_{\text{dof}}$ & $e_0$ & $e_1$ & $\varepsilon_q$ & $r_{\text{alg}}$ \\
\hline
4  & 138   & 1.804e-16 & 1.351e-15 & 1.019e-15 & 2.35e-17 \\
8  & 466   & 5.419e-16 & 4.985e-15 & 3.262e-15 & 1.85e-17 \\
16 & 1698  & 9.093e-16 & 1.140e-14 & 6.827e-15 & 4.29e-17 \\
32 & 6466  & 7.231e-15 & 4.807e-14 & 3.182e-14 & 4.92e-17 \\
64 & 25218 & 4.061e-14 & 2.214e-13 & 1.440e-13 & 2.43e-16 \\
\hline
\end{tabular}
\end{table}

\subsection{Example 3: Smooth Solution on Fracture-aligned Cut Meshes}

\begin{figure}[H]
\centering
\includegraphics[width=0.98\textwidth]{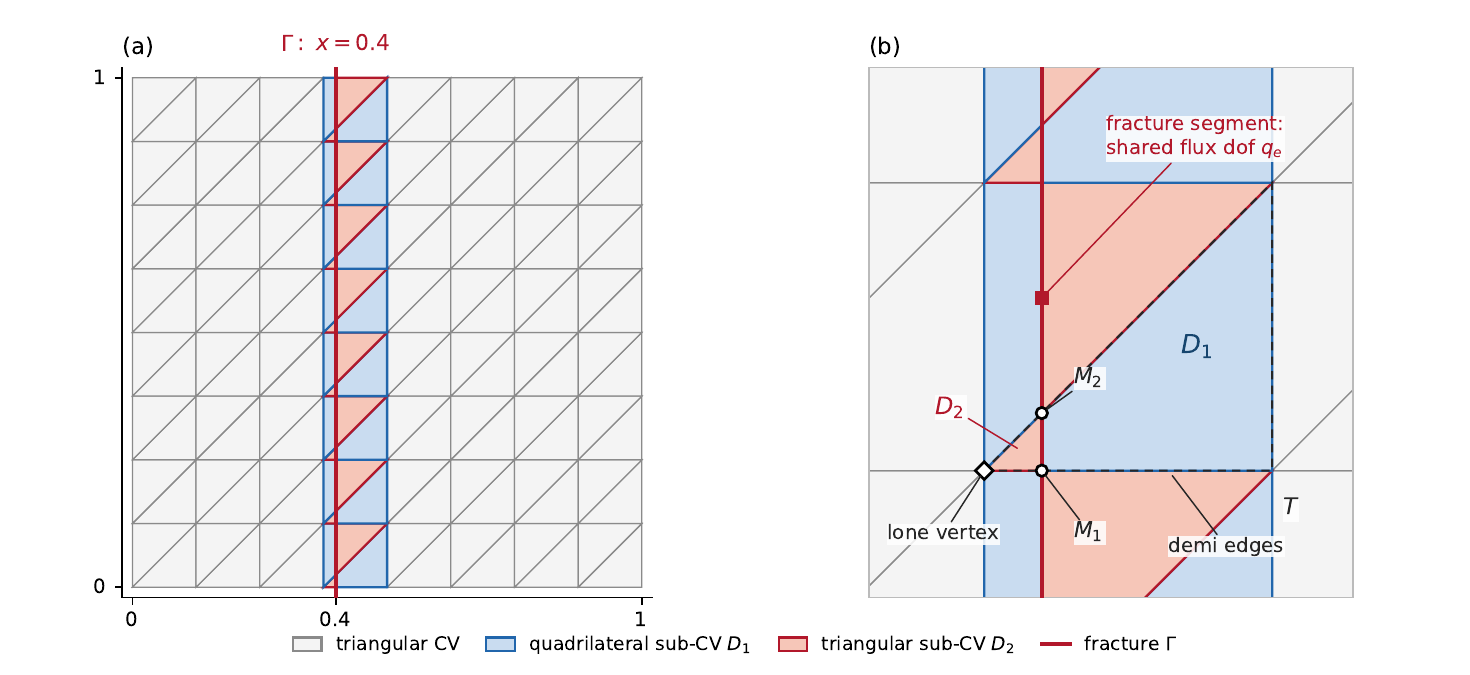}
\caption{Example 3, fracture-aligned cut control volumes. (a) Cut mesh with $h = 1/8$: the background elements crossed by the fracture $\Gamma = \{x = 0.4\}$ are split along $\Gamma$ into quadrilateral (blue) and triangular (pink) sub-control-volumes. (b) Zoom on a crossed background element $T$ (dashed outline): the intersection points $M_1, M_2$ of $\Gamma$ with $\partial T$, the lone vertex of $T$, the quadrilateral sub-control-volume $D_1$ and the triangular sub-control-volume $D_2$; every fracture segment carries a single flux dof shared by the two adjacent sub-control-volumes (one such dof is marked by a square), and the two pieces of each crossed edge become demi edges.}
\label{fig:cutmesh}
\end{figure}

The third test repeats Example 1 ($u = \sin(\pi x)\sin(\pi y)$) on the cut meshes with interface $\Gamma = \{x = 0.4\}$. Each crossed element is split into a quadrilateral and a triangular sub-control-volume, and the fracture segments carry additional flux dofs, so that $N_{\text{dof}}$ is slightly larger than in Example 1. Figure~\ref{fig:cutmesh} shows a cut control-volume mesh: the elements crossed by $\Gamma$ are split along the interface into quadrilateral and triangular sub-control-volumes.

Table~\ref{tab:ex3} reports the errors. All convergence rates are identical to those of Example 1: $O(h^2)$ for $e_0$, $O(h)$ for $e_1$, $\varepsilon_q$ and $J_2^{1/2}$, and $O(h^2)$ for $\|\lambda_h\|_0$. Moreover, the error levels match those of Example 1 to within a few percent, showing that the fracture-aligned cut treatment does not degrade the accuracy. The algebraic conservation residual remains at solver precision on every sub-control-volume, including the quadrilateral and triangular cells adjacent to the fracture.

\begin{table}[H]
\centering\footnotesize
\setlength{\tabcolsep}{3.5pt}
\caption{Example 3: errors and convergence rates of the CFO-VEM on fracture-aligned cut meshes (interface $x = 0.4$).}
\label{tab:ex3}
\begin{tabular}{|c|c|c|c|c|c|c|c|c|c|}
\hline
$1/h$ & $N_{\text{dof}}$ & $e_0$ & rate & $e_1$ & rate & $\varepsilon_q$ & rate & $J_2^{1/2}$ & rate \\
\hline
4  & 138   & 1.369e-01 & --   & 8.919e-01 & --   & 8.204e-01 & --   & 2.044e+00 & --   \\
8  & 466   & 3.894e-02 & 1.81 & 4.412e-01 & 1.02 & 3.770e-01 & 1.12 & 1.110e+00 & 0.88 \\
16 & 1698  & 1.011e-02 & 1.95 & 2.188e-01 & 1.01 & 1.808e-01 & 1.06 & 5.640e-01 & 0.98 \\
32 & 6466  & 2.573e-03 & 1.97 & 1.092e-01 & 1.00 & 8.942e-02 & 1.02 & 2.842e-01 & 0.99 \\
64 & 25218 & 6.398e-04 & 2.01 & 5.453e-02 & 1.00 & 4.457e-02 & 1.00 & 1.423e-01 & 1.00 \\
\hline
\end{tabular}
\end{table}

\begin{figure}[H]
\centering
\includegraphics[width=0.95\textwidth]{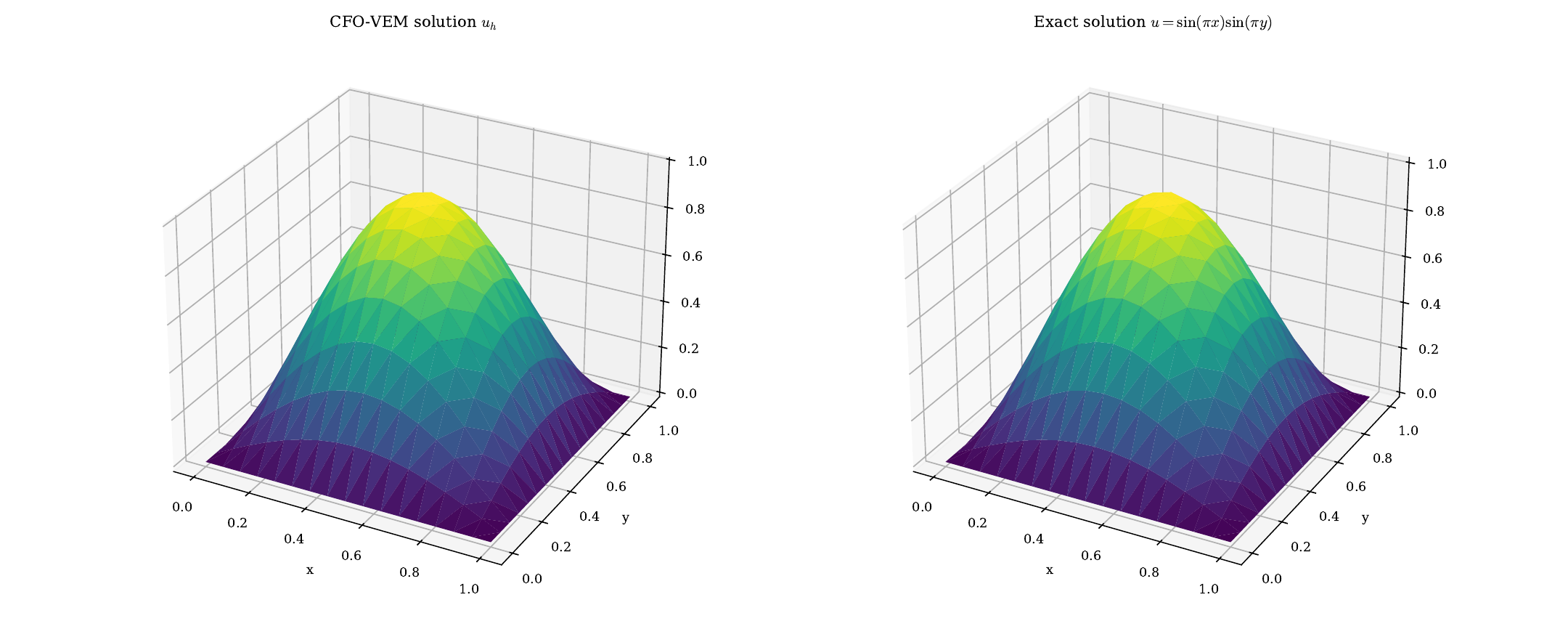}
\caption{Example 3: computed pressure $u_h$ (left) and exact solution (right) on the cut mesh with $h = 1/16$.}
\label{fig:solution}
\end{figure}

\begin{figure}[H]
\centering
\includegraphics[width=0.75\textwidth]{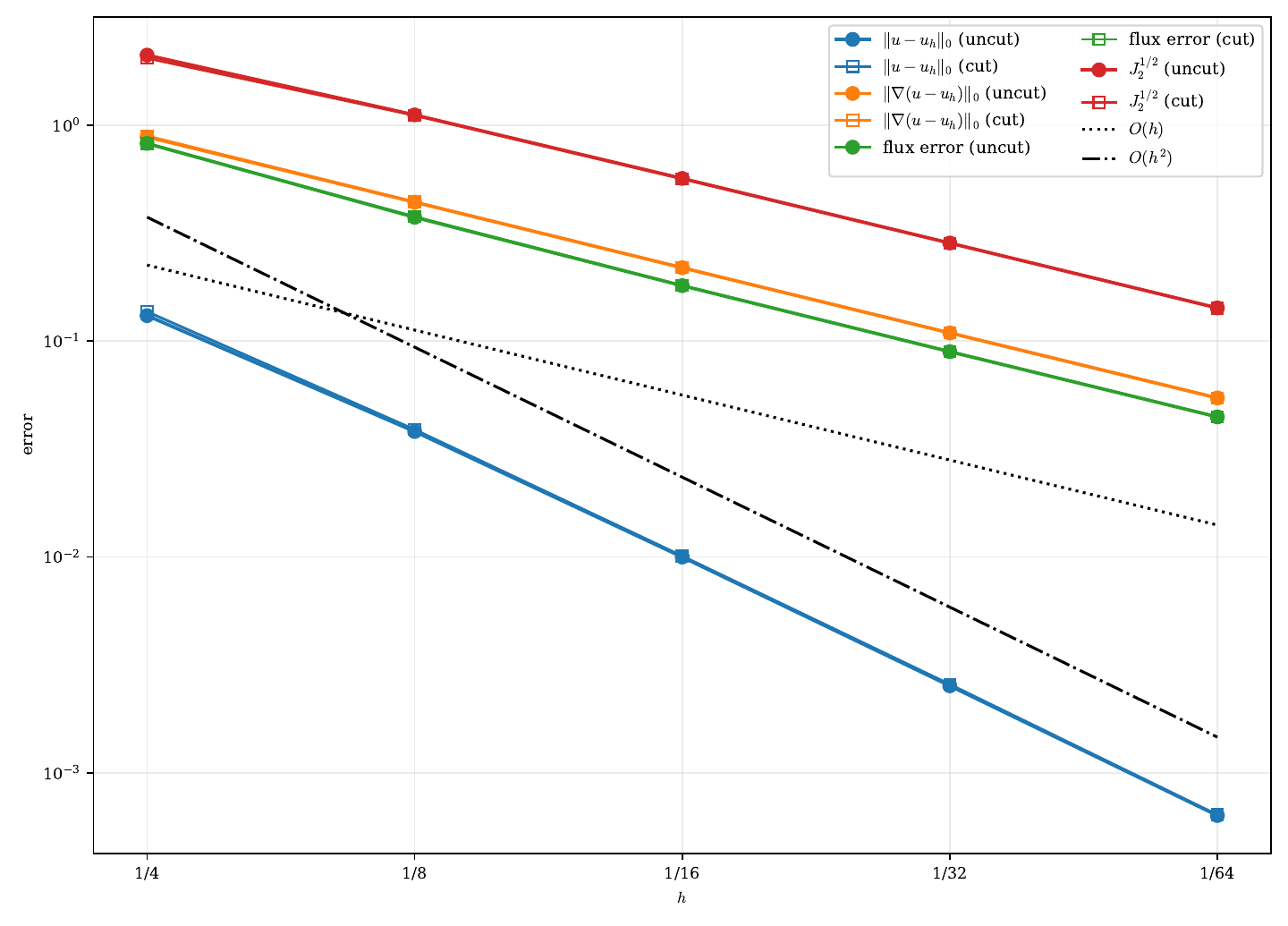}
\caption{Convergence history for Examples 1 (triangular control volumes, solid lines) and 3 (cut control volumes, dashed lines). Reference slopes $O(h)$ and $O(h^2)$ are indicated.}
\label{fig:convergence}
\end{figure}

Figure~\ref{fig:solution} compares the computed pressure $u_h$ with the exact solution on the cut mesh with $h = 1/16$; no visible artifact appears along the fracture. Figure~\ref{fig:convergence} summarizes the convergence history of Examples 1 and 3: the curves for the uncut and cut meshes are virtually indistinguishable, and all quantities converge with the theoretical rates.

\subsection{Example 4: Discontinuous Permeability Across the Fracture}

The fourth example is a genuine fractured-medium test. The permeability jumps across the interface $\Gamma = \{x = 0.4\}$,
\begin{equation*}
K(\bx) = \begin{cases} 1, & x < 0.4, \\ 0.01, & x > 0.4, \end{cases}
\end{equation*}
and the exact solution is the manufactured kink solution
\begin{equation}
u(x,y) = \psi(x)\sin(\pi y), \qquad
\psi(x) = \begin{cases} a x^2 + b x, & x \leq 0.4, \\ x - 1, & x > 0.4, \end{cases}
\label{eq:kink}
\end{equation}
with $a = 3.775$, $b = -3.01$ chosen so that both $u$ and the normal flux $K\nabla u\cdot\bn$ are continuous across $\Gamma$ (the transmission conditions of the fracture model); the corresponding source $f$ is piecewise smooth with a jump at $\Gamma$. The mesh is the fracture-aligned cut mesh of Example 3, so $\Gamma$ is resolved by control-volume edges and $K$ is constant on every sub-control-volume. Note that $u \notin H^2(\Omega)$: the tangential derivative $\partial_y u$ is smooth, but $\nabla u$ jumps across $\Gamma$, so $u$ is only piecewise $H^2$ and the regularity assumption of Theorems \ref{thm:h1}--\ref{thm:flux} is violated.

\begin{table}[H]
\centering\footnotesize
\setlength{\tabcolsep}{3.5pt}
\caption{Example 4: errors and convergence rates for the kink solution \eqref{eq:kink} with $K$ jumping from $1$ to $0.01$ across $\Gamma = \{x=0.4\}$.}
\label{tab:ex4}
\begin{tabular}{|c|c|c|c|c|c|c|c|c|c|}
\hline
$1/h$ & $N_{\text{dof}}$ & $e_0$ & rate & $e_1$ & rate & $\varepsilon_q$ & rate & $J_2^{1/2}$ & rate \\
\hline
4  & 138   & 6.544e-02 & --   & 6.169e-01 & --   & 4.436e-01 & --   & 1.030e+00 & --   \\
8  & 466   & 2.558e-02 & 1.36 & 3.666e-01 & 0.75 & 2.047e-01 & 1.12 & 5.669e-01 & 0.86 \\
16 & 1698  & 9.050e-03 & 1.50 & 2.009e-01 & 0.87 & 9.829e-02 & 1.06 & 2.903e-01 & 0.97 \\
32 & 6466  & 1.615e-03 & 2.49 & 8.989e-02 & 1.16 & 4.845e-02 & 1.02 & 1.467e-01 & 0.98 \\
64 & 25218 & 1.496e-03 & 0.11 & 6.618e-02 & 0.44 & 2.434e-02 & 0.99 & 7.404e-02 & 0.99 \\
\hline
\end{tabular}
\end{table}

\begin{figure}[H]
\centering
\includegraphics[width=0.95\textwidth]{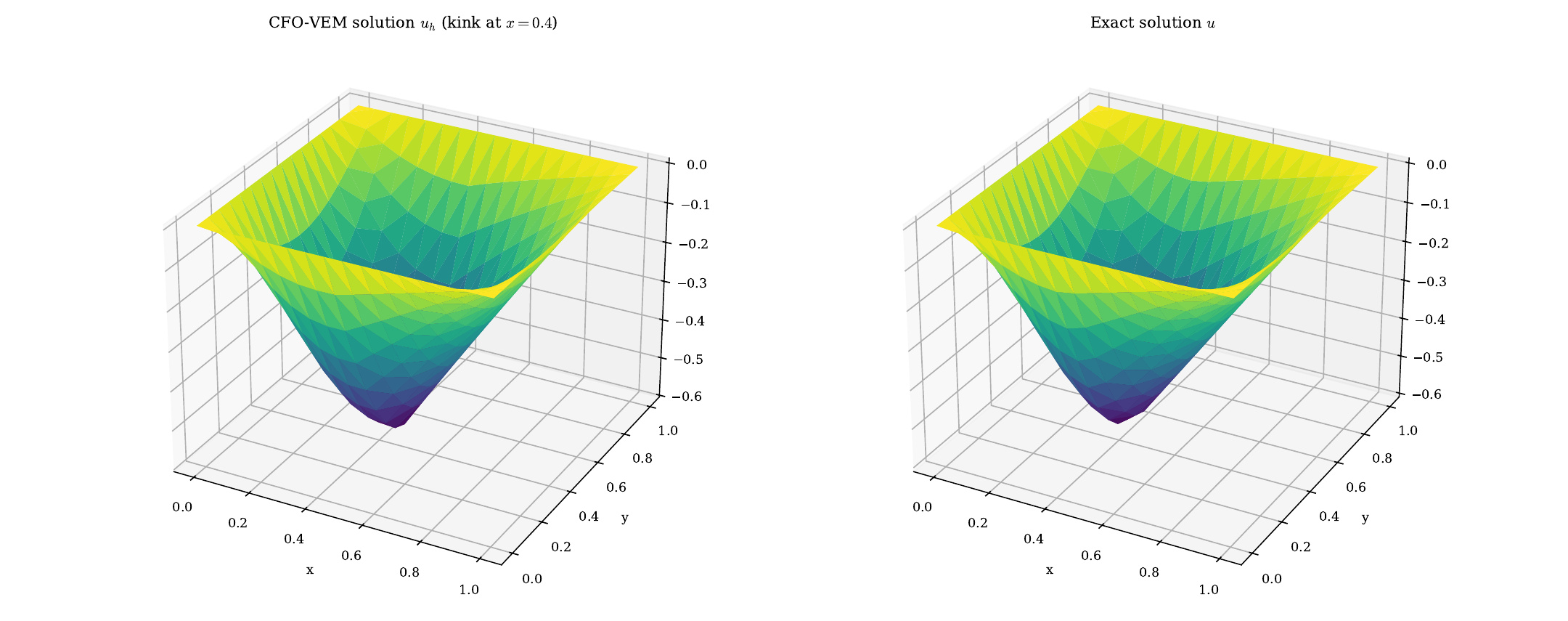}
\caption{Example 4: computed pressure $u_h$ (left) and exact solution (right) on the cut mesh with $h = 1/16$; the permeability jumps from $K = 1$ to $K = 0.01$ across the interface $x = 0.4$.}
\label{fig:kink}
\end{figure}

Table~\ref{tab:ex4} shows the expected behavior for a solution of reduced regularity. The pressure rates drop below the optimal ones of Example 3 and are non-monotone, averaging $O(h^{3/2})$ for $e_0$ and $O(h^{4/5})$ for $e_1$ over the refinement sequence, which is consistent with the best-approximation error of a kink function by continuous piecewise linears. In contrast, the flux error and the optimization functional retain the full order $O(h)$: the exact normal flux $K\nabla u\cdot\bn$ is smooth along every control-volume edge (continuous across $\Gamma$ by construction, and the demi-edge splitting ensures that no edge straddles the jump), so the piecewise constant flux approximation is not affected by the kink. The multiplier still converges, at a reduced rate consistent with the regularity ($\|\lambda_h\|_0 = 2.251$e-$01$, $7.950$e-$02$, $2.993$e-$02$, $9.014$e-$03$, $6.163$e-$03$: least-squares slope $1.35$, successive rates $1.50$, $1.41$, $1.73$, $0.55$), and the load consistency residual decays like $O(h^4)$ ($r_{\text{quad}} = 1.06$e-$02$, $6.98$e-$04$, $4.39$e-$05$, $2.74$e-$06$, $1.72$e-$07$), while the algebraic conservation residual remains at the solver precision on every sub-control-volume on both sides of the fracture. Figure~\ref{fig:kink} displays the computed pressure, which captures the kink at the interface without oscillations.

\subsection{Example 5: Genuinely Polygonal Meshes}
\label{sec:ex5}

The last example leaves the triangular framework entirely and runs the CFO-VEM on the genuinely polygonal meshes of Section~\ref{sec:voronoi}: Lloyd-relaxed Voronoi diagrams (cells with $4$--$8$ vertices, about $6$ on average), regular hexagonal tilings, and quadrilateral grids. The projected gradient \eqref{eq:vemprojnodal} and the stabilization \eqref{eq:stabmat} are used as described there. The exact solution is again $u = \sin(\pi x)\sin(\pi y)$.

\emph{Patch test.} With the linear exact solution $u = x + 2y$, all errors are at machine precision on every mesh family: $e_0 = 4.8$e-$16$, $e_1 = 4.2$e-$15$, $\varepsilon_q = 5.4$e-$15$ on the $32$-cell Voronoi mesh; $e_0 = 1.3$e-$15$ on the hexagonal tiling with $s = 0.1$; $e_0 = 6.2$e-$16$ on the $8\times 8$ quadrilateral grid. The scheme thus reproduces affine pressure fields exactly on arbitrary polygons, as predicted by the consistency of $\PiD$ and the vanishing of the stabilizer on affine functions.

\begin{figure}[H]
\centering
\includegraphics[width=0.98\textwidth]{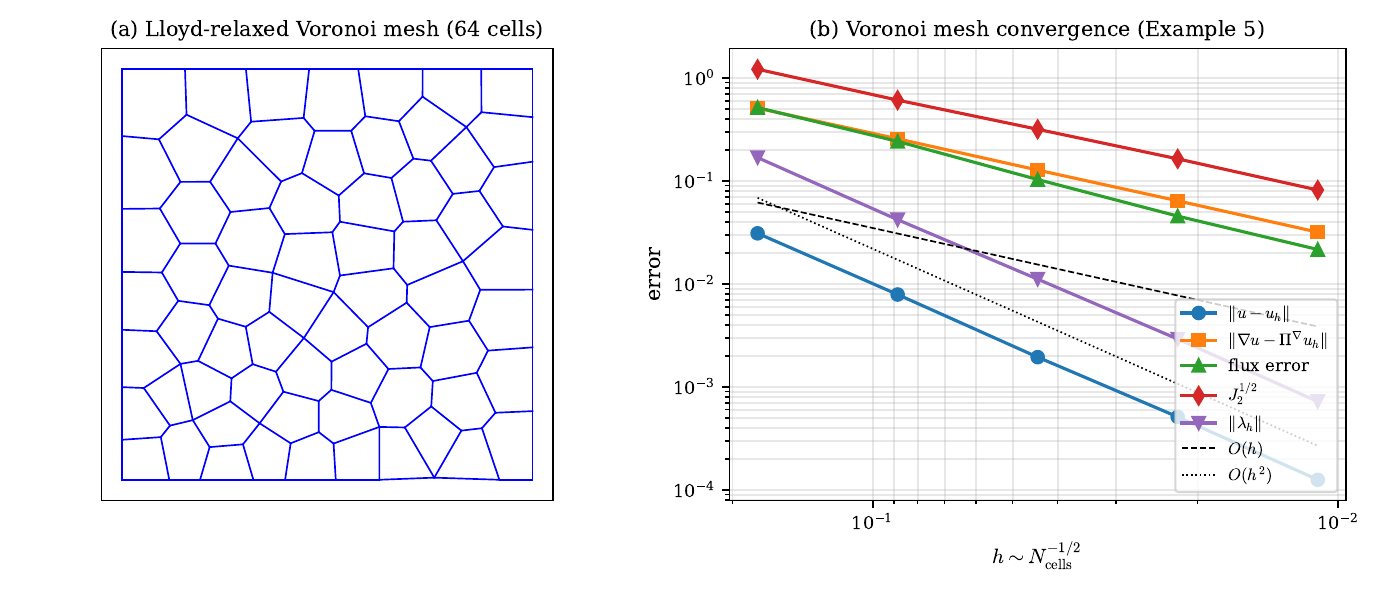}
\caption{Example 5: (a) a Lloyd-relaxed Voronoi mesh of the unit square (64 cells); (b) convergence history on Voronoi meshes with $32$--$8192$ cells.}
\label{fig:voronoi}
\end{figure}

\emph{Convergence.} Table~\ref{tab:ex5} reports the errors on Voronoi meshes with $N = 32, \dots, 8192$ cells (the mesh size behaves as $h \sim N^{-1/2}$), and Figure~\ref{fig:voronoi} shows a sample mesh together with the convergence history. All quantities converge with the same optimal orders as on triangular meshes: $O(h^2)$ for $e_0$, $O(h)$ for $e_1$, $\varepsilon_q$ and $J_2^{1/2}$, and $O(h^2)$ for the multiplier ($\|\lambda_h\|_0 = 1.690$e-$01$, $4.214$e-$02$, $1.115$e-$02$, $2.922$e-$03$, $7.230$e-$04$), while the algebraic conservation residual stays at solver precision and the quadrature consistency residual decays like $O(h^4)$ ($r_{\text{quad}} = 2.01$e-$02$, $1.24$e-$03$, $8.81$e-$05$, $6.72$e-$06$, $4.88$e-$07$). The same orders are observed on the other polygonal families: on the $8\times 8$--$64\times 64$ quadrilateral grids the rates are exactly $2.00$ ($e_0$), $1.00$ ($e_1$, $\varepsilon_q$, $J_2^{1/2}$) and $2.00$ ($\|\lambda_h\|_0$); on the hexagonal tilings with $s = 0.1, 0.05, 0.025$ the $e_0$ errors are $2.189$e-$02$, $5.929$e-$03$, $1.535$e-$03$ (rates $1.88$, $1.95$) and the $e_1$ errors are $4.337$e-$01$, $2.210$e-$01$, $1.117$e-$01$ (rates $0.97$, $0.98$).

\begin{table}[H]
\centering\footnotesize
\setlength{\tabcolsep}{3.5pt}
\caption{Example 5: errors and convergence rates of the CFO-VEM on Lloyd-relaxed Voronoi meshes ($N$ cells, $h \sim N^{-1/2}$).}
\label{tab:ex5}
\begin{tabular}{|c|c|c|c|c|c|c|c|c|c|}
\hline
$N$ & $N_{\text{dof}}$ & $e_0$ & rate & $e_1$ & rate & $\varepsilon_q$ & rate & $J_2^{1/2}$ & rate \\
\hline
32   & 193    & 3.106e-02 & --   & 5.110e-01 & --   & 5.166e-01 & --   & 1.218e+00 & --   \\
128  & 725    & 7.912e-03 & 1.97 & 2.571e-01 & 0.99 & 2.427e-01 & 1.09 & 6.108e-01 & 1.00 \\
512  & 2899   & 1.950e-03 & 2.02 & 1.278e-01 & 1.01 & 1.035e-01 & 1.23 & 3.182e-01 & 0.94 \\
2048 & 11681  & 5.129e-04 & 1.93 & 6.428e-02 & 0.99 & 4.566e-02 & 1.18 & 1.642e-01 & 0.95 \\
8192 & 46635  & 1.257e-04 & 2.03 & 3.188e-02 & 1.01 & 2.165e-02 & 1.08 & 8.185e-02 & 1.00 \\
\hline
\end{tabular}
\end{table}

\emph{Mesh-quality sensitivity.} To probe the sensitivity of the scheme to the cell shape, the quadrilateral experiment was repeated on two families of deliberately degraded $n \times n$ grids ($n = 8, 16, 32, 64$): \emph{jittered} grids, in which every interior vertex is displaced by a uniform random vector in $[-\delta h, \delta h]^2$ (convexity of all cells verified), and \emph{sheared} grids, in which every other interior vertex row is shifted horizontally by $\alpha h$, so that the cells approach degeneracy as $\alpha \to 1$. Table~\ref{tab:ex5quality} collects the errors at the finest grid together with the least-squares convergence rates. The optimal orders are unaffected by the degradation: $e_0$ keeps the rate $O(h^2)$ (the asymptotic rate on the most skewed family, $\alpha = 0.9$, is $1.95$ on the last refinement) and $e_1$ and $\varepsilon_q$ keep the rate $O(h)$ on every family. The constants deteriorate only mildly: at $\alpha = 0.9$ the pressure error is $5.8$ times the uniform-grid value, and the flux error is essentially insensitive to the cell shape (it even decreases slightly on the sheared families). The local conservation residual stays at the load-quadrature level ($\leq 2.6\times 10^{-6}$ at $n = 64$, decaying like $O(h^4)$) on all families.

\begin{table}[H]
\centering\small
\setlength{\tabcolsep}{4.5pt}
\caption{Example 5: sensitivity to the mesh quality. Errors on the finest grid ($n = 64$) and least-squares convergence rates over $n = 8 \to 64$ for the exact solution $u = \sin(\pi x)\sin(\pi y)$ on degraded quadrilateral families: uniform grid; jittered grids (random interior-vertex displacement in $[-\delta h, \delta h]^2$); sheared grids (every other interior vertex row shifted by $\alpha h$; $\alpha \to 1$ approaches degenerate cells).}
\label{tab:ex5quality}
\begin{tabular}{|l|c|c|c|c|c|c|}
\hline
mesh family & $e_0$ & rate & $e_1$ & rate & $\varepsilon_q$ & rate \\
\hline
uniform           & 2.26e-04 & 2.00 & 4.45e-02 & 1.00 & 5.29e-02 & 1.00 \\
jitter $\delta=0.10$ & 2.37e-04 & 1.99 & 4.49e-02 & 1.00 & 5.31e-02 & 1.00 \\
jitter $\delta=0.25$ & 3.00e-04 & 1.95 & 4.70e-02 & 1.00 & 5.44e-02 & 1.00 \\
shear $\alpha=0.25$  & 2.80e-04 & 1.98 & 4.52e-02 & 1.00 & 5.11e-02 & 1.01 \\
shear $\alpha=0.50$  & 4.72e-04 & 1.93 & 4.73e-02 & 1.01 & 4.66e-02 & 1.05 \\
shear $\alpha=0.90$  & 1.32e-03 & 1.83 & 5.33e-02 & 1.07 & 4.09e-02 & 1.21 \\
\hline
\end{tabular}
\end{table}

\begin{remark}[The role of the stabilization]
\label{rem:checkerboard}
On honeycomb-type meshes (the hexagonal tiling and, locally, Lloyd-relaxed Voronoi diagrams) the vertex lattice is bipartite, and the alternating nodal pattern $v(\bx_i) = \pm c$ satisfies $\PiD v = 0$ on every cell; without the stabilization \eqref{eq:stab} such checkerboard patterns are nearly invisible to the functional \eqref{eq:J2}, which we observed numerically to pollute the pressure (stagnation, or even divergence, of $e_0$ on the hexagonal family) while the energy error $e_1$ still converges with order $O(h)$. The stabilization \eqref{eq:stabmat} controls exactly this non-affine component and restores the optimal $O(h^2)$ $L^2$ convergence reported in Table~\ref{tab:ex5}. On triangular meshes the stabilizer vanishes identically, so Examples 1--4 are unaffected by it.
\end{remark}

\begin{remark}[Interface problems on polygonal meshes]
On genuinely polygonal meshes a fracture that is not resolved by cell edges would cut through the interior of cells, where the lowest-order projected gradient cannot resolve the resulting kink of the exact solution; the convergence then deteriorates, exactly as it would for a triangular discretization without the cut treatment. Fracture problems on polygonal meshes should therefore use fracture-aligned control volumes in the spirit of Section~\ref{sec:cutcv} (as done in Examples 3--4 on the triangular background mesh); Example 5 is deliberately restricted to smooth solutions.
\end{remark}

\subsection{Example 6: H\"older-Continuous Anisotropic Tensor Coefficient}
\label{sec:ex6}

The remaining examples involve tensor-valued permeabilities and more complex flow configurations, in the spirit of the test cases designed for the CFO method in \cite{CFO_SINUM_2019}. Here the permeability is the symmetric positive definite tensor
\begin{equation}
K(\bx) = \begin{pmatrix} 1+|x-\tfrac12|^{1/2} & \tfrac12\,|x-\tfrac12|^{1/3}\,|y-\tfrac12|^{1/3} \\[3pt]
\tfrac12\,|x-\tfrac12|^{1/3}\,|y-\tfrac12|^{1/3} & 1+|y-\tfrac12|^{1/2} \end{pmatrix},
\label{eq:Kholder}
\end{equation}
which is merely H\"older continuous: its derivatives blow up along the lines $x=\frac12$ and $y=\frac12$; a coefficient of this type was considered in \cite[Section~5]{CFO_SINUM_2019}. The exact solution $u=\cos(\pi x)\cos(\pi y)$ is smooth, and the load $f=-\nabla\cdot(K\nabla u)$ has an integrable singularity on the two kink lines; the centroid rule \eqref{eq:load} is therefore replaced in this example by a composite $10\times 10$ Gauss rule on the fan triangulation of each control volume (the same quadrature used for the error metrics). Both the uniform triangular meshes and the same meshes cut by the fracture $\Gamma=\{x=0.4\}$, deliberately placed away from the kink lines, are tested.

\begin{table}[H]
\centering\footnotesize
\setlength{\tabcolsep}{3.5pt}
\caption{Example 6: errors and convergence rates with the H\"older-continuous tensor \eqref{eq:Kholder}. Top block: uniform triangular meshes; bottom block: the same meshes cut by the fracture $x=0.4$.}
\label{tab:ex6}
\begin{tabular}{|c|c|c|c|c|c|c|c|c|c|}
\hline
$1/h$ & $N_{\text{dof}}$ & $e_0$ & rate & $e_1$ & rate & $\varepsilon_q$ & rate & $J_2^{1/2}$ & rate \\
\hline
\multicolumn{10}{|c|}{uniform triangular meshes} \\
\hline
4  & 113   & 9.173e-02 & --   & 8.542e-01 & --   & 8.568e-01 & --   & 2.393e+00 & --   \\
8  & 417   & 2.896e-02 & 1.66 & 4.378e-01 & 0.96 & 4.554e-01 & 0.91 & 1.279e+00 & 0.90 \\
16 & 1601  & 8.421e-03 & 1.78 & 2.197e-01 & 0.99 & 2.292e-01 & 0.99 & 6.554e-01 & 0.96 \\
32 & 6273  & 2.461e-03 & 1.77 & 1.100e-01 & 1.00 & 1.144e-01 & 1.00 & 3.312e-01 & 0.98 \\
64 & 24833 & 7.509e-04 & 1.71 & 5.513e-02 & 1.00 & 5.719e-02 & 1.00 & 1.666e-01 & 0.99 \\
\hline
\multicolumn{10}{|c|}{cut meshes, fracture at $x=0.4$} \\
\hline
4  & 138   & 9.047e-02 & --   & 8.522e-01 & --   & 7.940e-01 & --   & 2.306e+00 & --   \\
8  & 466   & 2.871e-02 & 1.66 & 4.380e-01 & 0.96 & 4.465e-01 & 0.83 & 1.263e+00 & 0.87 \\
16 & 1698  & 8.387e-03 & 1.78 & 2.198e-01 & 1.00 & 2.251e-01 & 0.99 & 6.491e-01 & 0.96 \\
32 & 6466  & 2.464e-03 & 1.77 & 1.101e-01 & 1.00 & 1.139e-01 & 0.98 & 3.303e-01 & 0.97 \\
64 & 25218 & 7.502e-04 & 1.72 & 5.513e-02 & 1.00 & 5.694e-02 & 1.00 & 1.663e-01 & 0.99 \\
\hline
\end{tabular}
\end{table}

The results are reported in Table~\ref{tab:ex6}. The energy error $e_1$, the flux error $\varepsilon_q$, and the functional $J_2^{1/2}$ all converge with the full first order, and the multiplier norm converges with order two ($\|\lambda_h\|_{L^2(\Omega)} = 2.454$e-$01$, $7.445$e-$02$, $1.995$e-$02$, $5.121$e-$03$, $1.295$e-$03$ on the uniform meshes), while the algebraic conservation residual $r_{\text{alg}}$ stays at the solver precision ($\leq 1.4$e-$14$) on every mesh. Note that Theorem~\ref{thm:h1} only predicts a reduced rate here: on the control volumes adjacent to the kink lines one has $\osc(K,D) = O(h_D^{1/2})$, so that \eqref{eq:error_estimate} degenerates to $O(h^{1/2})$. The observed first-order convergence is therefore better than the prediction, exactly as for the corresponding test case of the CFO method in \cite{CFO_SINUM_2019}; closing this gap would require a consistency analysis based on local best approximation rather than on Taylor expansion, which we do not pursue here. As in the previous examples, the cut-mesh results are indistinguishable from the uniform-mesh ones: neither the tensor coefficient nor its H\"older singularities interact adversely with the fracture treatment.

\subsection{Example 7: Kink Solution Across a Tilted Fracture}
\label{sec:extilt}

\begin{figure}[H]
\centering
\includegraphics[width=0.99\textwidth]{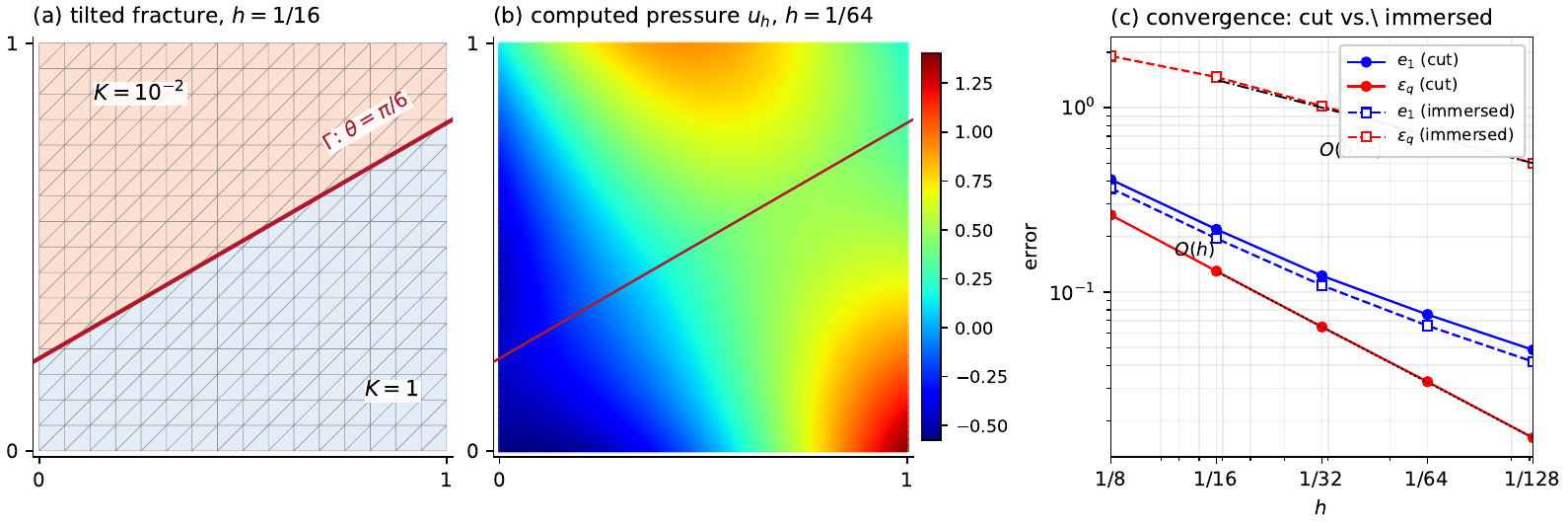}
\caption{Example 7. (a) The tilted fracture (red) on the background mesh ($N=16$): it separates the low-permeability region ($K=10^{-2}$, tinted) from the matrix ($K=1$) and is crossed by mesh edges at all angles. (b) The computed solution $u_h$ on the $N=64$ cut mesh. (c) Energy and flux errors with ($\circ$) and without ($\square$) fracture cutting.}
\label{fig:tilted}
\end{figure}

The preceding fracture examples use axis-aligned fractures. This example shows that the cutting procedure of Section~\ref{sec:cutcv} is in no way tied to the coordinate directions, and quantifies what is lost if the fracture is \emph{not} cut. The fracture is the straight line through $\bx_0=(0.3,0.4)$ with inclination $\pi/6$; let $\bn=(-\tfrac12,\tfrac{\sqrt3}{2})$ and $\boldsymbol{\tau}=(\tfrac{\sqrt3}{2},\tfrac12)$ be its unit normal and tangent, and denote by $\xi=\bn\cdot(\bx-\bx_0)$ and $\eta=\boldsymbol{\tau}\cdot(\bx-\bx_0)$ the normal and tangential coordinates. The exact solution is the kink construction of Example 4, rotated by $\pi/6$:
\begin{equation}
u(\bx) = \psi(\xi)\sin(\pi\eta), \qquad
\psi(\xi) = \begin{cases} 2\xi^2 + 10^{-2}\xi + \tfrac12, & \xi < 0,\\[1mm]
\xi + \tfrac12, & \xi \geq 0,\end{cases}
\qquad
K(\bx) = \begin{cases} 1, & \xi < 0,\\ 10^{-2}, & \xi \geq 0.\end{cases}
\label{eq:extilt}
\end{equation}
Both $u$ and the normal flux $K\nabla u\cdot\bn$ are continuous across the fracture ($\psi$ is continuous and $K\psi'$ takes the value $10^{-2}$ on both sides), so $u$ is the exact solution with the piecewise smooth load $f = K\bigl(\pi^2\psi(\xi)-\psi''(\xi)\bigr)\sin(\pi\eta)$ and the Dirichlet data $u|_{\partial\Omega}$. The fracture is crossed by mesh edges at all angles between $0$ and $\pi/2$ (Figure~\ref{fig:tilted}\,(a)), and every crossed element is split into a triangular and a quadrilateral sub-control-volume.

\begin{table}[H]
\centering\footnotesize
\setlength{\tabcolsep}{3.5pt}
\caption{Example 7: errors and convergence rates with the tilted fracture \eqref{eq:extilt}. Top block: fracture-cut control volumes; bottom block: the same meshes without cutting (immersed treatment).}
\label{tab:extilt}
\begin{tabular}{|c|c|c|c|c|c|c|c|c|c|}
\hline
$N$ & $N_{\text{dof}}$ & $e_0$ & rate & $e_1$ & rate & $\varepsilon_q$ & rate & $J_2^{1/2}$ & rate \\
\hline
8   & 466   & 3.356e-02 & --   & 4.075e-01 & --   & 2.617e-01 & --   & 6.606e-01 & --   \\
16  & 1698  & 1.151e-02 & 1.54 & 2.188e-01 & 0.90 & 1.298e-01 & 1.01 & 3.360e-01 & 0.98 \\
32  & 6466  & 4.626e-03 & 1.31 & 1.225e-01 & 0.84 & 6.463e-02 & 1.01 & 1.693e-01 & 0.99 \\
64  & 25218 & 2.057e-03 & 1.17 & 7.546e-02 & 0.70 & 3.260e-02 & 0.99 & 8.542e-02 & 0.99 \\
128 & 99586 & 9.710e-04 & 1.08 & 4.854e-02 & 0.64 & 1.617e-02 & 1.01 & 4.301e-02 & 0.99 \\
\hline
8   & 417   & 1.883e-02 & --   & 3.654e-01 & --   & 1.906e+00 & --   & 6.960e-01 & --   \\
16  & 1601  & 5.382e-03 & 1.81 & 1.953e-01 & 0.90 & 1.468e+00 & 0.38 & 3.778e-01 & 0.88 \\
32  & 6273  & 1.614e-03 & 1.74 & 1.087e-01 & 0.85 & 1.022e+00 & 0.52 & 1.970e-01 & 0.94 \\
64  & 24833 & 6.463e-04 & 1.32 & 6.566e-02 & 0.73 & 7.123e-01 & 0.52 & 1.121e-01 & 0.81 \\
128 & 98817 & 2.224e-04 & 1.54 & 4.188e-02 & 0.65 & 5.005e-01 & 0.51 & 6.825e-02 & 0.72 \\
\hline
\end{tabular}
\end{table}

The results are reported in Table~\ref{tab:extilt}. On the cut meshes the flux error $\varepsilon_q$ and the functional residual $J_2^{1/2}$ converge with the optimal order $O(h)$ despite the kink, the multiplier satisfies $\|\lambda_h\|_{L^2(\Omega)} = 1.284$e-$01$, $4.502$e-$02$, $1.836$e-$02$, $8.248$e-$03$, $3.916$e-$03$ (least-squares rate $1.25$), at the reduced rate consistent with the piecewise-$H^2$ regularity (cf.\ Example 4), and the conservation residual $r_{\text{quad}} = 3.64$e-$04$, $2.53$e-$05$, $1.67$e-$06$, $1.07$e-$07$, $6.76$e-$09$ decays like $O(h^4)$. Without cutting, the pressure errors $e_0$, $e_1$ are of the same order of magnitude as on the cut meshes, but the flux error stagnates at the reduced rate $O(h^{1/2})$ typical of an unresolved interface layer and remains more than thirty times larger than on the cut mesh at $N=128$ ($5.0\times10^{-1}$ versus $1.6\times10^{-2}$), and $r_{\text{quad}} = 1.47$e-$03$, $8.69$e-$04$, $2.20$e-$04$, $5.32$e-$05$, $1.37$e-$05$ decays only like $O(h^2)$, remaining more than three orders of magnitude above the cut values: the fracture-aligned sub-control-volumes are what makes the flux approximation and the load integration, and hence the exact local balance, consistent across the fracture.

\begin{table}[H]
\centering\small
\setlength{\tabcolsep}{4.5pt}
\caption{Example 7: head-to-head comparison with the RT0 mixed finite element method on the tilted-fracture problem \eqref{eq:extilt}. Both methods are applied to the same background meshes without cutting (the immersed treatment; the RT0 element has no fracture-cut variant). The last column repeats the CFO-VEM flux error on the fracture-cut meshes of Table~\ref{tab:extilt} for reference. The quadrature of the source term (near-exact, with the fracture-line split of every crossed element) and all error measures are identical for the two methods; the local divergence residual is below $3\times10^{-15}$ (RT0) and $5\times10^{-14}$ (CFO-VEM) on every mesh.}
\label{tab:rt0ex7}
\begin{tabular}{|c|c|c|c|c|c|}
\hline
 & \multicolumn{2}{c|}{RT0 (immersed)} & \multicolumn{2}{c|}{CFO-VEM (immersed)} & CFO-VEM (cut) \\
\hline
$N$ & $\|u-p_h\|_0$ & $\varepsilon_q$ & $e_0$ & $\varepsilon_q$ & $\varepsilon_q$ \\
\hline
8   & 6.389e-02 & 1.919e+00 & 1.899e-02 & 1.905e+00 & 2.617e-01 \\
16  & 3.188e-02 & 1.479e+00 & 5.254e-03 & 1.468e+00 & 1.299e-01 \\
32  & 1.575e-02 & 1.030e+00 & 1.568e-03 & 1.022e+00 & 6.463e-02 \\
64  & 7.860e-03 & 7.184e-01 & 6.257e-04 & 7.123e-01 & 3.260e-02 \\
128 & 3.922e-03 & 5.045e-01 & 2.172e-04 & 5.005e-01 & 1.617e-02 \\
\hline
\end{tabular}
\end{table}

Table~\ref{tab:rt0ex7} makes the same comparison on the fracture problem. The immersed fluxes of the two methods are again nearly identical (within $1\%$ at $N=128$) and both degrade to the rate $O(h^{1/2})$: the loss of flux accuracy is a property of the unresolved interface, not of either discretization, and both methods remain exactly locally conservative. The pressure comparison is as in Example 1, with the same caveat that different approximation spaces are contrasted: the piecewise constant RT0 pressure converges with order $O(h)$, the continuous CFO-VEM pressure is superconvergent here (order $\approx 1.5$, $18$ times more accurate at $N=128$, for a comparable number of degrees of freedom, $98\,817$ versus $82\,176$). The decisive difference is the last column: cutting the fracture into the control volumes --- a treatment that has no analogue for RT0 on a fixed triangular mesh --- reduces the flux error by a factor of $31$ at $N=128$.

\subsection{Example 8: A Five-Fracture Network with Seven Junctions}
\label{sec:exnet5}

\begin{figure}[H]
\centering
\includegraphics[width=0.99\textwidth]{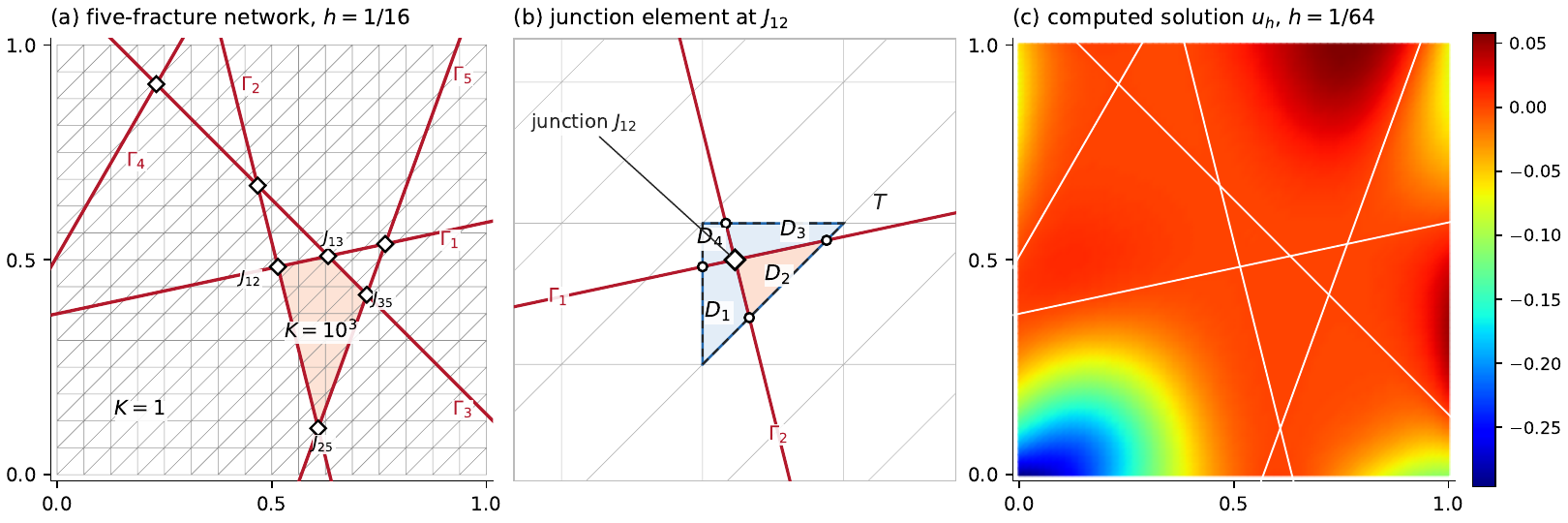}
\caption{Example 8. (a) The five fracture lines $\Gamma_1$--$\Gamma_5$ (red) on the background mesh ($N=16$): they meet pairwise at seven non-concurrent junctions (diamonds), and the quadrilateral high-permeability block ($K=10^3$, corners $J_{12}, J_{13}, J_{35}, J_{25}$) is tinted. (b) Zoom into the junction element containing the block corner $J_{12}$: the element is split by the two incident fractures into four polygonal sub-control-volumes $D_1$--$D_4$ (three quadrilaterals and one triangle), with $D_2$ lying inside the block. (c) The computed solution $u_h$ on the $N=64$ cut mesh.}
\label{fig:network5}
\end{figure}

This example enters a regime in which the junction structure, rather than the mesh size, is the limiting geometric factor: five fractures in general position,
\begin{equation}
\begin{aligned}
(\theta_i, \mathbf{a}_i):\quad
&(12^\circ, (0.12,0.40)),\ (104^\circ, (0.62,0.06)),\ (-45^\circ, (0.86,0.28)),\\
&(60^\circ, (0.18,0.82)),\ (70^\circ, (0.86,0.80)),
\end{aligned}
\label{eq:exnet5lines}
\end{equation}
where $\Gamma_i$ is the line through $\mathbf{a}_i$ with inclination $\theta_i$ and unit normal $\bn_i = (-\sin\theta_i, \cos\theta_i)$, cut the unit square into thirteen regions and meet pairwise at seven non-concurrent junctions $J_{12}=(0.514,0.484)$, $J_{13}=(0.631,0.509)$, $J_{15}=(0.764,0.537)$, $J_{23}=(0.467,0.673)$, $J_{25}=(0.608,0.108)$, $J_{34}=(0.231,0.909)$, and $J_{35}=(0.721,0.419)$, the closest pair of which is only $0.12$ apart, so that on the coarser meshes below several junctions share one background element (Figure~\ref{fig:network5}\,(a)). The permeability is $K = 10^3$ in the quadrilateral block with vertices $J_{12}$, $J_{13}$, $J_{35}$, $J_{25}$ and $K = 1$ elsewhere (contrast $10^3$). With $d_i(\bx) = \bn_i\cdot(\bx-\mathbf{a}_i)$ the signed distance to $\Gamma_i$ and
\begin{equation}
\Psi(\bx) = 10\Bigl(\prod_{i=1}^{5} d_i(\bx)\Bigr)\bigl(\sin(2\pi x)\sin(2\pi y) + 1.2\bigr),
\label{eq:exnet5}
\end{equation}
the exact solution is $u = \Psi/K$. Since $\Psi$ vanishes on every fracture, $u$ is continuous across the whole network; since $K\nabla u = \nabla\Psi$ within each region, the normal flux is continuous and equals $-\nabla\Psi$, and the load $f = -\Delta\Psi$ is globally smooth (non-polynomial); $u$ itself is kinked across the four sides of the high-permeability block, whose corners are the junctions $J_{12}$, $J_{13}$, $J_{35}$, $J_{25}$.

\begin{table}[H]
\centering\footnotesize
\setlength{\tabcolsep}{3.5pt}
\caption{Example 8: errors and convergence rates for the five-fracture network \eqref{eq:exnet5} on fracture-cut meshes.}
\label{tab:exnet5}
\begin{tabular}{|c|c|c|c|c|c|c|c|c|c|}
\hline
$N$ & $N_{\text{dof}}$ & $e_0$ & rate & $e_1$ & rate & $\varepsilon_q$ & rate & $J_2^{1/2}$ & rate \\
\hline
8   & 698    & 5.802e-03 & --   & 1.373e-01 & --   & 2.085e-01 & --   & 3.240e-01 & --   \\
16  & 2146   & 1.580e-03 & 1.88 & 7.126e-02 & 0.95 & 9.609e-02 & 1.12 & 1.768e-01 & 0.87 \\
32  & 7346   & 4.448e-04 & 1.83 & 3.579e-02 & 0.99 & 4.622e-02 & 1.06 & 9.124e-02 & 0.95 \\
64  & 26962  & 1.157e-04 & 1.94 & 1.791e-02 & 1.00 & 2.290e-02 & 1.01 & 4.617e-02 & 0.98 \\
128 & 103040 & 3.025e-05 & 1.93 & 8.966e-03 & 1.00 & 1.141e-02 & 1.00 & 2.317e-02 & 0.99 \\
\hline
\end{tabular}
\end{table}

On the $16\times16$ mesh the partition consists of $529$ triangles, $146$ quadrilaterals, and $17$ pentagons, and each of the seven junctions is a shared vertex of exactly four sub-control-volumes; Figure~\ref{fig:network5}\,(b) zooms into the element containing the block corner $J_{12}$. Both patch tests are reproduced on this partition to $1.1\times10^{-15}$ (constant) and $2.2\times10^{-15}$ (linear) in the $L^2$ norm; they are run with $K \equiv 1$ on the same cut partition, so they verify the geometric polynomial reproducibility of the junction construction, independently of the coefficient jump. The convergence history of Table~\ref{tab:exnet5} shows the optimal orders $e_0 \approx O(h^2)$, $e_1, \varepsilon_q, J_2^{1/2} \approx O(h)$, and $\|\lambda_h\|_{L^2(\Omega)} = 1.923$e-$02$, $6.399$e-$03$, $1.779$e-$03$, $4.573$e-$04$, $1.176$e-$04$ (least-squares rate $1.85$, successive rates $1.59$, $1.85$, $1.96$, $1.96$); the conservation residual $r_{\text{quad}} = 5.89$e-$03$, $4.32$e-$04$, $2.74$e-$05$, $1.71$e-$06$, $1.07$e-$07$ decays like $O(h^4)$. The same problem run without cutting gives comparable global norms --- the exact flux $-\nabla\Psi$ is globally smooth, so the fracture-aligned flux dofs bring no additional advantage in these metrics --- but only the cut construction enforces the interface flux continuity \emph{strongly} and provides \emph{region-wise} exact balances: the net flux across the boundary of the high-permeability block, obtained by telescoping the control-volume balances, equals the assembled source of the block to $5.9\times10^{-16}$ on every mesh, and the exactly integrated source $\int f \approx 8.29\times10^{-3}$ up to the $O(h^2)$ load quadrature ($4.2$e-$04$, $2.5$e-$04$, $8.1$e-$05$, $2.2$e-$05$, $5.7$e-$06$).

\subsection{Example 9: An Exploratory Three-Dimensional Four-Fracture Network}
\label{sec:ex3d}

\begin{figure}[H]
\centering
\includegraphics[width=0.99\textwidth]{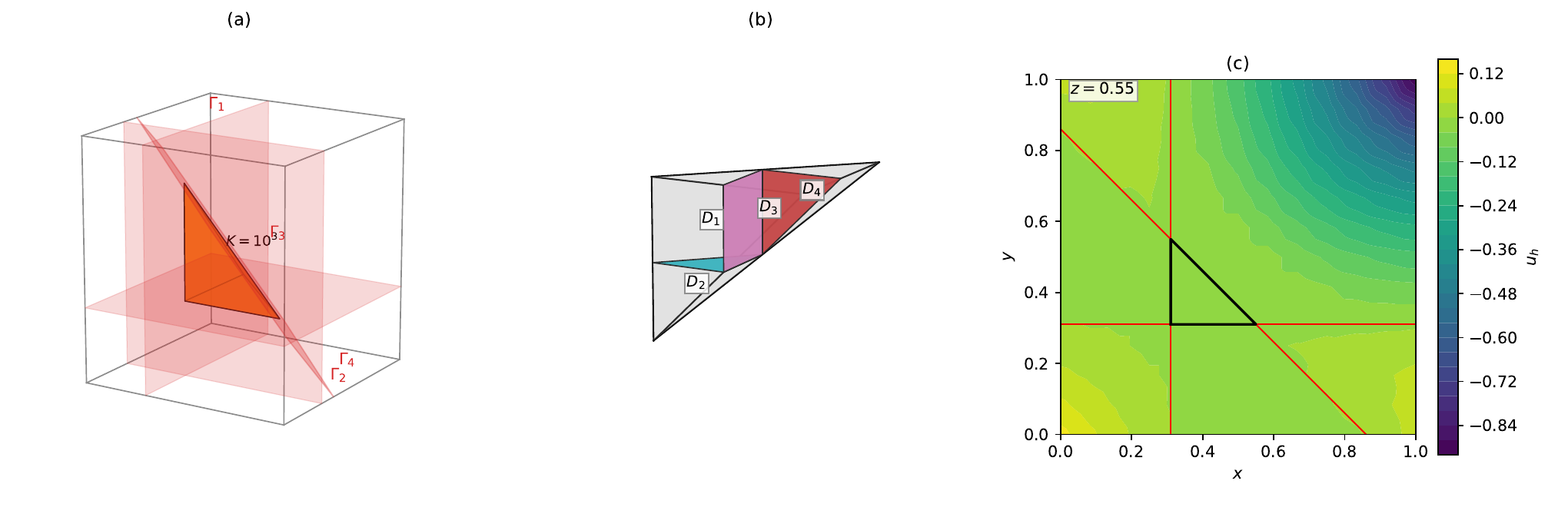}
\caption{Example 9. (a) The four fracture planes $\Gamma_1$--$\Gamma_4$ (red) of \eqref{eq:ex3dplanes} and the tetrahedral high-permeability block ($K=10^3$) they enclose. (b) A background tetrahedron cut by three fracture planes into four polyhedral sub-control-volumes $D_1$--$D_4$ (five- and six-faced polyhedra); the internal cut polygons are highlighted. (c) The computed solution $u_h$ at $N=12$ on the slice $z=0.55$, with the fracture traces (red) and the block boundary (black); the pressure is kinked along the block boundary.}
\label{fig:ex3d}
\end{figure}

The construction extends to three dimensions at the algebraic level. On a tetrahedral background mesh cut by planar fractures, the same three fields --- the cell multiplier $\lambda$, the nodal pressure carried by the parent $P_1$ space, and one flux dof per polygonal face piece --- with the elementwise divergence constraint lead to the same saddle-point structure; on each tetrahedron the projected gradient is the exact gradient and the stabilizer \eqref{eq:stab} vanishes identically, so the local matrices are again closed form, with $h_D := (6|D|)^{1/3}$. The analysis of Sections~3--4, however, is two-dimensional: a general three-dimensional local virtual element space, the face projection, the stabilization on polyhedra, and the trace and Poincar\'e estimates on cut polyhedra are not developed in this paper, and no three-dimensional convergence result is claimed. The present example is therefore exploratory numerical evidence for the viability of the construction on a three-dimensional fracture network. The unit cube is split into $N^3$ cubes, each decomposed into six tetrahedra along the body diagonal; four fracture planes
\begin{equation}
\Gamma_1:\ x = 0.31,\qquad \Gamma_2:\ y = 0.31,\qquad \Gamma_3:\ z = 0.31,\qquad \Gamma_4:\ x+y+z = 1.41,
\label{eq:ex3dplanes}
\end{equation}
meet pairwise in six lines; their four triple points $(0.31,0.31,0.31)$, $(0.79,0.31,0.31)$,
$(0.31,0.79,0.31)$, and $(0.31,0.31,0.79)$ span a tetrahedral block (Figure~\ref{fig:ex3d}\,(a)) inside which $K = 10^3$, while $K = 1$ elsewhere (contrast $10^3$). The offsets $0.31$ and $1.41$ are chosen so that no fracture plane passes through a mesh vertex on any of the meshes used below: every background tetrahedron met by the network is genuinely cut into convex polyhedral sub-control-volumes by repeated half-space clipping (Figure~\ref{fig:ex3d}\,(b)), and each polygonal face piece carries a single flux dof shared by the adjacent sub-control-volumes. With $d_i(\bx)$ the signed distance to $\Gamma_i$, positive inside the block, and
\begin{equation}
\Psi(\bx) = 10\Bigl(\prod_{i=1}^{4} d_i(\bx)\Bigr)\bigl(\sin(\pi x)\sin(\pi y)\sin(\pi z) + 1.2\bigr),
\label{eq:ex3d}
\end{equation}
the exact solution is $u = \Psi/K$: $u$ is continuous across the whole network and kinked across the four faces of the block, the normal flux is continuous and equals $-\nabla\Psi\cdot\bn$, and the load $f = -\Delta\Psi$ is globally smooth. Dirichlet data are imposed on the whole boundary.

\begin{table}[H]
\centering\footnotesize
\setlength{\tabcolsep}{3.5pt}
\caption{Example 9: errors and convergence rates for the three-dimensional four-fracture network \eqref{eq:ex3d} on fracture-cut tetrahedral meshes ($h = 1/N$; rates between successive, non-uniformly refined meshes).}
\label{tab:ex3d}
\begin{tabular}{|c|c|c|c|c|c|c|c|c|c|}
\hline
$N$ & $N_{\text{dof}}$ & $e_0$ & rate & $e_1$ & rate & $\varepsilon_q$ & rate & $J_2^{1/2}$ & rate \\
\hline
4  & 3467  & 5.683e-02 & --   & 9.701e-01 & --   & 1.055e+00 & --   & 2.416e+00 & --   \\
6  & 9043  & 2.479e-02 & 2.05 & 6.377e-01 & 1.03 & 6.352e-01 & 1.25 & 1.645e+00 & 0.95 \\
8  & 18303 & 1.422e-02 & 1.93 & 4.666e-01 & 1.09 & 4.491e-01 & 1.21 & 1.213e+00 & 1.06 \\
10 & 31961 & 9.382e-03 & 1.86 & 3.710e-01 & 1.03 & 3.603e-01 & 0.99 & 9.731e-01 & 0.99 \\
12 & 51535 & 6.277e-03 & 2.20 & 3.087e-01 & 1.01 & 2.884e-01 & 1.22 & 8.109e-01 & 1.00 \\
\hline
\end{tabular}
\end{table}

On the $N=6$ cut mesh the constant and linear patch tests are reproduced to $1.1\times10^{-15}$ and $4.2\times10^{-15}$ in the $L^2$ norm (both run with $K \equiv 1$ on the same cut partition: they verify the geometric polynomial reproducibility of the three-dimensional cut construction, independently of the coefficient jump). At $N=8$ the partition contains $5208$ control volumes, among which $3678$ are genuinely polyhedral (with four to seven faces, produced by cutting $1542$ of the $3072$ background tetrahedra), and $2268$ polygonal face pieces lie on the fracture network. Table~\ref{tab:ex3d} shows the observed orders $e_1, \varepsilon_q, J_2^{1/2} \approx O(h)$ throughout, while $e_0$ converges with order two (observed least-squares rate $1.99$ over the five meshes) and $\|\lambda_h\|_{L^2(\Omega)} = 1.008$e-$01$, $6.690$e-$02$, $3.437$e-$02$, $2.115$e-$02$, $1.506$e-$02$ decays with an order approaching two (least-squares rate $1.79$), consistently with Remark~\ref{rem:l2}. As a control, the smooth problem with $K = I$ and $u = \sin(\pi x)\sin(\pi y)\sin(\pi z)$ on the same cut meshes gives the $e_0$ rates $1.55$, $1.78$, $1.80$, $1.83$ and the $e_1$ rates $0.97$, $1.01$, $1.00$, $1.02$, so the cutting machinery itself introduces no order reduction. The conservation constraint is satisfied to the solver precision on every polyhedral control volume; telescoping the control-volume balances over the high-permeability block, the net flux across its four faces equals the assembled block source to $1.7\times10^{-17}$, $1.2\times10^{-16}$, $2.3\times10^{-17}$, $1.3\times10^{-16}$, $1.3\times10^{-16}$ on the five meshes, and the assembled source equals $1.4891228\times10^{-2}$ on every mesh, the load quadrature error being at most $2.7\times10^{-8}$ and decaying to $5.1\times10^{-13}$ at $N=12$ (the 64-point fan-tetrahedron rule integrates the smooth load on the exact polyhedral geometry).

\subsection{Example 10: Quarter Five-Spot with Point Wells (Pure Neumann)}
\label{sec:ex5spot}

This example exercises the Neumann elimination of Section~\ref{sec:assembly} in its pure form and demonstrates exact well balances, the canonical requirement in reservoir simulation \cite{AzizSettari1979}. Let $K=I$, $f=0$, and impose no-flow conditions on the whole boundary, $\Gamma_N = \partial\Omega$. An injector of strength $Q=1$ at $(0,0)$ and a producer of strength $Q=-1$ at $(1,1)$ are modeled as point sources, i.e., the right-hand side $Q$ is added to the conservation constraint of the control volume containing each well; the pressure is pinned at the node closest to $(\frac12,\frac12)$. The exact solution has logarithmic singularities at the wells; it admits classical Green-function (image) and series representations but no convenient elementary closed form. The example instead verifies (i) exact local conservation and (ii) a Cauchy property of the discrete pressures at probe points located away from the singular wells (the probes $(0.25,0.25)$, $(0.5,0.25)$, $(0.75,0.75)$ are all at distance $\geq 0.35$ from either well).

\begin{figure}[H]
\centering
\includegraphics[width=0.8\textwidth]{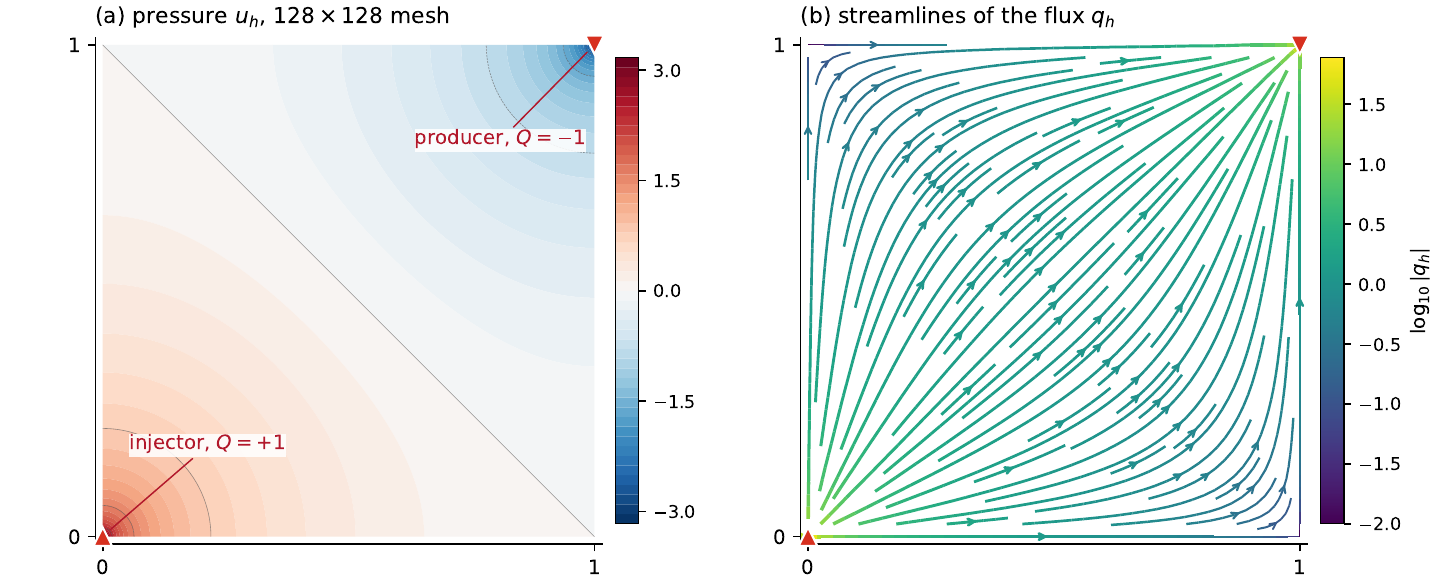}
\caption{Example 10. (a) Contours of the computed pressure $u_h$ on the $128\times128$ mesh (the zero level set is the anti-diagonal $x+y=1$, cf.\ the antisymmetry discussed below) with the injector (triangle up) and the producer (triangle down). (b) Streamlines of the $\mathrm{RT}_0$ lifting of the discrete flux $q_h$ (on each triangular control volume the three edge values of $q_h$ are taken as the $\mathrm{RT}_0$ edge degrees of freedom; this example uses an uncut triangular mesh, so the lifting is exactly divergence-compatible with $q_h$), colored by $\log_{10}|q_h|$ (the color scale is clipped below $10^{-2}$): the flow concentrates along the injector--producer diagonal, the two stagnation corners are nearly quiescent, and the edge fluxes span more than twelve orders of magnitude overall.}
\label{fig:fivespot}
\end{figure}

\begin{table}[H]
\centering\footnotesize
\setlength{\tabcolsep}{4.5pt}
\caption{Example 10: local balance and Cauchy convergence of the quarter five-spot. The well imbalance is the deviation of the net flux of the well control volume from the prescribed rate $Q$; the probe differences compare the nodal pressures at $(0.25,0.25)$, $(0.5,0.25)$, $(0.75,0.75)$ with the next finer mesh.}
\label{tab:ex5spot}
\begin{tabular}{|c|c|c|c|c|}
\hline
$N$ & $N_{\text{dof}}$ & $\max$ non-well imbalance & well imbalance & probe differences \\
\hline
16  & 1601  & 3.0e-15 & 0.0, 0.0 & -- \\
32  & 6273  & 2.6e-15 & 0.0, 0.0 & 5.6e-04,\ 9.2e-04,\ 5.6e-04 \\
64  & 24833 & 5.5e-15 & 0.0, 0.0 & 1.9e-04,\ 2.3e-04,\ 1.9e-04 \\
128 & 98817 & 1.6e-14 & 0.0, 0.0 & 5.8e-05,\ 5.7e-05,\ 5.8e-05 \\
\hline
\end{tabular}
\end{table}

The results are collected in Table~\ref{tab:ex5spot} and Figure~\ref{fig:fivespot}. On every mesh, the net flux vanishes on all $N_{\text{cv}}-2$ non-well control volumes up to the solver precision, and on the two well control volumes the net flux equals the prescribed well rate \emph{exactly}: the wells act as pure, locally balanced sources and sinks, with no spurious leakage through the no-flow boundary. The probe pressures converge with an empirical rate of about $1.6$ under mesh refinement, and the discrete solution respects the antisymmetry $u(x,y) = -u(1-x,1-y)$ of the problem (the pressures at $(0.25,0.25)$ and $(0.75,0.75)$ agree in absolute value to ten digits at $N=128$). We stress that the discrete flux of Figure~\ref{fig:fivespot}\,(b) is the quantity that would be passed to a tracer or saturation solver; its exact local conservation is precisely what the non-conservative finite element flux of Example 12 fails to provide.

\subsection{Example 11: Benchmark 4 --- the Sotra Outcrop Network}
\label{sec:bench4}

The last two-dimensional test is Benchmark 4 of Flemisch et al.\ \cite{Flemisch_2018}: single-phase flow through the fracture network interpreted from an outcrop on the island of Sotra (Norway). The domain is $\Omega = (0,700) \times (0,600)$ (metres), the matrix permeability is $k_m = 10^{-14}\,\mathrm{m}^2$, and the $63$ fracture segments of the network file of the benchmark repository, grouped into $13$ connected networks, are all conductive with tangential and normal permeability $k_f = 10^{-8}\,\mathrm{m}^2$ and aperture $\varepsilon = 10^{-2}\,$m --- a permeability contrast of $10^6$. (The text of \cite{Flemisch_2018} states $64$ fractures; the $63$ segments of the repository file reproduce the published simulation geometry of \cite[Fig.~19]{Flemisch_2018} exactly, and we use the file geometry.) The boundary data are $p = P_L := 1013250\,$Pa ($10\,$atm) on the left side, $p = 0$ on the right side, and no-flow on the top and bottom; there is no source. Since the problem is linear with $f = 0$ and pressure boundary data, the pressure field is invariant under a uniform rescaling of all permeabilities; the computation uses the rescaled values $k_m = 1$, $k_f = 10^6$ and reports the pressure in Pa.

Each fracture is represented equi-dimensionally as a strip of width $\varepsilon$, centred on the fracture line, with permeability $k_f$: the strip then has the same tangential transmissibility $\varepsilon k_f$ (and normal transmissibility $k_f/\varepsilon$) as the lower-dimensional fracture model of the benchmark. This transmissibility matching is a modeling choice rather than a derived equivalence: since $\varepsilon$ is far below the mesh size and no pressure degree of freedom is placed on the strip boundaries, the strip is an equi-dimensional \emph{surrogate} of the benchmark's lower-dimensional model, whose modeling error is not separated from the discretization error in the comparisons below (both enter the profile bands of Figure~\ref{fig:bench4profiles}). The cutting machinery of Section~\ref{sec:cutcv} is applied to the two strip boundaries, so the strip interior becomes a chain of fracture control volumes of width $\varepsilon$, resolved by the background mesh in the tangential direction only; since $\varepsilon = 10^{-2}\,$m is far below any affordable mesh size ($h = 6.25\,$m on the finest mesh), the computation operates throughout in the pre-asymptotic regime $h \gg \varepsilon$, as do all four reference discretizations of \cite{Flemisch_2018}. One implementation detail is specific to this geometry: five of the $63$ fractures end on the domain boundary, and a fracture tip lying at a distance below the mesh tolerance from the boundary would create a sliver-shaped matrix control volume of area $O(\varepsilon_{\mathrm{tol}} h)$ sharing an edge with the fracture strip; such slivers corrupt the boundary inflow of the adjacent high-permeability strip through the shared flux dof. The implementation therefore extends every boundary-touching fracture tip by $1\,$m beyond the boundary before cutting (the extension lies outside $\Omega$ and changes the problem by less than $1.4\times10^{-4} P_L$ in the pressure), which removes the pathology entirely. The background meshes are uniform triangular meshes of $2n^2$ triangles, $n = 14, 28, 56, 112$.

\begin{table}[H]
\centering\footnotesize
\caption{Example 11 (Benchmark 4): mesh data, total outflow $Q = \int_{\{x=700\}} q_h\,ds$ (rescaled permeabilities $k_m = 1$, $k_f = 10^6$), and maximal multiplier amplitude. On every mesh $Q_{\mathrm{left}} = -Q_{\mathrm{right}}$ up to the solver precision ($|Q_{\mathrm{left}} + Q_{\mathrm{right}}| / |Q| \leq 10^{-12}$), i.e., the discrete solution conserves the total through-flow exactly.}
\label{tab:bench4}
\begin{tabular}{|c|c|c|c|c|c|}
\hline
$n$ & $h$ [m] & $N_{\text{dof}}$ & $\#\D_h$ & $Q$ & $\max_D|\lambda_D|/P_L$ \\
\hline
14  & 50.0  & 9649   & 3114  & 3.2591e+06 & 0.638 \\
28  & 25.0  & 15173  & 4937  & 4.8076e+06 & 0.660 \\
56  & 12.5  & 34770  & 11432 & 3.9875e+06 & 0.458 \\
112 & 6.25  & 102793 & 34032 & 3.9045e+06 & 0.336 \\
\hline
\end{tabular}
\end{table}

\begin{figure}[H]
\centering
\includegraphics[width=0.62\textwidth]{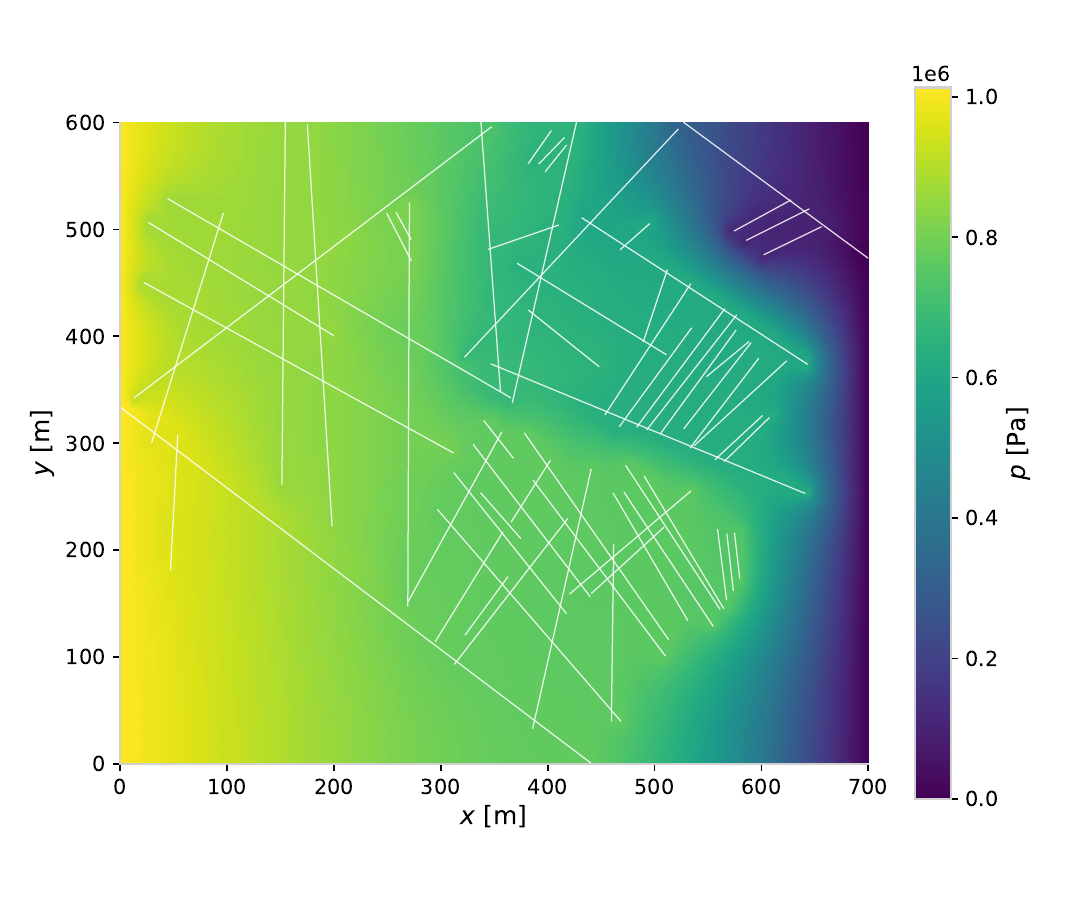}
\caption{Example 11 (Benchmark 4): computed pressure $u_h$ on the $n = 112$ mesh ($102793$ dofs, $34032$ sub-control-volumes).}
\label{fig:bench4field}
\end{figure}

\begin{figure}[H]
\centering
\includegraphics[width=0.98\textwidth]{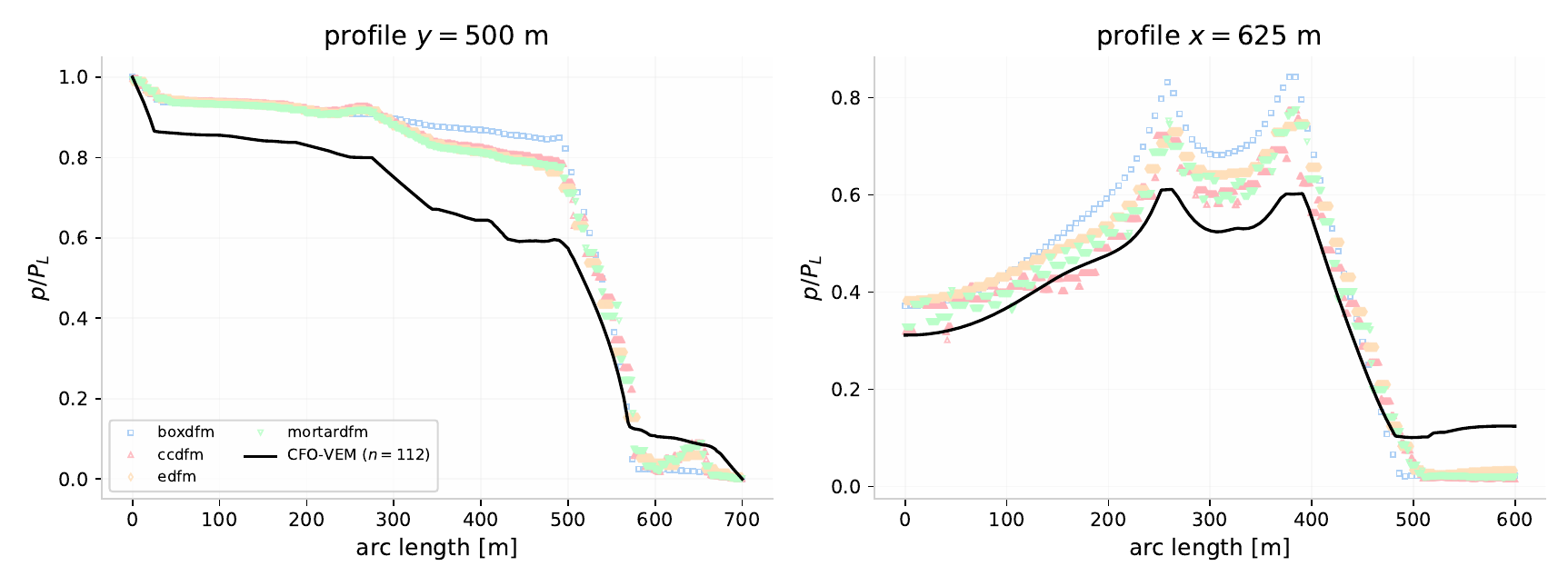}
\caption{Example 11 (Benchmark 4): pressure profiles on the lines $y = 500\,$m (left) and $x = 625\,$m (right), normalized by $P_L$, compared with the four reference discretizations of \cite{Flemisch_2018} (boxdfm, ccdfm, edfm, mortardfm).}
\label{fig:bench4profiles}
\end{figure}

Table~\ref{tab:bench4} collects the mesh data and the total outflow. The through-flow settles at $Q \approx 3.9\times10^6$ (rescaled units); the $n = 28$ value lies $20\%$ above the neighbours, a cut-geometry effect of that particular mesh (its multiplier amplitude is also the largest of the four), which disappears under refinement. The multiplier amplitude decays from $0.66\,P_L$ to $0.34\,P_L$ over the refinement sequence; here $\lambda_h$ is \emph{not} driven to zero by the approximation order alone, because the $\varepsilon$-wide fracture strips are never resolved: the multiplier carries the part of the pressure correction that the background pressure space cannot represent on the strip control volumes, and the $h_D/k_{D,e}$ weighting of \eqref{eq:J2} is what keeps this unresolved subgrid structure stable at contrast $10^6$, by equalizing the scaling of the pressure block and the flux--multiplier coupling between matrix and fracture control volumes (cf.\ the discussion after \eqref{eq:J2}). Figure~\ref{fig:bench4field} shows the computed pressure field on the finest mesh: the pressure is channelled along the connected fracture networks, and the field is free of oscillations.

\begin{figure}[H]
\centering
\includegraphics[width=0.98\textwidth]{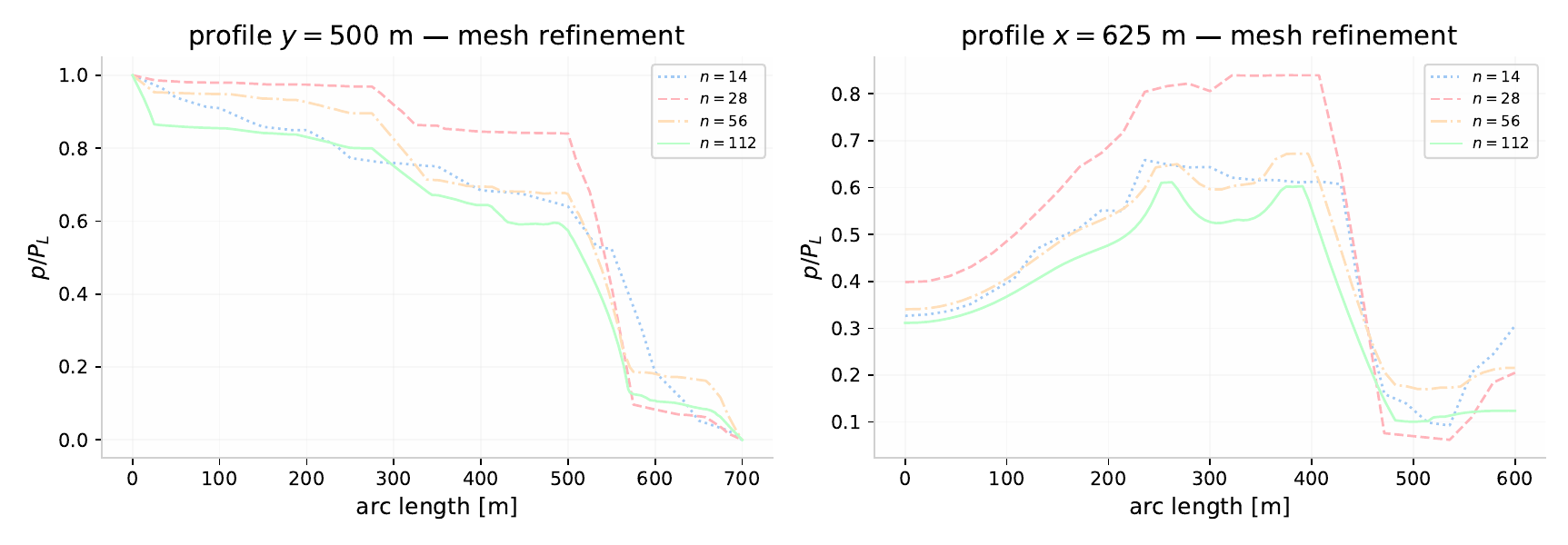}
\caption{Example 11 (Benchmark 4): mesh refinement $n = 14, 28, 56, 112$ of the two profile lines.}
\label{fig:bench4conv}
\end{figure}

No exact or reference solution exists for this benchmark; the comparison of \cite{Flemisch_2018} is based on the pressure profiles of Fig.~\ref{fig:bench4profiles}. The four reference solutions themselves differ by up to $0.17$--$0.18\,P_L$ on the two lines (median spread $0.02$--$0.08\,P_L$). Relative to each reference solution, the CFO-VEM profiles at $n = 56$ deviate by at most $0.14$--$0.20\,P_L$ (median $0.03$--$0.08\,P_L$), i.e., within the inter-method spread; at $n = 112$ the maximal deviation is $0.17$--$0.26\,P_L$, localized in the densely fractured region $100 \lesssim x \lesssim 500$ of the line $y = 500\,$m, where the profile sequence itself still moves by $0.08\,P_L$ (median; $0.10$--$0.11\,P_L$ maximal) between $n = 56$ and $n = 112$ (Fig.~\ref{fig:bench4conv}). The refinement sequence thus converges to a limit at the edge of the band spanned by the four reference discretizations; given that the reference solutions differ among themselves by comparable amounts and that all five methods operate at $h \gg \varepsilon$, where the subgrid representation of the fracture strips dominates the error, we consider this level of agreement consistent with the state of the benchmark, and we report the discrepancy with its location rather than absorbing it into a global error claim. Concerning robustness at the benchmark contrast $10^6$: the spectral condition number measured on the Example-4 geometry at this contrast is $\kappa_2(\mathcal{A}_D) \approx 3.0\times10^{17}$ (Section~\ref{sec:assembly}), at the resolution limit of double precision, and the benchmark's own matrix statistics range from $9.3\times10^{5}$ (Box-DFM) to $2.2\times10^{17}$ (mortar-DFM) \cite[Table 10]{Flemisch_2018}; the CFO-VEM thus operates in the same conditioning regime as the established methods, and its sparse direct solves still deliver relative residuals below $10^{-13}$ and exact conservation on every mesh of Table~\ref{tab:bench4}.

\subsection{Example 12: Two-Phase Flow Driven by the Conservative Flux}
\label{sec:ex2ph}

\begin{figure}[H]
\centering
\includegraphics[width=0.99\textwidth]{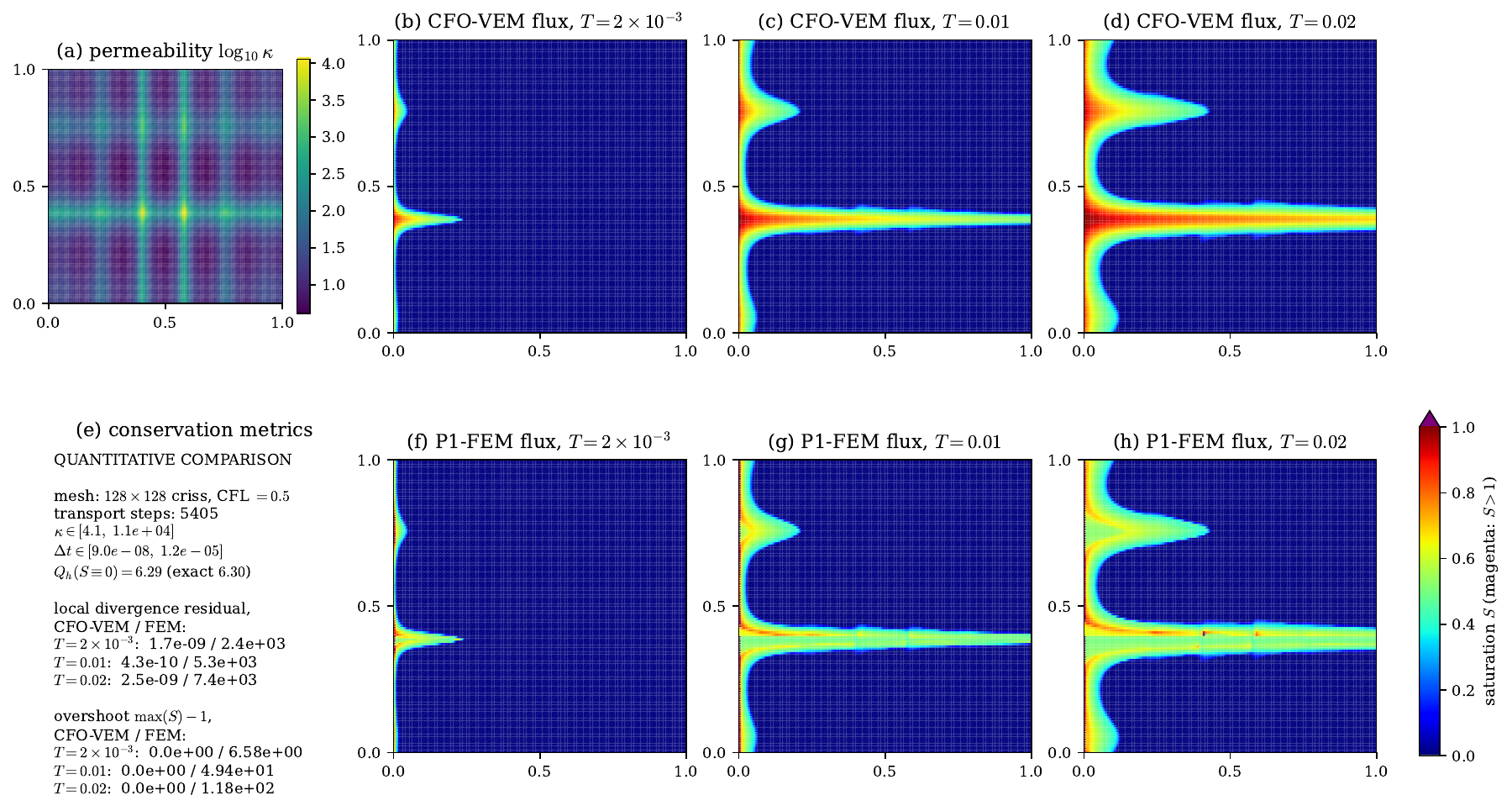}
\caption{Example 12. (a) The channelized permeability \eqref{eq:perm} in logarithmic scale. (b)--(d) Saturation at $T=0.002$, $0.01$, $0.02$ driven by the conservative CFO-VEM flux. (e) Conservation metrics. (f)--(h) Saturation driven by the non-conservative averaged $\mathbb{P}_1$-FEM flux; magenta marks the non-physical overshoot $S>1$. The CFO-VEM-driven front follows the high-permeability channels and stays within $[0,1]$, while the FEM-driven one develops overshoots that grow to $\max S\approx 119.4$.}
\label{fig:twophase}
\end{figure}

The last example is the canonical application of conservative fluxes in reservoir simulation \cite{AzizSettari1979,BushGinting2013,BushGintingPresho2014}, also used as the main test in \cite{CFO_SINUM_2019}: a two-phase incompressible immiscible displacement in a highly heterogeneous porous medium. Neglecting gravity and capillarity, the pressure and saturation equations on $\Omega=(0,1)^2$ read
\begin{equation}
-\nabla\cdot\bigl(\lambda(S)\kappa(\bx)\nabla p\bigr)=0, \qquad
\partial_t S + \nabla\cdot\bigl(f(S)\,\bq\bigr)=0,
\label{eq:twophase}
\end{equation}
with total flux $\bq=-\lambda(S)\kappa\nabla p$, total mobility $\lambda(S)=S^2+(1-S)^2/5$ (water wetting, oil five times as viscous), and fractional flow $f(S)=S^2/\lambda(S)$. The permeability
\begin{equation}
\kappa(x,y)=\frac{1}{\bigl(0.25-0.999\,(x-x^2)\sin(11.2\pi x)\bigr)\bigl(0.25-0.999\,(y-y^2)\cos(5.2\pi y)\bigr)}
\label{eq:perm}
\end{equation}
is the first permeability profile of \cite[Section~5.2]{CFO_SINUM_2019} (see also \cite{BushGintingPresho2014}). We note that the $y$-dependent factor is printed there as $\sin(5.2\pi y)$, whereas the field plotted in \cite[Figure~4(a)]{CFO_SINUM_2019} and the reported time-step sizes and saturation fronts correspond quantitatively to the factor $\cos(5.2\pi y)$ adopted here (the channel positions $y\approx0.39,\,0.76$, the contrast $\max\kappa\approx1.1\times10^4$, and the front positions at $T=0.002,\,0.01,\,0.02$ all match); this choice makes the results below directly comparable with the published ones. The permeability has a channelized structure, and its values sampled on the $128\times128$ mesh range from $4.1$ to $1.1\times10^4$ (Figure~\ref{fig:twophase}\,(a)). The boundary conditions are $p=1$ at the inflow $\{x=0\}$, $p=0$ at the outflow $\{x=1\}$, and no-flow $\bq\cdot\bn=0$ on $\{y=0\}\cup\{y=1\}$; initially $S\equiv0$, and $S=1$ is prescribed at the inflow for all $t>0$. The Neumann conditions are imposed by prescribing the flux dofs on the no-flow edges to zero, as described in Section~\ref{sec:implementation}.

The permeability \eqref{eq:perm} is separable, $\kappa(x,y)=A(x)\,B(y)$ with $A(x)=\bigl(0.25-0.999\,(x-x^2)\sin(11.2\pi x)\bigr)^{-1}$ and $B(y)=\bigl(0.25-0.999\,(y-y^2)\cos(5.2\pi y)\bigr)^{-1}$, and this structure yields a closed-form solution of the single-phase problem: for a constant mobility $\lambda\equiv\lambda_0$ the pressure $p(x)=1-\int_0^x A^{-1}(s)\,ds\big/\int_0^1 A^{-1}(s)\,ds$ depends only on the cumulative flow resistance, and the Darcy velocity
\begin{equation}
\bq=\lambda_0\,c\,B(y)\,{\boldsymbol e}_x, \qquad c=\Bigl(\int_0^1 A^{-1}(s)\,ds\Bigr)^{-1}=4.0089,
\label{eq:exactvel}
\end{equation}
is horizontal and independent of $x$. The flow is therefore channelled along the horizontal stripe $y\approx0.39$, where $B$ peaks at $76.1$, with a weaker stripe at $y\approx0.76$ ($B\approx14$), and guided across the two vertical high-permeability stripes $x\approx0.40$ and $x\approx0.58$, where $A$ peaks at $1.5\times10^2$. For $\lambda_0=1/5$ (the initial state $S\equiv0$), \eqref{eq:exactvel} gives the exact outflow discharge $Q=\lambda_0 c\int_0^1 B(y)\,dy=6.3012$ and the exact maximal velocity $|\bq|_{\max}=61.0$; the CFO-VEM flux dofs reproduce $Q_h=6.294$ and $\max_e|q_e|=60.6$ on the $128\times128$ mesh (relative errors $0.1\%$ and $0.7\%$). Besides certifying the velocity field used below, \eqref{eq:exactvel} sets the time scale of the displacement: with the Buckley--Leverett shock speed $\sigma=\max_{S\in[0,1]}f(S)/S\approx1.72$, the waterfront advances along the main channel at a speed of about $50$--$100$ and sweeps the domain by $T\approx0.015$. We therefore report the saturation evolution at $T=0.002$, $0.01$, and $0.02$, the same reporting times as in \cite{CFO_SINUM_2019}.

The system \eqref{eq:twophase} is solved by the classical operator (IMPES) splitting \cite{AzizSettari1979}. Every four transport steps, the pressure equation is solved by the CFO-VEM with the elementwise coefficient $K|_T=\lambda(S_T)\kappa(\bx_T)$, producing single-valued normal flux dofs $q_{e,T}$ on every edge. A temporal sensitivity study of this update frequency is not included; the front positions reported below agree with those of \cite{CFO_SINUM_2019}, where the same operator splitting is used. The saturation, piecewise constant on the triangles, is then advanced by the explicit upwind scheme of \cite{BushGinting2013,CFO_SINUM_2019},
\begin{equation}
S_T^{n+1}=S_T^n-\frac{\Delta t}{|T|}\sum_{e\subset\partial T} |e|\,f^{\mathrm{Roe}}(S_T^n,S_{T'}^n)\,q_{e,T},
\qquad
\Delta t = \mathrm{CFL}\Big/\max_T\frac{1}{|T|}\sum_{e\subset\partial T}|e|\,|q_{e,T}|\,\max\Bigl|\frac{\partial f}{\partial S}\Bigr|,
\label{eq:transport}
\end{equation}
with the Roe numerical flux, $\mathrm{CFL}=0.5$, the maximum in \eqref{eq:transport} taken over the physical range $S\in[0,1]$, and the upwind state taken from the inflow side at $\{x=0\}$. On the $128\times128$ criss mesh ($98\,817$ dofs), the simulation reaches $T=0.02$ in $5\,405$ transport steps with the CFL-controlled time step ranging from $2.6\times10^{-6}$ to $1.2\times10^{-5}$; the time step is additionally truncated so that the reporting times are hit exactly, which accounts for the shortest step of the run, $9.0\times10^{-8}$. The time-step history is comparable with that reported in \cite[Figure~7]{CFO_SINUM_2019}. Since $\sum_{e\subset\partial T}q_{e,T}=0$ holds to solver precision on every triangle at every pressure solve, the discrete velocity field advecting the saturation has a machine-accuracy divergence. For comparison, a twin run is performed in which the pressure is solved by the standard $\mathbb{P}_1$ finite element method on the \emph{same} mobility field $\lambda(S)\kappa$ (so that the comparison isolates the flux construction), and the edge fluxes are obtained by averaging $-\lambda(S)\kappa\nabla p_h$ from the two adjacent elements; this flux is single-valued but \emph{not} locally conservative (cf.\ \cite{BushGinting2013}), and it drives its own saturation field by the same upwind transport. The averaged $\mathbb{P}_1$ flux is a deliberately simple, admittedly weak baseline: the comparison below quantifies the damage caused by transporting with an uncorrected non-conservative flux, and is not a comparison against established conservative flux post-processing or mixed methods; a head-to-head comparison with a locally conservative flux reconstruction \cite{ErnVohralik_2015} is left to future work.

\begin{table}[H]
\centering\footnotesize
\setlength{\tabcolsep}{4.5pt}
\caption{Example 12: local divergence residual $\max_T\bigl|\sum_{e\subset\partial T}q_{e,T}\bigr|/|T|$ and saturation range for the transport driven by the CFO-VEM flux and by the averaged $\mathbb{P}_1$-FEM flux.}
\label{tab:ex2ph}
\begin{tabular}{|c|c|c|c|c|}
\hline
 & \multicolumn{2}{|c|}{divergence residual} & \multicolumn{2}{|c|}{saturation range $[\min S,\ \max S]$} \\
\hline
$T$ & CFO-VEM & $\mathbb{P}_1$-FEM & CFO-VEM & $\mathbb{P}_1$-FEM \\
\hline
$2\times10^{-3}$ & 1.7e-09 & 2.4e+03 & $[0,\ 0.927]$ & $[0,\ 7.6]$ \\
$1\times10^{-2}$ & 4.3e-10 & 5.3e+03 & $[0,\ 0.984]$ & $[0,\ 50.4]$ \\
$2\times10^{-2}$ & 2.5e-09 & 7.4e+03 & $[0,\ 0.993]$ & $[0,\ 119.4]$ \\
\hline
\end{tabular}
\end{table}

The results are collected in Table~\ref{tab:ex2ph} and Figure~\ref{fig:twophase}. Two observations are in order. First, global mass conservation alone does not discriminate between the two fluxes: with any single-valued edge flux, the global saturation balance telescopes to the boundary fluxes. The relevant discriminator is the \emph{local} divergence residual: for the CFO-VEM flux it stays at the solver precision ($\leq 6.1\times10^{-9}$, relative to local flux magnitudes of order $60$ in the channels), whereas the averaged finite element flux violates local conservation by amounts of order $|q|/h$ ($2.4$--$7.4\times10^{3}$). Second, the transport driven by the conservative flux is essentially monotone: the saturation stays in $[0,1]$ at all times with no overshoot or undershoot and follows the high-permeability channels, without any slope limiter or post-processing; the front positions agree with those reported in \cite[Figure~6]{CFO_SINUM_2019}. The non-conservative flux, in contrast, produces spurious sources and sinks inside the domain, and the saturation develops non-physical overshoots that grow in time, reaching $\max S\approx 7.6$, $50.4$, and $119.4$ at the three reporting times; the pollution concentrates along the main channel, where the permeability and the flux are largest (Figure~\ref{fig:twophase}\,(f)--(h)). This confirms, now within the virtual element framework, that the CFO construction provides exactly the flux continuity and local conservation required for reliable transport in heterogeneous porous media.

\section{Conclusion}

We have developed a conservative flux optimization virtual element method (CFO-VEM) for Darcy flow in fractured porous media in the equi-dimensional setting of \eqref{eq:darcy}, with fractures represented as high-permeability strips (Section~1). The method conserves the assembled discrete source exactly on every control volume at the algebraic level (up to the linear-solver tolerance), and it handles arbitrary polygonal meshes---through the lowest-order virtual element projected gradient with a stabilization that vanishes identically on triangular cells---as well as fracture-aligned cut cells. Fractures of arbitrary orientation, multiple crossing fractures, and networks with non-concurrent junctions that no regular background mesh can fit are all processed by one and the same half-plane (half-space) clipping machinery, on triangular background meshes in two dimensions (Examples 7--8), on Voronoi and hexagonal backgrounds without modification, and---as an exploratory experiment outside the convergence analysis of this paper---on cut tetrahedral meshes in three dimensions (Example 9). Scalar and tensor-valued permeabilities, including H\"older-continuous and high-contrast discontinuous coefficients, mixed Dirichlet/Neumann boundary conditions, and point sources are accommodated within the same framework. The optimal convergence order for the pressure in $H^1$ and for the flux in the discrete energy norm is proved on triangular and fracture-aligned cut control volumes and observed at the same orders on genuinely polygonal meshes; the optimal $L^2$ pressure order is observed numerically and reduced to an open multiplier estimate (Theorem~\ref{thm:l2}, Remark~\ref{rem:l2}). Constant and linear solutions are reproduced to machine precision on cut meshes and on polygonal backgrounds alike ($L^2$ error $\leq 3\times 10^{-15}$ on both polygonal background families of Example~8), including meshes cut by a five-fracture network with seven non-concurrent junctions; the net flux through the well cells of a quarter five-spot problem equals the prescribed well rate to solver precision; and the conservative flux drives two-phase transport without the spurious overshoots produced by the non-conservative averaged $\mathbb{P}_1$ finite element baseline (Example~12).

The method has a natural multiscale extension (CFO-MSVEM) in the spirit of \cite{HouWu_1997}: on each coarse cell one solves local cell problems with fine-scale heterogeneity under the same conservation constraint $\int_{\partial\omega} q_h\cdot\bn\,ds = 0$ on fine control volumes $\omega$, builds multiscale basis functions from the constrained local solutions, and assembles the global saddle-point system \eqref{eq:saddle} from these basis functions; the local conservation property is then inherited on both scales. The analysis and numerical validation of CFO-MSVEM, the optimal multiplier estimate underlying the $L^2$ analysis of Theorem~\ref{thm:l2} (Remark~\ref{rem:l2}), the extension to three-dimensional polyhedral background meshes and non-planar fracture geometry, and the coupling with neural network approximations, will be pursued in future work.

\section*{Acknowledgments}

The research of Y.~Chen was supported by the National Natural Science Foundation of China (No.~12571388) and the Natural Science Research Start-up Foundation of Recruiting Talents of Nanjing University of Posts and Telecommunications (NY223127). The research of Y.~Liu was partially supported by the National Natural Science Foundation of China (No.~12001306). The research of J.~Zhou was partially supported by the National Natural Science Foundation of China (No.~12271233).

\end{document}